\documentclass[11pt,a4paper]{amsart}
\usepackage[T1]{fontenc}
\usepackage[utf8]{inputenc}
\usepackage{lmodern}
\usepackage{amsmath,amssymb,amsthm,mathtools,amscd}
\usepackage{geometry,microtype,enumitem,xcolor,needspace}
\usepackage[hidelinks]{hyperref}
\theoremstyle{plain}
\newtheorem{theorem}{Theorem}[section]
\newtheorem{lemma}[theorem]{Lemma}
\newtheorem{proposition}[theorem]{Proposition}
\newtheorem{corollary}[theorem]{Corollary}
\newtheorem*{theoremA}{Theorem A}
\newtheorem*{theoremB}{Theorem B}
\newtheorem*{theoremC}{Theorem C}
\newtheorem*{theoremD}{Theorem D}
\theoremstyle{definition}

\newtheorem{remark}[theorem]{Remark}

\newcommand{\Z}{Z}
\newcommand{\calK}{\mathcal K}
\newcommand{\cF}{\mathcal F}
\newcommand{\supp}{\operatorname{supp}}

\newcommand{\elltwo}{\ell_2}
\newcommand{\Zp}{Z(T^p)}
\newcommand{\StrictSing}{\mathcal{SS}}
\newcommand{\N}{\mathcal N}

\title[Exactly three linear structures]{Exactly Three Linear Structures in a Uniform Homeomorphism Class}
\author{Jes\'us Su\'arez de la Fuente}
\address{Departamento de Matem\'aticas, Facultad de Ciencias,
Universidad de Extremadura, Avenida de Elvas, s/n, 06006 Badajoz, Spain}
\email{jesus@unex.es}
\subjclass[2020]{Primary 46B80; Secondary 46B03, 46B20, 47A53}
\keywords{Uniform homeomorphisms, derived Tsirelson spaces,
twisted Hilbert spaces, linear isomorphism types, hyperplane problem,
Fredholm operators}
\date{}
\begin{document}
\begin{abstract}
We exhibit a separable real Banach space $Z$ whose uniform
homeomorphism class contains exactly three linear isomorphism types,
represented by $Z$, $Z\oplus\mathbb R$, and $Z\oplus\ell_2$. This
answers a question posed by Johnson, Lindenstrauss and Schechtman
(\emph{Geom. Funct. Anal.} \textbf{6} (1996), 430--470). The space $Z$ is
the real form of the derived space associated with the
$2$-convexification of Tsirelson's space. The proof combines
a uniform stabilization of $Z$ by $\ell_2$
with a symplectic--Fredholm parity obstruction, which shows that $Z$
admits a complex structure while none of its hyperplanes does. This
parity criterion applies to a class of twisted Hilbert spaces and gives a
new proof that the Kalton--Peck space $Z_2$ is not isomorphic to its
hyperplanes.
\end{abstract}
\maketitle

\section*{Introduction}

A Banach space can fail to absorb a single real dimension linearly while
absorbing an infinite-dimensional Hilbert space uniformly. We exhibit a
separable Banach space $\Z$ such that
\[
  \Z \not\simeq \Z\oplus\mathbb{R}
  \qquad\text{while}\qquad
  \Z \simeq_u \Z\oplus\ell_2 ,
\]
where $\simeq$ denotes linear isomorphism and $\simeq_u$ uniform
homeomorphism, and we show that the uniform homeomorphism class of $\Z$
contains exactly three linear isomorphism types. This answers, for three
types, a question of Johnson, Lindenstrauss and Schechtman \cite{JLS}.

\subsection*{Linear structures in a uniform class}

The uniform structure of a Banach space sometimes determines its linear
structure: a space uniformly homeomorphic to $\ell_2$ is isomorphic to
$\ell_2$ \cite{Enf}, and the same holds for $\ell_p$, $1<p<\infty$
\cite[Theorem~2.1]{JLS}. In general it does not. The first examples of
uniformly homeomorphic, non-isomorphic Banach spaces were given by Aharoni
and Lindenstrauss \cite{ALBull}, and the first separable ones by Ribe
\cite{Ribe}; see \cite[Chapter~10]{BL} for background.

Johnson, Lindenstrauss and Schechtman \cite{JLS} (JLS in what follows) initiated a systematic
study of the number of linear isomorphism types in a single uniform
homeomorphism class. They showed that the class of the $2$-convexified
Tsirelson space $T^2$ contains exactly two types, represented by $T^2$ and
$T^2\oplus\ell_2$, and, using sums of convexifications of Tsirelson's space,
they obtained classes with exactly $2^k$ types for every integer $k\ge 0$.
They asked which cardinals can occur, and pointed out that already for $3$
and $\aleph_0$ no example was known \cite[Section~8, Problem~(5)]{JLS}.
Our main result settles the case of three types. The classification concerns real Banach spaces, as in \cite{JLS};
complex spaces appear as auxiliary tools and in Theorem~D.

\begin{theoremA}
Let $\Z$ be the real form of the derived space $Z(T^2)$ associated with the
complex interpolation of $T^2$ and its dual at $\theta=1/2$. A real Banach
space is uniformly homeomorphic to $\Z$ if and only if it is linearly
isomorphic to one of
\[
  \Z,\qquad \Z\oplus\mathbb{R},\qquad \Z\oplus\ell_2,
\]
and these three spaces are pairwise non-isomorphic.
\end{theoremA}

The proof combines a uniform stabilization of $Z$ by $\ell_2$, built
from minimum-norm analytic selectors in a twisted space where the
generalized Mazur maps of \cite{JLS} are unavailable, with a Fredholm
theorem for operators on twisted Hilbert spaces built from lattices
(Theorem~C), which shows that $Z$ is not isomorphic to its hyperplanes.

\subsection*{Why a twisted Hilbert space}

The method of \cite{JLS} reduces the problem to linear questions. Let $E$ be
a separable asymptotically Hilbertian space with $E\simeq_u E\oplus\ell_2$
and with no complemented subspace isomorphic to $\ell_2$. Combining the
results of \cite{JLS} with the decomposition method of Edelstein and
Wojtaszczyk \cite{EW}, one sees that every space uniformly homeomorphic to
$E$ is isomorphic either to $E\oplus\ell_2$, or to $E\oplus\mathbb{R}^j$ for
some $j$, or to a finite-codimensional subspace of $E$
(Section~\ref{sec:classification}). For $T^2$ all spaces of the last two kinds
are isomorphic to $T^2$, which gives two types. Exactly three types arise
when $E$ is isomorphic to its subspaces of codimension two but not to its
hyperplanes.

Spaces not isomorphic to their hyperplanes were first constructed by Gowers
\cite{Gow}, and Gowers and Maurey \cite{GM} constructed spaces isomorphic to
their subspaces of codimension two but not to their hyperplanes. None of
these spaces is asymptotically Hilbertian, so the reduction above does not
apply to them. Twisted Hilbert spaces provide a different source of
rigidity. Whether the Kalton--Peck space $Z_2$ \cite{KP} is isomorphic to its
hyperplanes was a long-standing problem, conjectured negatively by
Johnson, Lindenstrauss and Schechtman \cite[Section~5]{JLS80} and recently
solved by
Das, Ferenczi and Rosendal \cite{DFR}. But $Z_2$ is not asymptotically
Hilbertian either: its natural basis spans a non-Hilbertian Orlicz sequence
space \cite{KP}.

The space $\Z$ combines the two features. Like $T^2$, it is asymptotically
Hilbertian; we deduce this in Section~\ref{sec:classification} from the fact that
the complex space $Z(T^2)$ is a weak Hilbert space \cite{JS}. At the same
time, $\Z$ is a nontrivial twisted Hilbert space, an extension
\[
  0\longrightarrow \ell_2\longrightarrow \Z\longrightarrow \ell_2\longrightarrow 0
\]
whose quotient map is strictly singular. This property is used twice
below: it excludes complemented copies of $\ell_2$ in $\Z$ (Theorem~D),
and it is the input for the compact discrepancy theorem behind the linear
rigidity (Theorem~C). The twisting is responsible both for
the main difficulty in the uniform stabilization of $\Z$ and for the linear
rigidity which produces the third type.

\subsection*{The linear structure of $\Z$}

The distinction between $\Z$ and $\Z\oplus\mathbb{R}$ follows from a
parity criterion which applies to a whole class of twisted Hilbert
spaces. Recall that a real Banach space is \emph{even}, in the sense of
Ferenczi and Galego \cite{FG}, if it admits a complex structure but none
of its hyperplanes does. The space $\Z$ is built from the lattice $T^2$,
and the parity argument uses only three properties of the underlying
lattice. Let $X$ be a reflexive Banach sequence lattice
with a normalized $1$-unconditional basis $(e_k)$, and let
$Z_{\mathbb R}(X)$ be the real form of the derived space of $(X,X^*)$ at
$\theta=1/2$; thus $\Z=Z_{\mathbb R}(T^2)$. We consider three conditions:
\begin{enumerate}
\item[\textup{($\alpha$)}] there is $K$ such that
$K^{-1}\|\sum_n\|x_n\|e_{k_n}\|\le\|\sum_nx_n\|\le K\|\sum_n\|x_n\|e_{k_n}\|$
whenever $(x_n)$ are successive blocks and the sets
$\supp x_n\cup\{k_n\}$ are successive;
\item[\textup{($\beta$)}] the basis is equivalent to its subsequences $(e_{2n})$ and
$(e_{2n-1})$;
\item[\textup{($\gamma$)}] no subsequence of $(e_k)$ is equivalent to the unit vector basis
of $\ell_2$.
\end{enumerate}
Under ($\alpha$), condition ($\gamma$) is equivalent to the strict singularity of the
quotient map of $Z_{\mathbb R}(X)$ (Proposition~\ref{prop:singular}).

\begin{theoremB}
If $X$ satisfies \textup{($\alpha$)}--\textup{($\gamma$)}, then $Z_{\mathbb R}(X)$ is
even.
\end{theoremB}

Conditions ($\alpha$)--($\gamma$) hold for the convexifications $T^p$,
$1\le p<\infty$, and for $X=\ell_p$, $1<p<\infty$, $p\ne2$, in which case
$Z_{\mathbb R}(\ell_p)$ is the real Kalton--Peck space $Z_2$
(Corollary~\ref{cor:even-examples}). In particular, $\Z$ is even and
$\Z\not\simeq\Z\oplus\mathbb{R}$. Since $\Z\simeq\Z\oplus\mathbb{R}^2$
(Corollary~\ref{cor:shift}), the finite-dimensional modifications of $\Z$
fall into exactly two isomorphism classes.

Das, Ferenczi and Rosendal proved that $Z_2$ is even \cite{DFR}, by a
symplectic--Fredholm argument based on a Fredholm theorem for operators on
$Z_2$ due to Castillo, Gonz\'alez and Pino \cite{CGP}; they observe that
this Fredholm input seems specific to $Z_2$. We follow the same symplectic
strategy, but replace the operator theory of $Z_2$ by arguments which use
only ($\alpha$)--($\gamma$). The key step is the following theorem, in which $T^+$
denotes the adjoint of $T$ with respect to the canonical symplectic form
of $Z_{\mathbb R}(X)$.

\begin{theoremC}
If $X$ satisfies \textup{($\alpha$)}--\textup{($\gamma$)}, then $I+T^+T$ is Fredholm
for every bounded operator $T$ on $Z_{\mathbb R}(X)$.
\end{theoremC}

Theorem~B is deduced from Theorem~C by a self-contained parity argument,
which does not rely on the results of \cite{DFR}. In particular,
Theorem~B gives a new proof of the theorem of Das, Ferenczi and
Rosendal.

Our analysis of complemented subspaces applies to all convexifications of
Tsirelson's space. The following result is the analogue for $Z(T^p)$ of
the corresponding theorem for the Kalton--Peck space
\cite[Theorem~16.16]{BL}.

\begin{theoremD}
Let $1\le p<\infty$. Every infinite-dimensional complemented subspace $W$
of $Z(T^p)$ contains a subspace isomorphic to $Z(T^p(\mathbb M))$, for some
infinite $\mathbb M\subseteq\mathbb N$, which is complemented in $Z(T^p)$.
In particular, $Z(T^p)$ contains no complemented copy of $\ell_2(\mathbb C)$.
\end{theoremD}

\subsection*{Strategy}

The proof of Theorem~A has three components.
\begin{enumerate}[label=\textup{(\arabic*)}, leftmargin=*]
\item \emph{Complemented subspaces.} Analytic families of operators, bounded
at both endpoints of the interpolation couple, give bounded projections
of $Z(T^p)$ onto twisted block subspaces isomorphic to
$Z(T^p(\mathbb M))$. Together with the strict singularity of the
quotient map, which Proposition~\ref{prop:singular} derives from a block
formula for the Lozanovski\u{\i} centralizer and Kalton's uniqueness
theorem, this yields Theorem~D along the lines of
\cite[Theorem~16.16]{BL}. In particular, $\Z$ has no complemented copy
of $\ell_2$.
\item \emph{Uniform stabilization.} The generalized Mazur maps used in
\cite{JLS} for $T^2$ are replaced by homeomorphisms between $\ell_2$ and
coordinate blocks of $\Z$, built from minimum-norm analytic selectors and
controlled uniformly by a concavity estimate for far tails of $T^2$.
These block maps are glued across scales by a stabilization theorem for
unconditional decompositions (Theorem~\ref{thm:quantitative-real-gluing}).
\item \emph{Linear rigidity.} The duality between $X$ and $X^*$ induces a
strong symplectic form on $Z_{\mathbb R}(X)$. Theorem~C rests on a local
triangular regularization and a compact discrepancy theorem, in the
spirit of \cite[Section~5]{JLS80}: for an
operator which respects the canonical extension, the operators induced
on the kernel and on the quotient differ by a compact operator.
Theorem~B follows from Theorem~C and a mod~$2$ invariance principle for
paths of Fredholm alternating forms.
\end{enumerate}

\subsection*{Organization}

Section~\ref{sec:prelim} collects the necessary background on Tsirelson
spaces and derived spaces. Section~\ref{sec:operators} contains a
singularity criterion for derived spaces of sequence lattices, the
structure of complemented subspaces and the proof of Theorem~D.
Section~\ref{sec:uniform} proves that $\Z\simeq_u\Z\oplus\ell_2$; the
uniform estimates for Tsirelson blocks used there are proved in
Appendix~\ref{app:blocks}, and the estimates for the gluing construction in
Appendix~\ref{app:uniform-estimates}. Section~\ref{sec:uniform} is the most
technical part of the paper, and the rest of the paper uses only its final
result, Theorem~\ref{thm:absorb}; a reader interested mainly in the
linear rigidity may proceed directly from Section~\ref{sec:operators} to
Section~\ref{sec:classification}. Section~\ref{sec:classification} reduces the uniform
class of $\Z$ to three candidates; as a by-product, it identifies the
uniform quotients of $\Z$ with the linear quotients of $\Z\oplus\ell_2$,
and shows that $\Z$ is not determined by its pavings or by its
finite-dimensional subspaces in the sense of \cite{JLS}.
Section~\ref{sec:rigidity} establishes Theorems~C and~B; the even spaces
obtained there include the real forms $Z_{\mathbb R}(T^p)$, in particular
$\Z$, and the Kalton--Peck space $Z_2$, and $\Z$ is isomorphic to none of
the others.
Section~\ref{sec:three-structures} completes the proof of Theorem~A and
discusses some open problems.

\section{Preliminaries}
\label{sec:prelim}
We fix notation and recall the Tsirelson spaces and the derived spaces
used throughout. The uniform estimates for far tails of $T^2$ needed in
Section~\ref{sec:uniform} are collected in Appendix~\ref{app:blocks}.

\noindent\textit{Conventions and background.}
The letter $X$ always denotes the real sequence lattice of
Subsection~\ref{subsec:real-derived-spaces}, and $A$ an auxiliary complex
sequence lattice, as in the general definitions of that subsection, in
Section~\ref{sec:uniform} and in Appendix~\ref{app:blocks}; the letters
$E,F,W,Y$ denote Banach spaces over $\mathbb R$ or $\mathbb C$ as
specified; $E\oplus F$ denotes a direct sum with any equivalent product
norm, and $E\oplus_2F$ the sum with the Euclidean norm
$(\|e\|^2+\|f\|^2)^{1/2}$; spaces are real unless explicitly declared
complex. Our principal spaces are separable, although the auxiliary
statements about arbitrary Banach spaces do not assume separability.
We write $c_{00}$ for the space of finitely supported scalar
sequences over the field under consideration, $\ell_2$ for the real
Hilbert sequence space, and $\ell_2(\mathbb C)$ for the complex one.
For indexed families of vectors $(v_j)_{j\in I}$ or subspaces
$(E_j)_{j\in I}$, the brackets $[v_j]_{j\in I}$ and
$[E_j]_{j\in I}$ denote their closed linear spans. Coordinate index sets $\mathbb M,\mathbb M_n$ are subsets of $\mathbb N$;
we specify when they must be infinite. Complexification is used as an auxiliary tool in
the interpolation arguments. Equivalences between sequence-lattice
norms always refer to the \emph{identity on $c_{00}$}, preserving the
coordinate projections and conjugations.

For Banach spaces $E,F$, let $\mathcal L(E,F)$ be the bounded linear
operators, $\mathcal K(E,F)$ the compact operators, and
$\mathcal{SS}(E,F)$ the strictly singular operators, with the
usual operator norm. We write $\mathcal L(E)=\mathcal L(E,E)$,
and similarly for the two operator ideals. For background on
Tsirelson space and sequence-space methods, see \cite{CS,LinTz};
for complex interpolation, see \cite{BeLo,KaMS}. The construction
and centralizers of derived twisted Hilbert spaces are recalled
below, with further background in \cite{RW,Kal92,JS,CCS}.

\subsection{Tsirelson spaces}\label{subsec:tsirelson}

Let $\mathcal S_1=\{F\subset\mathbb N: 0<|F|\le\min F\}\cup\{\varnothing\}$.
We denote by $T=T[\mathcal S_1,1/2]$ the Figiel--Johnson space
\cite{FJ}, the dual of Tsirelson's original space \cite{Tsi},
that is, the completion of $c_{00}$ for the implicit lattice norm
\[
 \|x\|_T=\max\left\{\|x\|_\infty,
 \frac12\sup\left\{\sum_{j=1}^m\|E_jx\|_T:
 E_1<\cdots<E_m,\quad m\le\min E_1\right\}\right\}.
\]
(The supremum runs over families of nonempty finite sets.)
This is a $1$-unconditional sequence-lattice norm.
For $1\le p<\infty$ we write
\[
 \|x\|_{T^p}=\bigl\||x|^p\bigr\|_T^{1/p}.
\]
For any infinite $\mathbb M\subseteq\mathbb N$, we write
\[
 T^p(\mathbb M)=[e_j]_{j\in\mathbb M}
 \subseteq T^p,
\]
with the inherited norm. The corresponding dual coordinate lattice
is canonically identified with $T^p(\mathbb M)^*$ via restriction.
Our derived space will be formed from $T^2$, with its original norm.

\Needspace{9\baselineskip}

\subsection{Derived spaces, centralizers, and real forms}\label{subsec:real-derived-spaces}

We first recall the general definitions for an auxiliary complex
lattice $A$; they will be applied to the complexification of the real
lattice $X$ below, and in Section~\ref{sec:uniform} to coordinate blocks
of $T^2$ and their renormings. Let $A$ be a reflexive complex Banach
sequence lattice, with coordinate conjugation isometric on $A$ and $A^*$.
We use the compatible couple $(A,A^*)$ in the canonical coordinate
pairing. By Calder\'on's formula
$[A_0,A_1]_\theta=A_0^{1-\theta}A_1^{\theta}$ for lattices with order
continuous norms \cite{Cal}, and Lozanovski\u{\i}'s factorization
$A^{1/2}(A^*)^{1/2}=\ell_2$ \cite{Loz} (see also \cite{KaMS}),
\[
 [A,A^*]_{1/2}=\ell_2(\mathbb C)
\]
isometrically in the canonical normalization.

Let $\mathbb S=\{z\in\mathbb C:0\le\Re z\le1\}$.
The Calder\'on class $\mathcal F_\infty(A,A^*)$ consists of bounded,
continuous functions on $\mathbb S$ with values in $A+A^*$,
analytic on its interior, whose boundary traces belong to $A$ and
$A^*$, respectively, with norm
\[
 \|f\|_{\mathcal F_\infty}
 =\max\left\{\sup_{t\in\mathbb R}\|f(it)\|_A,
            \sup_{t\in\mathbb R}\|f(1+it)\|_{A^*}\right\}.
\]
We also use the $L_2$ boundary model $\mathcal F_2(A,A^*)$, the
completion with respect to
\[
 \|f\|_{\mathcal F_2}^2
 =\int_{\mathbb R}\|f(it)\|_A^2\,d\mu_0(t)
  +\int_{\mathbb R}\|f(1+it)\|_{A^*}^2\,d\mu_1(t),
\]
where $\mu_0,\mu_1$ are the harmonic measures of the two boundary lines
at $1/2$, of masses $1/2$ each. We use the standard admissibility
conventions for Calder\'on strip functions (see \cite[Chapter~4]{BeLo}),
normalized so that, for $j\in\{2,\infty\}$, evaluation
$\delta_{1/2}f=f(1/2)$ is a metric quotient of $\mathcal F_j(A,A^*)$
onto $\ell_2(\mathbb C)$. Write $\delta'_{1/2}f=f'(1/2)$.
The first-order derived space $d_{\mathcal F_j}(A)$ consists of
the jets $(y,x)=(\delta'_{1/2}f,\delta_{1/2}f)$, equipped with the quotient norm
\begin{equation}\label{eq:jet-def}
 \|(y,x)\|_{d_{\mathcal F_j}(A)}
 =\inf\bigl\{\|f\|_{\mathcal F_j}:
     f(1/2)=x,\ f'(1/2)=y\bigr\}.
\end{equation}
The derived spaces studied in this paper are those of $\mathcal F_\infty$;
the class $\mathcal F_2$ is used only for the uniform estimates of
Section~\ref{sec:uniform}, and the two quotient norms are uniformly
equivalent (Appendix~\ref{app:blocks}, \eqref{eq:F2Finfty}). We shall repeatedly use the following
elementary estimate.

\begin{lemma}\label{lem:derivative}
Let $j\in\{2,\infty\}$ and let $g\in\mathcal F_j(A,A^*)$ satisfy
$g(1/2)=0$. Then $\|g'(1/2)\|_2\le2\|g\|_{\mathcal F_j}$.
\end{lemma}
\begin{proof}
The function $\tilde g(z)=g(z)/(z-1/2)$ belongs to
$\mathcal F_j(A,A^*)$, and $\|\tilde g\|_{\mathcal F_j}\le2\|g\|_{\mathcal F_j}$
because $|z-1/2|\ge1/2$ on the boundary of $\mathbb S$. Since
$\tilde g(1/2)=g'(1/2)$ and evaluation at $1/2$ is contractive, the
estimate follows.
\end{proof}

Put $c_a=1+e^{1/2}$ and $\chi(z)=e^{z-1/2}-1$. Then $|\chi|\le c_a$ on
the boundary of $\mathbb S$, $\chi(1/2)=0$ and $\chi'(1/2)=1$. If $f$
lifts $h\in\ell_2(\mathbb C)$, then $\chi f$ lifts the jet $(h,0)$.
Together with Lemma~\ref{lem:derivative}, this gives, for $j\in\{2,\infty\}$,
\begin{equation}\label{eq:kernel-jets}
 \tfrac12\|h\|_2\le\|(h,0)\|_{d_{\mathcal F_j}(A)}\le c_a\|h\|_2 .
\end{equation}

\noindent\textit{The derived spaces of a lattice.}
Let $X$ be a reflexive real Banach sequence
lattice with a normalized $1$-unconditional basis $(e_k)$; its dual
$X^*$ is a lattice of the same kind, with the dual basis. We form the
couple of complexifications $X_{\mathbb C}$, $(X^*)_{\mathbb C}$ and write
\[
 Z(X):=d_{\mathcal F_\infty}(X_{\mathbb C})
\]
for the complex derived space. Coordinatewise conjugation induces an
isometric conjugate-linear involution on $Z(X)$; its real fixed-point
space
\[
 Z_{\mathbb R}(X)=\bigl\{z\in Z(X):\overline z=z\bigr\},
\]
with the induced quotient norm, is the \emph{real form} of $Z(X)$. Our
principal space is
\[
 Z:=Z_{\mathbb R}(T^2),
\]
the real form of $Z(T^2)$, where $T^2$ carries its canonical basis. We
use throughout the jet convention $(y,x)=(f'(1/2),f(1/2))$.

There is a classical description of the same derived space by a
centralizer. Following Kalton \cite{Kal92}, a \emph{centralizer} is a
homogeneous map $\Phi$ from $\ell_2(\mathbb C)$ to the space of all
scalar sequences such that
$\|\Phi(ax)-a\Phi(x)\|_2\le C\|a\|_\infty\|x\|_2$ for all bounded
sequences $a$ and all $x\in\ell_2(\mathbb C)$; the centralizers used in
this paper are all of the following form. A bounded homogeneous selection $B_\infty$ of the
evaluation map $\delta_{1/2}$ gives the centralizer
$x\mapsto\delta'_{1/2}B_\infty(x)$ and represents the derived extension
as a twisted sum: $(y,x)$ is admissible precisely when
$y-\delta'_{1/2}B_\infty(x)\in\ell_2(\mathbb C)$, with the corresponding
twisted quasi-norm equivalent to \eqref{eq:jet-def}.
This is the standard derived-space/centralizer correspondence
\cite[Proposition~1]{JS}, \cite[Section~7]{CCS}; different bounded
homogeneous selections give equivalent twisted models of the same
extension.

\noindent\textit{The Lozanovski\u{\i} centralizer.}
For $x\in\ell_2(\mathbb C)$ with $\|x\|_2=1$, fix a normalized
Lozanovski\u{\i} factorization $|x|^2=ab$, with $a\in X$, $b\in X^*$,
$a,b\ge0$ supported on $\supp x$ and $\|a\|_X=\|b\|_{X^*}=1$, chosen
depending only on $|x|$, and take the analytic lift
\[
 f_x(z)=\operatorname{sgn}(x)\,a^{1-z}b^z,
 \qquad \Omega(x)=f_x'(1/2).
\]
Extend by positive homogeneity. Thus $\|f_x\|_{\mathcal F_\infty}=\|x\|_2$,
the Lozanovski\u{\i} centralizer $\Omega$ is homogeneous and
support-preserving, $\Omega(e_k)=0$, and $\Omega$ maps real sequences to
real sequences. It gives the twisted representation
\[
 Z(X)=\bigl\{(y,x):x\in\ell_2(\mathbb C),\quad
 y-\Omega(x)\in\ell_2(\mathbb C)\bigr\},
\]
with equivalent quasi-norm
\begin{equation}\label{eq:quasi}
 \|(y,x)\|_{\Omega}=\|y-\Omega(x)\|_2+\|x\|_2 ;
\end{equation}
the real form is described in the same way by real sequences. We retain
the original Banach quotient norm whenever quantitative isometry
matters.

The real form fits into the canonical exact sequence
\begin{equation}\label{eq:extension}
0\longrightarrow \elltwo\xrightarrow{i}Z_{\mathbb R}(X)\xrightarrow{q}\elltwo
\longrightarrow0,
\end{equation}
where $i(h)=(h,0)$ and $q(y,x)=x$; the same formulas give the complex
sequence for $Z(X)$. See also \cite[Sections~8--10]{KaMS} for the
extension interpretation.

Put $v_{2k-1}=(e_k,0)$ and $v_{2k}=(0,e_k)$. By
\cite[Proposition~1(i)]{JS3}, $(v_j)$ is a basis of $Z(X)$. Grouping it
in pairs gives a two-dimensional FDD $E_k=[v_{2k-1},v_{2k}]$ of $Z(X)$,
whose projection onto a coordinate set $I\subseteq\mathbb N$ is the
lifting $\widehat P_I(y,x)=(P_Iy,P_Ix)$ of the coordinate projection.
This FDD is unconditional, as for $Z_2$
\cite[Remark at the end of Section~6]{KP}; here this follows from
Lemma~\ref{lem:lift} below, since the coordinate projections are
contractive on $X$ and on $X^*$. Since conjugation commutes with these
projections, the same holds for $Z_{\mathbb R}(X)$.

For $\mathbb M\subseteq\mathbb N$, finite or infinite, put
$X(\mathbb M)=[e_k]_{k\in\mathbb M}$. By $1$-unconditionality, the norms
of $X$ and $X(\mathbb M)$ coincide on sequences supported on $\mathbb M$,
and so do those of $X^*$ and $X(\mathbb M)^*$. Hence the restriction of
$\Omega$ to such sequences is the Lozanovski\u{\i} centralizer of the
coordinate couple, and, since coordinate projections are contractive on
both endpoints, $Z(X(\mathbb M))$ is canonically identified with the
supported-jet subspace of $Z(X)$. We write $Z_{\mathbb M}$ for its real
form $Z_{\mathbb R}(X(\mathbb M))$, with canonical maps $i_{\mathbb M}$
and $q_{\mathbb M}$, the restrictions of $i$ and $q$. In Sections~\ref{sec:uniform}
and~\ref{sec:classification}, $X=T^2$, so that $Z_{\mathbb M}$ is a
complemented subspace of $Z$.

\medskip
\noindent\textit{Conventions for the sequel.}
\begin{itemize}
\item The twisted descriptions of derived spaces by centralizers give
equivalent quasi-norms, which we use freely in place of the quotient
norms.
\item Sections~\ref{sec:operators} and~\ref{sec:rigidity} use the
Lozanovski\u{\i} centralizer $\Omega$ defined above.
\item Section~\ref{sec:uniform} and Appendix~\ref{app:blocks} use the
minimum-norm centralizers $\Omega_2$ introduced in
Subsection~\ref{subsec:block-data}.
\item We use $\omega$ for moduli of continuity and $\sigma$ for the
symplectic form of Section~\ref{sec:rigidity}.
\end{itemize}

\section{Complemented subspaces of derived Tsirelson spaces}
\label{sec:operators}
This section studies operators on $Z(T^p)$ through the structure
of their complemented subspaces. Block estimates provide controlled
copies of coordinate derived spaces, and analytic retractions make
these copies complemented. The same analytic families give a criterion
for the strict singularity of the quotient map of a derived space. We then
deduce the absence of complemented
Hilbert spaces, transfer this conclusion to the real form, and establish
the finite-codimensional shift properties used later.

\subsection{Notation and the block estimates}
Fix $1\le p<\infty$. Except in Subsections~\ref{subsec:singular}
and~\ref{subsec:shifts}, in this section $X=T^p$; thus $Z(X)=\Zp$, and
$\Omega$ is the Lozanovski\u{\i} centralizer of
Subsection~\ref{subsec:real-derived-spaces}. Throughout this section,
$\|\cdot\|$ denotes the twisted quasi-norm \eqref{eq:quasi}, and
$\|\cdot\|_2$ is reserved for the Hilbert norm. The quasi-norm is
equivalent to a Banach norm, and boundedness and strict singularity are
unaffected by this choice of equivalent topology.

We begin with the block-stability property of Tsirelson space used in
this section. The canonical basis of $T$ is block-stable: there is $K\ge1$ such
that for every sequence of successive, finitely supported blocks $z_n$
and representative indices $k_n$ for which the sets
$\supp z_n\cup\{k_n\}$ are successive,
\begin{equation}\label{eq:blockT}
K^{-1}\Big\|\sum_n\|z_n\|_T e_{k_n}\Big\|_T
\le\Big\|\sum_n z_n\Big\|_T
\le K\Big\|\sum_n\|z_n\|_T e_{k_n}\Big\|_T.
\end{equation}
This representative-index version, often called property (T.d),
allows $k_n$ to lie outside $\supp z_n$; it will be used in the
triangular argument of Section~\ref{sec:rigidity}.
See \cite[Proposition~7.1]{BCLT} and
\cite[Section~2, property~(T.d)]{AlbiacAnsorena}.

\begin{lemma}\label{lem:block}
Let $X=T^p$ and set $K_p=K^{1/p}$. For any successive blocks $x_n\in X$ and representative indices
$k_n$ such that the sets $\supp x_n\cup\{k_n\}$ are successive,
\begin{equation}\label{eq:blockXp}
K_p^{-1}\Big\|\sum_n\|x_n\|_X e_{k_n}\Big\|_X
\le \Big\|\sum_nx_n\Big\|_X
\le K_p\Big\|\sum_n\|x_n\|_X e_{k_n}\Big\|_X.
\end{equation}
The corresponding estimate holds in $X^*$ for successive blocks
$x_n^*$ and representatives satisfying the same order condition,
with the dual coordinate vectors $e_{k_n}^*$ and the same constant $K_p$.
\end{lemma}
\begin{proof}
Because the supports are disjoint,
$|\sum_nx_n|^p=\sum_n|x_n|^p$. Apply \eqref{eq:blockT}
to the successive positive blocks $|x_n|^p$ and take $p$th roots.

For the dual statement it suffices first to consider normalized,
finitely supported successive blocks $x_n^*\in X^*$, supported on
intervals $I_n$ for which $I_n\cup\{k_n\}$ are successive. Choose $x_n\in X(I_n)$ such that
$\|x_n\|_X=1$ and $x_n^*(x_n)=1$; such a choice is possible by
finite dimensionality (adjusting phases in the complex case). With
$\mathbb M=\{k_n\}$, define
\[
V:X(\mathbb M)\to X,\quad Ve_{k_n}=x_n,
\qquad
S:X\to X(\mathbb M),\quad Sx=\sum_nx_n^*(P_{I_n}x)e_{k_n}.
\]
By \eqref{eq:blockXp}, $\|V\|\le K_p$. Furthermore
$|x_n^*(P_{I_n}x)|\le\|P_{I_n}x\|_X$, hence monotonicity,
\eqref{eq:blockXp}, and the contractivity of coordinate projections give
\[
\|Sx\|_{X(\mathbb M)}\le
\Big\|\sum_n\|P_{I_n}x\|_X e_{k_n}\Big\|_{X(\mathbb M)}
\le K_p\Big\|\sum_nP_{I_n}x\Big\|_X\le K_p\|x\|_X.
\]
Since the supports are disjoint, $SV=I_{X(\mathbb M)}$. Thus
$S^*e_{k_n}^*=x_n^*$, and $V^*S^*=I_{X(\mathbb M)^*}$.
Applying these identities gives
\[
K_p^{-1}\Big\|\sum_n a_ne_{k_n}^*\Big\|_{X(\mathbb M)^*}
\le\Big\|\sum_n a_nx_n^*\Big\|_{X^*}
\le K_p\Big\|\sum_n a_ne_{k_n}^*\Big\|_{X(\mathbb M)^*}.
\]
Scaling each $x_n^*$ proves the general case. All computations are
initially on finite sums; the extensions follow by density.
\end{proof}

The following elementary observation produces operators on derived
spaces from coordinate operators acting compatibly on both endpoints
of the interpolation couple.

\begin{lemma}\label{lem:lift}
Let $\mathbb M_1,\mathbb M_2\subseteq\mathbb N$, and let $L$ be a linear
map from finitely supported sequences on $\mathbb M_1$ to sequences on
$\mathbb M_2$ which extends to bounded operators
$L_0:X(\mathbb M_1)\to X(\mathbb M_2)$ and
$L_1:X(\mathbb M_1)^*\to X(\mathbb M_2)^*$. Then
\[
 \widehat L(y,x)=(Ly,Lx)
\]
defines a bounded operator
$\widehat L:Z(X(\mathbb M_1))\to Z(X(\mathbb M_2))$, with
$\|\widehat L\|\le\max\{\|L_0\|,\|L_1\|\}$ for the quotient norms, such
that
\[
 \widehat L\,i_{\mathbb M_1}=i_{\mathbb M_2}L,\qquad
 q_{\mathbb M_2}\widehat L=Lq_{\mathbb M_1}.
\]
If $L$ has real coefficients, then $\widehat L$ commutes with
conjugation and restricts to the real derived spaces.
\end{lemma}
\begin{proof}
The operators $L_0$ and $L_1$ agree on finitely supported sequences,
and hence define a single operator from
$X(\mathbb M_1)+X(\mathbb M_1)^*$ to $X(\mathbb M_2)+X(\mathbb M_2)^*$.
If $F$ is an admissible analytic function for the couple on
$\mathbb M_1$, then $LF$ is admissible for the couple on $\mathbb M_2$,
\[
 \|LF\|_{\mathcal F_\infty}\le\max\{\|L_0\|,\|L_1\|\}\,\|F\|_{\mathcal F_\infty},
\]
and $(LF)(1/2)=LF(1/2)$, $(LF)'(1/2)=LF'(1/2)$. Taking infima over
representatives gives the boundedness of $\widehat L$; in particular, $L$
is bounded on $[X(\mathbb M_1),X(\mathbb M_1)^*]_{1/2}=\elltwo(\mathbb M_1)$.
The two identities follow from $i(h)=(h,0)$ and $q(y,x)=x$. If $L$ has
real coefficients, it commutes with coordinatewise conjugation, and so
does $\widehat L$.
\end{proof}

Lemma~\ref{lem:lift} applies, in particular, to coordinate reindexings,
shifts, sign changes and diagonal multipliers which are bounded on $X$
and on $X^*$. We record one instance, used in Section~\ref{sec:rigidity}
to construct symplectically orthogonal copies of $Z$.

\begin{lemma}\label{lem:evenodd-transport}
Put $\mathbb M^0=\{2n:n\ge1\}$ and
$\mathbb M^1=\{2n-1:n\ge1\}$, the even and odd integers, and define
$r_0e_n=e_{2n}$ and $r_1e_n=e_{2n-1}$.
For $j\in\{0,1\}$, the map
$r_j$ is an isomorphism of $T^2$ onto $T^2(\mathbb M^j)$ and of
$(T^2)^*$ onto $T^2(\mathbb M^j)^*$. Consequently
\[
 R_j:Z\longrightarrow Z_{\mathbb M^j},\qquad
 R_j(y,x)=(r_j y,r_j x),
\]
is an isomorphism.
\end{lemma}
\begin{proof}
The canonical Tsirelson basis is equivalent to its even and odd
subsequences by the standard subsequence/block estimates
(cf. \cite[proof of Proposition~7.14]{JLS}, \cite{CS,BCLT});
the equivalence passes to $T^2$ by $2$-convexification, and to the
dual by duality. Lemma~\ref{lem:lift}, applied to $r_j$ and to its
inverse, gives the assertion, since $r_j$ has real coefficients.
\end{proof}

\subsection{Analytic retractions onto twisted block subspaces}

For a normalized successive block sequence
$\mathbf u=(u_n)_{n\ge1}$ in $\elltwo$, set
\[
Z_p[\mathbf u]
=\bigl[(u_n,0),(\Omega(u_n),u_n)\bigr]_{n\ge1}
\subseteq Z(T^p).
\]
This notation denotes a concrete twisted block subspace, as opposed
to the derived space $Z(X)$ of an interpolation couple. We now show
that $Z_p[\mathbf u]$ is complemented in $Z(T^p)$ and isomorphic to a
coordinate derived space, by constructing a bounded left inverse on the
entire ambient space, with simultaneous control of both interpolation
endpoints.

\begin{lemma}\label{lem:analytic-retract}
Let $1\le p<\infty$, let $X=T^p$, and let
$\mathbf u=(u_n)$ be a normalized successive sequence of finitely
supported blocks of $\elltwo$. Choose $k_n\in\supp u_n$ and put
$\mathbb M=\{k_n:n\ge1\}$. There exist bounded operators
\[
\widehat B_u:Z(X(\mathbb M))\longrightarrow Z(X),\qquad
\widehat R_u:Z(X)\longrightarrow Z(X(\mathbb M))
\]
such that
\[
\widehat R_u\widehat B_u=I_{Z(X(\mathbb M))},\qquad
\operatorname{ran}\widehat B_u=Z_p[\mathbf u].
\]
The operator norms are bounded in terms of $p$ and the block-stability
constant, independently of the blocks.
\end{lemma}
\begin{proof}
All calculations begin on finite coordinates and jets, with constants
independent of their number. Put $X_0=X$ and $X_1=X^*$.
For each $u_n$ let
\[
 |u_n|^2=a_nb_n,\qquad \|a_n\|_X=\|b_n\|_{X^*}=1,
\]
be the normalized Lozanovski\u{\i} factorization fixed in the definition
of $\Omega$; thus $a_n,b_n\ge0$ have support in $\supp u_n$.
Let $\operatorname{sgn}u_n$ be the coordinatewise phase of $u_n$ (its sign
for real blocks), and set
\[
 f_n(z)=\operatorname{sgn}(u_n)\, a_n^{1-z}b_n^z,\qquad
 g_n(z)=\overline{\operatorname{sgn}(u_n)}\,a_n^zb_n^{1-z},
\]
with both expressions zero off the support. The bilinear coordinate
pairing and disjointness of the supports give
\begin{equation}\label{eq:analytic-biorth}
 \langle f_n(z),g_m(z)\rangle=\delta_{nm}
 \qquad(0\le\Re z\le1).
\end{equation}
In particular, $f_n(1/2)=u_n$ and
$f_n'(1/2)=\Omega(u_n)$ by the definition of $\Omega$.

For finite coefficient vectors and coordinate vectors, define
\[
 B_u(z)c=\sum_n c_{k_n}f_n(z),\qquad
 R_u(z)x=\sum_n\langle x,g_n(z)\rangle e_{k_n}.
\]
This is the point where the Tsirelson structure enters: the block
estimate of Lemma~\ref{lem:block} compares a sum of successive blocks
with the sum of their representatives. Let $c$ be finitely supported on
$\mathbb M$. The imaginary powers only change coordinate phases, so
$|f_n(it)|=a_n$ and $|f_n(1+it)|=b_n$. Hence the vectors
$c_{k_n}f_n(it)$ are successive blocks of $X$-norm $|c_{k_n}|$, with
representatives $k_n\in\supp u_n$, and the upper estimate in
Lemma~\ref{lem:block} gives
\[
 \|B_u(it)c\|_X=\Big\|\sum_nc_{k_n}f_n(it)\Big\|_X
 \le K_p\Big\|\sum_n|c_{k_n}|e_{k_n}\Big\|_X=K_p\|c\|_{X(\mathbb M)} ,
\]
the last equality by $1$-unconditionality. In the same way, the dual
block estimate gives $\|B_u(1+it)c\|_{X^*}\le K_p\|c\|_{X(\mathbb M)^*}$.
Thus, for $j=0,1$,
\[
\sup_{t\in\mathbb R}\|B_u(j+it)\|_{\mathcal L(X_j(\mathbb M),X_j)}\le K_p.
\]
The same computation with the blocks $g_n$, followed by taking adjoints
(using reflexivity), gives
\[
\sup_{t\in\mathbb R}\|R_u(j+it)\|_{\mathcal L(X_j,X_j(\mathbb M))}\le K_p.
\]
For a function $F$ in the Calder\'on class of the coordinate couple we
write $(B_uF)(z)=B_u(z)F(z)$, and similarly for $R_u$. If $F$ is finitely
supported, $(B_uF)(z)=\sum_nF_{k_n}(z)f_n(z)$, where $F_k$ denotes the
$k$-th coordinate of $F$, is a finite sum of products of analytic
functions, and the endpoint bounds give $\|B_uF\|\le K_p\|F\|$. By
density, $F\mapsto B_uF$ extends to a bounded operator between the
Calder\'on classes, and the same holds for $R_u$ and for the
$\mathcal F_2$ variants, where one integrates the same endpoint
inequalities.

As in Lemma~\ref{lem:lift}, the hat denotes the induced operator on
derived spaces. Since $B_u$ depends on $z$, the jet of $B_uF$ is given
by the product rule, and depends only on the jet
$(y,x)=(F'(1/2),F(1/2))$ of $F$:
\[
 \widehat B_u(y,x)=\bigl(B_u(1/2)y+B_u'(1/2)x,\;B_u(1/2)x\bigr),
\]
and similarly for $\widehat R_u$. The bound $\|B_uF\|\le K_p\|F\|$ gives
$\|\widehat B_u\|\le K_p$ for the quotient norms, and likewise for
$\widehat R_u$. Since \eqref{eq:analytic-biorth} gives
$R_u(z)B_u(z)=I$ on finite coefficients, we have $R_u(B_uF)=F$, and
passing to jets gives
\begin{equation}\label{eq:BR-jet-identity}
 \widehat R_u\widehat B_u=I_{Z(X(\mathbb M))}.
\end{equation}

Let $V_u:\elltwo(\mathbb M)\to\elltwo$ be the block isometry
$V_ue_{k_n}=u_n$. At $z=1/2$, $f_n(1/2)=u_n$ and $g_n(1/2)=\bar u_n$, the
coordinatewise complex conjugate of $u_n$. Since the pairing is
bilinear, $\langle x,\bar u_n\rangle$ is the Hilbert inner product of
$x$ and $u_n$, so $B_u(1/2)c=V_uc$ and $R_u(1/2)x=V_u^*x$ for finitely supported $c$
and $x$. Since moreover $B_u'(1/2)c=\sum_nc_{k_n}f_n'(1/2)
=\sum_nc_{k_n}\Omega(u_n)$, the jet formula reads
\[
 \widehat B_u(y,x)=\Bigl(V_uy+\sum_nx_{k_n}\Omega(u_n),\;V_ux\Bigr)
\]
on finitely supported jets. Applying the jet formula to kernel vectors
and then to quotient coordinates shows that
\begin{equation}\label{eq:retract-arrows}
\begin{aligned}
\widehat B_u i_K&=iV_u,&\quad q\widehat B_u&=V_uq_K,\\
\widehat R_u i&=i_KV_u^*,& q_K\widehat R_u&=V_u^*q.
\end{aligned}
\end{equation}
Finally the coordinate jets $v_{2k_n-1}$ and $v_{2k_n}$
span a dense subspace of $Z(X(\mathbb M))$; their images are
$(u_n,0)$ and $(\Omega(u_n),u_n)$, respectively. Hence
$\operatorname{ran}\widehat B_u=Z_p[\mathbf u]$.
The left inverse \eqref{eq:BR-jet-identity} makes the range closed
and yields the asserted uniform bounds.
\end{proof}

The constructions in the proof also respect the real forms of
the derived spaces.

\begin{remark}\label{rem:real-retract}
The preceding argument applies to the underlying real derived spaces.
Indeed, for real blocks $u_n$ the factorizations
$|u_n|^2=a_nb_n$ fixed in the definition of $\Omega$ have $a_n,b_n\ge0$ and real signs
$\operatorname{sgn}(u_n)\in\{-1,1\}$ on the nonzero coordinates. The analytic
families $B_u(z)$ and $R_u(z)$ then intertwine conjugation:
$B_u(\bar z)\bar x=\overline{B_u(z)x}$ and similarly for $R_u$.
Their first-jet operators therefore preserve the real forms. The
endpoint bounds and $R_u(z)B_u(z)=I$ pass unchanged to these restrictions,
including the four identities in \eqref{eq:retract-arrows}.
This is the real justification used subsequently in
Theorems~\ref{thm:compact} and~C.
\end{remark}

The bounded left inverse above makes the twisted block copy
complemented, and identifies it with a coordinate derived space.
\begin{corollary}\label{cor:blocks-complemented}
Let $\mathbf u=(u_n)$ be a normalized successive sequence of finitely
supported blocks of $\elltwo$, choose $k_n\in\supp u_n$, and put
$\mathbb M=\{k_n:n\ge1\}$. Then $Z_p[\mathbf u]$ is complemented in
$Z(T^p)$ and isomorphic to $Z(T^p(\mathbb M))$, with constants
depending only on $p$ and the block-stability constant $K$.
\end{corollary}
\begin{proof}
By \eqref{eq:BR-jet-identity}, $\widehat R_u\widehat B_u$ is the
identity of $Z(T^p(\mathbb M))$. Hence
$\|w\|\le\|\widehat R_u\|\,\|\widehat B_uw\|$ for every
$w\in Z(T^p(\mathbb M))$, so $\widehat B_u$ is an isomorphism onto its
range, which is $Z_p[\mathbf u]$ by Lemma~\ref{lem:analytic-retract}.
Moreover $P=\widehat B_u\widehat R_u$ satisfies
$P^2=\widehat B_u(\widehat R_u\widehat B_u)\widehat R_u=P$ and
$P\widehat B_u=\widehat B_u$, so $P$ is a bounded projection of
$Z(T^p)$ onto $Z_p[\mathbf u]$.
\end{proof}

\subsection{A singularity criterion}\label{subsec:singular}
In this subsection $X$ is a lattice as in
Subsection~\ref{subsec:real-derived-spaces} which satisfies the block
estimate ($\alpha$) of the Introduction with constant $K$. The proofs of
the dual part of Lemma~\ref{lem:block}, of Lemmas~\ref{lem:lift}
and~\ref{lem:analytic-retract}, and of Remark~\ref{rem:real-retract} use
only ($\alpha$), so they hold for $X$ with $K$ in place of $K_p$. Recall
from Subsection~\ref{subsec:real-derived-spaces} that $Z(X(\mathbb M))$
is the supported-jet subspace of $Z(X)$, with centralizer the
restriction of $\Omega$ and quotient map the restriction of $q$.

The next lemma compares $\Omega$ on a block subspace with the centralizer
of the corresponding coordinate couple.

\begin{lemma}\label{lem:block-formula}
Let $\mathbf u=(u_n)$ be a normalized successive sequence of finitely
supported blocks of $\ell_2(\mathbb C)$, choose $k_n\in\supp u_n$, put
$\mathbb M=\{k_n:n\ge1\}$, and let $V_u:\ell_2(\mathbb M)\to\ell_2$ be
the block isometry $V_ue_{k_n}=u_n$. For every finitely supported $c$ on
$\mathbb M$, the remainder
\[
 \mathcal R(c)=\Omega(V_uc)-V_u\Omega(c)-\sum_nc_{k_n}\Omega(u_n)
\]
satisfies $\|\mathcal R(c)\|_2\le2(1+K)\|c\|_2$.
\end{lemma}
\begin{proof}
All terms are homogeneous of degree one in $c$, so we may assume
$\|c\|_2=1$. Let $f$ be the Lozanovski\u{\i} lift of $c$, so that
$\|f\|_{\mathcal F_\infty}=1$, $f(1/2)=c$ and $f'(1/2)=\Omega(c)$.
Since $c$ is finitely supported on $\mathbb M$, so is $f(z)$ for every
$z$, with support in $\supp c$. Hence $F(z)=B_u(z)f(z)$ is defined,
with $B_u(z)$ the analytic family of the proof of
Lemma~\ref{lem:analytic-retract}, and the endpoint bounds obtained
there, which come from \textup{($\alpha$)}, give
$\|F\|_{\mathcal F_\infty}\le K$. By the definition of
$B_u$,
\[
 B_u(1/2)c=V_uc,\qquad
 B_u'(1/2)c=\sum_nc_{k_n}f_n'(1/2)=\sum_nc_{k_n}\Omega(u_n),
\]
and the product rule gives
\[
 F(1/2)=V_uc,\qquad
 F'(1/2)=B_u(1/2)f'(1/2)+B_u'(1/2)f(1/2)
 =V_u\Omega(c)+\sum_nc_{k_n}\Omega(u_n).
\]
Let $\widetilde f$ be the Lozanovski\u{\i} lift of $V_uc$, so that
$\|\widetilde f\|_{\mathcal F_\infty}=1$, $\widetilde f(1/2)=V_uc$ and
$\widetilde f'(1/2)=\Omega(V_uc)$. The function $H=\widetilde f-F$
satisfies $H(1/2)=0$, $\|H\|_{\mathcal F_\infty}\le1+K$ and
\[
 H'(1/2)=\Omega(V_uc)-V_u\Omega(c)-\sum_nc_{k_n}\Omega(u_n)=\mathcal R(c).
\]
By Lemma~\ref{lem:derivative},
$\|\mathcal R(c)\|_2\le2\|H\|_{\mathcal F_\infty}\le2(1+K)$.
\end{proof}

\begin{proposition}\label{prop:singular}
Let $X$ be a lattice as in Subsection~\ref{subsec:real-derived-spaces}
which satisfies \textup{($\alpha$)}. The following are equivalent:
\begin{enumerate}[label=\textup{(\roman*)}]
\item no subsequence of $(e_k)$ is equivalent to the unit vector basis of
$\ell_2$;
\item the quotient map $q:Z(X)\to\ell_2(\mathbb C)$ is strictly singular;
\item the quotient map $q:Z_{\mathbb R}(X)\to\ell_2$ of the real form is
strictly singular.
\end{enumerate}
\end{proposition}

The implication (i)$\Rightarrow$(ii) follows the proof given in
\cite{JS5} for $Z(T^2)$, where the last step uses the method of critical
points; here that step is replaced by Kalton's uniqueness theorem
\cite{Kal92}, in the form \cite[Corollary~1]{JS3}: if $Y$ is a lattice as
above, then $Z(Y)$ is isomorphic to a Hilbert space if and only if the
norm of $Y$ is equivalent to the norm of $\ell_2$.

\begin{proof}
We prove (i)$\Rightarrow$(ii)$\Rightarrow$(iii)$\Rightarrow$(i).

(ii)$\Rightarrow$(iii). The quotient map $q$ commutes with
conjugation. If $q$ is bounded below by $c>0$ on an
infinite-dimensional closed real subspace $W_0$ of $Z_{\mathbb R}(X)$,
then $W_0+iW_0$ is closed in $Z(X)$, since the real and imaginary
parts $z\mapsto(z+\bar z)/2$ and $z\mapsto(z-\bar z)/(2i)$ are bounded.
For $u,v\in W_0$ the real vectors $qu,qv$ satisfy
\[
 \|q(u+iv)\|_2^2=\|qu\|_2^2+\|qv\|_2^2\ge c^2(\|u\|^2+\|v\|^2)
 \ge\tfrac{c^2}{2}(\|u\|+\|v\|)^2 .
\]
Since $\|u+iv\|$ is bounded by a constant multiple of $\|u\|+\|v\|$,
$q$ is bounded below on $W_0+iW_0$.

(iii)$\Rightarrow$(i). Suppose that $(e_k)_{k\in\mathbb M}$ is equivalent
to the unit vector basis of $\ell_2$. Then the norms of $X(\mathbb M)$
and $X(\mathbb M)^*$ are equivalent to the norm of $\ell_2(\mathbb M)$, and
$Z(X(\mathbb M))$ is isomorphic to a Hilbert space by
\cite[Corollary~1]{JS3}. So is its real form, a closed subspace of
$Z_{\mathbb R}(X)$ on which $q$ restricts to the quotient map onto
$\ell_2(\mathbb M)$. A surjection of a Hilbert space onto
$\ell_2(\mathbb M)$ is bounded below on the orthogonal complement of its
kernel, for an equivalent Hilbertian norm; hence $q$ is not strictly
singular on $Z_{\mathbb R}(X)$.

(i)$\Rightarrow$(ii). Let $D\ge1$ be such that
$\|y-\Omega(x)\|_2+\|x\|_2\le D\|(y,x)\|$ on $Z(X)$, where $\|\cdot\|$
is the quotient norm. Suppose that $q$ is bounded below on an
infinite-dimensional closed subspace $W$. Then $q(W)$ is closed, and
$q|_W$ is an isomorphism onto it. Choose an orthonormal sequence
$(h_j)$ in $q(W)$ and put $w_j=(q|_W)^{-1}h_j$. Since $q|_W$ is an
isomorphism, $(w_j)$ is equivalent to the unit vector basis of
$\ell_2$, with $\|\sum_ja_jw_j\|\le C_W\|a\|_2$ for
$C_W=\|(q|_W)^{-1}\|$; in particular, $(w_j)$ is weakly null.

\emph{Step 1: reduction to blocks.} After passing to a subsequence, a
gliding hump argument relative to the FDD of
Subsection~\ref{subsec:real-derived-spaces} gives jets
$(\tilde y_j,\tilde x_j)$ supported on successive finite intervals such
that
\[
 \|w_j-(\tilde y_j,\tilde x_j)\|\le\varepsilon_j,
\]
where $\sum_j\varepsilon_j^2\le1$ and $\|q\|\varepsilon_j\le1/2$. Since
$qw_j=h_j$ is a unit vector,
$\|\tilde x_j\|_2\ge1-\|q\|\varepsilon_j\ge1/2$. Moreover,
\[
 \Big\|\sum_ja_j(\tilde y_j,\tilde x_j)\Big\|
 \le C_W\|a\|_2+\sum_j|a_j|\varepsilon_j\le(C_W+1)\|a\|_2 .
\]
Put $u_j=\tilde x_j/\|\tilde x_j\|_2$ and
$y_j=\tilde y_j/\|\tilde x_j\|_2$. Since
$\|\tilde x_j\|_2^{-1}\le2$, the previous estimate and the choice of
$D$ give
\begin{equation}\label{eq:sing-step1}
 \Big\|\sum_ja_jy_j-\Omega\Big(\sum_ja_ju_j\Big)\Big\|_2
 \le C_1\|a\|_2,\qquad C_1=2D(C_W+1).
\end{equation}

\emph{Step 2: the coordinate centralizer is trivial.} Choose
$k_j\in\supp u_j$, put $\mathbb M=\{k_j:j\ge1\}$, and let $V_u$ be as in
Lemma~\ref{lem:block-formula}. Set $\eta_j=y_j-\Omega(u_j)$, which is
finitely supported because $\Omega$ preserves supports. For $c$
finitely supported on $\mathbb M$, take $a_j=c_{k_j}$. Then
$\|a\|_2=\|c\|_2$, $\sum_ja_ju_j=V_uc$ and
$\sum_ja_jy_j=\sum_jc_{k_j}\Omega(u_j)+\sum_jc_{k_j}\eta_j$. By the
definition of $\mathcal R(c)$ in Lemma~\ref{lem:block-formula},
\[
 \sum_ja_jy_j-\Omega\Big(\sum_ja_ju_j\Big)
 =\sum_jc_{k_j}\eta_j-V_u\Omega(c)-\mathcal R(c).
\]
Hence \eqref{eq:sing-step1} and Lemma~\ref{lem:block-formula} give
(this is the only point where \textup{($\alpha$)} is used)
\[
 \Big\|V_u\Omega(c)-\sum_jc_{k_j}\eta_j\Big\|_2
 \le\bigl(C_1+2(1+K)\bigr)\|c\|_2=:C_2\|c\|_2 .
\]
Since $\Omega(c)$ is supported in $\supp c\subseteq\mathbb M$ and
$V_u^*V_u=I$, we have $V_u^*V_u\Omega(c)=\Omega(c)$. Applying the
contraction $V_u^*$, we obtain
\begin{equation}\label{eq:sing-trivial}
 \|\Omega(c)-\Lambda c\|_2\le C_2\|c\|_2,\qquad
 \Lambda c=\sum_jc_{k_j}V_u^*\eta_j,
\end{equation}
where $\Lambda$ is linear on finitely supported sequences on $\mathbb M$
and takes finitely supported values.

\emph{Step 3: conclusion.} On the dense subspace of finitely supported
jets of $Z(X(\mathbb M))$ define
$\Phi(y,x)=(y-\Lambda x,x)\in\ell_2(\mathbb M)\oplus\ell_2(\mathbb M)$.
By \eqref{eq:sing-trivial},
\[
 (1+C_2)^{-1}\bigl(\|y-\Omega(x)\|_2+\|x\|_2\bigr)
 \le\|y-\Lambda x\|_2+\|x\|_2
 \le(1+C_2)\bigl(\|y-\Omega(x)\|_2+\|x\|_2\bigr).
\]
Since the twisted quasi-norm is equivalent to the norm of
$Z(X(\mathbb M))$, and the range of $\Phi$ contains all pairs of finitely
supported sequences, $\Phi$ extends to an isomorphism of $Z(X(\mathbb M))$
onto $\ell_2(\mathbb M)\oplus\ell_2(\mathbb M)$. By
\cite[Corollary~1]{JS3}, the norm of $X(\mathbb M)$ is equivalent to the
norm of $\ell_2(\mathbb M)$; that is, $(e_k)_{k\in\mathbb M}$ is
equivalent to the unit vector basis of $\ell_2$, contrary to (i).
\end{proof}

For the convexified Tsirelson spaces, condition (i) is classical.

\begin{lemma}\label{lem:no-hilbert-subseq}
For $1\le p<\infty$, no subsequence of the unit vector basis of $T^p$ is
equivalent to the unit vector basis of $\ell_2$.
\end{lemma}
This follows from the fact that $T^p$ contains no subspace isomorphic
to $\ell_2$; see \cite{CS} (and \cite{FJ} for $p=1$).

\begin{corollary}\label{cor:Tp-singular}
For $1\le p<\infty$, the quotient maps $q:Z(T^p)\to\ell_2(\mathbb C)$ and
$q:Z_{\mathbb R}(T^p)\to\ell_2$ are strictly singular.
\end{corollary}
\begin{proof}
Condition ($\alpha$) is Lemma~\ref{lem:block}, and condition (i) of
Proposition~\ref{prop:singular} is Lemma~\ref{lem:no-hilbert-subseq}.
\end{proof}

Corollary~\ref{cor:Tp-singular} recovers \cite[Corollaries~4
and~5]{JS5}.

\subsection{Complemented subspaces: the kernel-compactness argument}
The analytic retraction provides complemented twisted blocks.
We now show that any infinite-dimensional complemented subspace
contains one of these blocks. The key is to control an operator
which is compact on the kernel of the derived extension.
We begin with a general lemma (compare the classical selection argument in \cite[Proposition~2.c.4]{LinTz}).

\begin{lemma}
\label{lem:kernelcompact}
Let $q:E\to G$ be a bounded surjection of Banach spaces and suppose
$q$ is strictly singular. If $U:E\to Y$ is bounded and
$U|_{\ker q}$ is compact, then $U$ is strictly singular.
\end{lemma}
\begin{proof}
Suppose that $U$ is bounded below on an infinite-dimensional closed
subspace $F\subseteq E$: for some $c>0$,
$\|Uz\|\ge c\|z\|$ for every $z\in F$.
Since $q|_F$ is strictly singular, it is not bounded below on any
infinite-dimensional closed subspace of $F$. We choose recursively unit
vectors $z_n\in F$ with $\|qz_n\|\le1/n$ and
$\operatorname{dist}(z_n,[z_1,\ldots,z_{n-1}])\ge1/3$. At stage $n$,
since $G_n=[z_1,\ldots,z_{n-1}]$ is finite dimensional, there are
norm-one functionals $\varphi_1,\ldots,\varphi_m$ with
$\max_i|\varphi_i(x)|\ge\|x\|/2$ for $x\in G_n$. The subspace
$F\cap\bigcap_i\ker\varphi_i$ has codimension at most $m$ in $F$,
hence is infinite dimensional, and strict
singularity supplies a unit vector $z_n$ there with $\|qz_n\|\le1/n$.
For $x\in G_n$, since $\varphi_i(z_n)=0$ and $\|\varphi_i\|=1$, we have
$\|z_n-x\|\ge\max_i|\varphi_i(x)|\ge\|x\|/2$; also
$\|z_n-x\|\ge1-\|x\|$ by the triangle inequality. If $\|x\|\ge2/3$ the
first bound gives $\|z_n-x\|\ge1/3$, and otherwise the second does.

Let $C$ be an open mapping constant for $q$. There are vectors
$h_n\in\ker q$ with
\[
\|z_n-h_n\|\le C\|qz_n\|+1/n\longrightarrow0.
\]
The sequence $(h_n)$ is bounded. Compactness of $U|_{\ker q}$ gives a
subsequence of $(Uh_n)$ which converges in $Y$; hence the corresponding
$(Uz_n)$ converges. This contradicts the lower bound
$\|Uz_n-Uz_m\|\ge c\|z_n-z_m\|\ge c/3$ for $n\ne m$.
\end{proof}

The same selection gives the Hilbertian saturation of twisted Hilbert
spaces with strictly singular quotient map.

\begin{lemma}\label{lem:saturated}
Let $q:E\to G$ be a bounded surjection of Banach spaces such that
$\ker q$ is isomorphic to a Hilbert space and $q$ is strictly singular.
Then every infinite-dimensional closed subspace $W$ of $E$ contains a
sequence equivalent to the unit vector basis of $\elltwo$.
\end{lemma}
\begin{proof}
Let $C$ be an open mapping constant for $q$, and fix $\varepsilon_n>0$
with $\sum_n\varepsilon_n<1/(4C)$. Since $q|_W$ is strictly singular, it
is not bounded below on any finite-codimensional subspace of $W$. By
Mazur's construction \cite[Theorem~1.a.5]{LinTz}, choosing at each stage
a unit vector with small $q$-image, we obtain a normalized basic sequence
$(w_n)\subset W$ with basis constant at most $2$ and
$\|qw_n\|\le\varepsilon_n$. The open mapping theorem gives
$h_n\in\ker q$ with $\|w_n-h_n\|\le C\varepsilon_n$. Since
$4\sum_n\|w_n-h_n\|<1$, the small perturbation principle
\cite[Proposition~1.a.9]{LinTz} shows that $(h_n)$ is a basic sequence
equivalent to $(w_n)$. Hence $[w_n]$ is isomorphic to the closed subspace
$[h_n]$ of $\ker q$, which is a Hilbert space, and the image of an
orthonormal basis of $[h_n]$ under this isomorphism is the required
sequence in $W$.
\end{proof}

The next theorem is the analogue for $Z(T^p)$ of the corresponding
result for the Kalton--Peck space $Z_2$ \cite[Theorem~16.16]{BL}, and its
proof adapts the strategy used there. It uses a gliding-hump and
small-perturbation argument to initiate block selection and the strict singularity
of the canonical quotient, through Lemma~\ref{lem:kernelcompact},
for the kernel-compactness step.
\begin{theoremD}
Let $1\le p<\infty$. Every infinite-dimensional complemented subspace $W$
of $Z(T^p)$ contains a subspace isomorphic to $Z(T^p(\mathbb M))$, for some
infinite $\mathbb M\subseteq\mathbb N$, which is complemented in $Z(T^p)$.
In particular, $Z(T^p)$ contains no complemented copy of $\ell_2(\mathbb C)$.
\end{theoremD}
\begin{proof}
Let $P$ be a bounded projection on $\Zp$ with range $W$. Write
\[
0\longrightarrow \elltwo\xrightarrow{i}\Zp
\xrightarrow{q}\elltwo\longrightarrow0
\]
for the canonical extension. By Corollary~\ref{cor:Tp-singular}, $q$ is
strictly singular.

\emph{Selection of Hilbert blocks.}
By Lemma~\ref{lem:saturated},
choose a sequence $(w_n)\subset W$ equivalent to the canonical basis
of $\elltwo$. It is weakly null, and $q$ restricted to $[w_n]$ is a
strictly singular operator between Hilbert spaces, hence compact;
therefore $\|qw_n\|_2\to0$. After passing to a subsequence, a gliding
hump argument relative to the FDD of
Subsection~\ref{subsec:real-derived-spaces} gives jets $(y_n,x_n)$
supported on successive finite intervals such that
\[
 \|w_n-(y_n,x_n)\|\longrightarrow0 .
\]
Since $q(y_n,x_n)=x_n$, we have
$\|x_n\|_2\le\|qw_n\|_2+\|q\|\,\|w_n-(y_n,x_n)\|\to0$. Put
$\eta_n=y_n-\Omega(x_n)$, which is finitely supported because $\Omega$
preserves supports. By \eqref{eq:quasi},
\[
 \|(y_n,x_n)-(\eta_n,0)\|=\|(\Omega(x_n),x_n)\|=\|x_n\|_2\longrightarrow0 .
\]
Hence $\|w_n-(\eta_n,0)\|\to0$, and $(\eta_n)$ is a seminormalized
sequence of successive finitely supported Hilbert blocks, since
$\|(\eta_n,0)\|=\|\eta_n\|_2$. Multiplying the $w_n$ by the factors
$\|\eta_n\|_2^{-1}$, which are bounded above and below (this preserves the
equivalence with the basis of $\elltwo$), keeping the notation $w_n$ for
the rescaled vectors, and passing to a further subsequence, we obtain normalized successive finitely supported Hilbert
blocks $u_n=\eta_n/\|\eta_n\|_2$ such that
\begin{equation}\label{eq:wn}
 \|w_n-(u_n,0)\|\le 2^{-n}\qquad(n\ge1).
\end{equation}

Choose $k_n\in\supp u_n$, put $\mathbb M=\{k_n:n\ge1\}$, and let
$E=Z(T^p(\mathbb M))$. The analytic block retraction of
Lemma~\ref{lem:analytic-retract} gives operators
\[
\widehat B_u:E\longrightarrow \Zp,\qquad \widehat R_u:\Zp\longrightarrow E,
\qquad \widehat R_u\widehat B_u=I_E,
\]
Let $i_E:\elltwo(\mathbb M)\to E$ and $q_E:E\to\elltwo(\mathbb M)$ be
the canonical inclusion and quotient. By \eqref{eq:retract-arrows},
$\widehat B_ui_E=iV_u$; in particular $\widehat B_ui_Ee_{k_n}=(u_n,0)$.
Moreover, $\widehat B_u$ is bounded below. Under the coordinate inclusion $E\hookrightarrow \Zp$,
$q_E$ is the restriction of $q$ up to the canonical Hilbert
coordinate identification, and hence is strictly singular.

\emph{Compactness on the kernel.}
Set $U=(P-I)\widehat B_u:E\to \Zp$. Since $Pw_n=w_n$,
\[
 Ui_Ee_{k_n}=(P-I)\bigl((u_n,0)-w_n\bigr),\qquad\text{so}\qquad
 \|Ui_Ee_{k_n}\|\le(\|P\|+1)2^{-n}
\]
by \eqref{eq:wn}. Hence, for $h=\sum_na_ne_{k_n}\in\elltwo(\mathbb M)$,
\[
 \Big\|\sum_{n>N}a_nUi_Ee_{k_n}\Big\|
 \le(\|P\|+1)\|h\|_2\Big(\sum_{n>N}4^{-n}\Big)^{1/2}.
\]
Thus $Ui_E$ is a norm limit of finite-rank operators, hence compact.
Since $i_E$ is an isomorphic embedding onto $\ker q_E$, $U$ is compact
on $\ker q_E$. As $q_E$ is strictly singular,
Lemma~\ref{lem:kernelcompact} yields
\begin{equation}\label{eq:ss}
U=(P-I)\widehat B_u\in\StrictSing(E,\Zp).
\end{equation}

\emph{Fredholm reduction and complementation.}
By the left-inverse identity,
\[
 F:=\widehat R_uP\widehat B_u=I_E+\widehat R_uU,
\]
and $\widehat R_uU$ is strictly singular by \eqref{eq:ss}. Hence $F$ is
Fredholm of index zero \cite[Proposition~2.c.10]{LinTz}. Let
$E=[E_n]_{n\ge1}$ be the canonical two-dimensional FDD of $E$
(Subsection~\ref{subsec:real-derived-spaces}).

\smallskip
\noindent\textbf{Claim.} \emph{For some $N$, $F$ is bounded below on the
coordinate tail $E_{\ge N}=[E_n]_{n\ge N}$, and $H=F(E_{\ge N})$ has
finite codimension in $E$.}
\smallskip

Assuming the claim, let $F_N=F|_{E_{\ge N}}$ and choose a bounded
projection $Q_H:E\to H$. Put
$\Psi=P\widehat B_u|_{E_{\ge N}}:E_{\ge N}\to W$. Since
$\widehat R_u\Psi=F_N$, the map $\Psi$ is an isomorphism onto its range,
and
\[
 \Psi F_N^{-1}Q_H\widehat R_uP
\]
is a bounded projection of $\Zp$ onto $\Psi(E_{\ge N})\subseteq W$: on
$\Psi x$ it gives $\Psi F_N^{-1}Q_HF_Nx=\Psi x$. With
$\mathbb M'=\{k_n:n\ge N\}$, the tail $E_{\ge N}$ is the subspace of jets
of $E$ supported on $\mathbb M'$, that is, $Z(T^p(\mathbb M'))$
(Subsection~\ref{subsec:real-derived-spaces}). Hence
$\Psi(E_{\ge N})\simeq Z(T^p(\mathbb M'))$. This proves the first
assertion, up to the claim.

\emph{Proof of the claim} (cf.\ \cite[proof of Theorem~6.5]{KP} for the
same step in $Z_2$). Let $K_F=\ker F$, a finite-dimensional subspace.
Write $Q_{<N}$ for the initial-segment projections of the FDD and
$c_Q=\sup_N\|Q_{<N}\|<\infty$. If $K_F\ne\{0\}$, convergence
$Q_{<N}k\to k$ is uniform on the unit sphere of $K_F$. Choose $N$ such
that $\|Q_{<N}k\|\ge\|k\|/2$ for $k\in K_F$; if $K_F=\{0\}$, any $N$
works. For $x\in E_{\ge N}$ and $k\in K_F$, we have $Q_{<N}x=0$ and
hence
\[
 \|k\|\le2\|Q_{<N}(k-x)\|\le2c_Q\|k-x\|,
 \qquad
 \|x\|\le(1+2c_Q)\|x-k\|.
\]
Therefore $\operatorname{dist}(x,K_F)\ge(1+2c_Q)^{-1}\|x\|$ on the tail.
Since $F$ has closed range, its induced map $E/K_F\to F(E)$ is an
isomorphism. Thus for some $c>0$,
\[
 \|Fx\|\ge c\operatorname{dist}(x,K_F)
 \ge\frac{c}{1+2c_Q}\|x\|
 \qquad(x\in E_{\ge N}).
\]
Consequently $F|_{E_{\ge N}}$ is an isomorphism onto its closed range
$H$. Moreover, $F(E)=F(E_{<N})+H$ with $\dim E_{<N}<\infty$; since
$F(E)$ has finite codimension in $E$, so does $H$.

Suppose now that $W\simeq\elltwo$ is complemented in $Z(T^p)$. By the
first assertion, $Z(T^p(\mathbb M))$ embeds into $W$ for some infinite
$\mathbb M$, and would then be Hilbertian. Its quotient map
$q_{\mathbb M}$, a restriction of $q$, would then be a surjection between
Hilbert spaces, hence not strictly singular, contrary to
Corollary~\ref{cor:Tp-singular}.
\end{proof}

The real-form conclusion follows from the elementary compatibility of
complexification with complemented subspaces.
\begin{lemma}\label{lem:real-transfer}
Let $E$ be a complex Banach space with an isometric conjugate-linear
involution $C$, and let $E_0=\{z\in E:Cz=z\}$. If $E$ contains
no complemented infinite-dimensional complex Hilbert subspace,
then $E_0$ contains no complemented infinite-dimensional real
Hilbert subspace.
\end{lemma}
\begin{proof}
Each $z\in E$ decomposes uniquely as $z=x+iy$, with
$x=(z+Cz)/2$ and $y=(z-Cz)/(2i)$ in $E_0$. Both component maps
are bounded, so $E$ is canonically isomorphic to the complexification
of $E_0$. If $P:E_0\to H\simeq\ell_2$ were a bounded projection,
its complexification $P_\mathbb C(x+iy)=Px+iPy$ would be a bounded
projection of $E$ onto $H+iH\simeq\ell_2(\mathbb C)$, a
contradiction.
\end{proof}

The real conclusions now follow from the transfer lemma and, for
operators into $\elltwo$, from the absence of complemented Hilbert
subspaces.
\begin{corollary}
\label{cor:nohilbert-real}
The real space $Z$ contains no complemented copy of $\elltwo$.
\end{corollary}
\begin{proof}
By Lemma~\ref{lem:real-transfer}, a complemented
real copy of $\elltwo$ in $Z$ would give, upon complexification,
a complemented complex copy of $\ell_2(\mathbb C)$ in
$Z(T^2)$, contrary to Theorem~D
with $p=2$.
\end{proof}

\begin{corollary}
\label{cor:allss-real}
Every bounded operator $U:Z\to\elltwo$ is strictly singular.
\end{corollary}
\begin{proof}
If $U$ were bounded below on an infinite-dimensional closed subspace
$E\subset Z$, then $U(E)$ would be a closed subspace of $\elltwo$.
Let $P_{U(E)}$ be the orthogonal projection onto $U(E)$. Then
\[
 (U|_E)^{-1}P_{U(E)}U:Z\longrightarrow E
\]
would be a bounded projection onto $E\simeq\elltwo$, contradicting
Corollary~\ref{cor:nohilbert-real}.
\end{proof}

\subsection{Shifts and finite-codimensional subspaces}\label{subsec:shifts}
In this subsection $X$ is a lattice as in
Subsection~\ref{subsec:real-derived-spaces}, with basis $(e_j)$. Define
the two shifts by
\[
 Se_j=e_{j+1},\qquad
 S_-e_1=0,\quad S_-e_j=e_{j-1}\quad(j\ge2).
\]
We use the vectors $v_j$ of
Subsection~\ref{subsec:real-derived-spaces}. Write $P_{\ge2}x=x-e_1^*(x)e_1$ and let $\widehat P_{\ge2}$
be its lifting to $Z(X)$ given by Lemma~\ref{lem:lift}.

\begin{proposition}\label{prop:shifts}
If $S$ and $S_-$ are bounded on $X$, then
$Z(X)\simeq[v_j]_{j\ge2n+1}$ for every $n\ge0$.
\end{proposition}
\begin{proof}
Since $S^*=S_-$ and $S_-^*=S$ as formal coordinate
operators, boundedness of both shifts on $X$ implies their
boundedness on $X^*$. Lemma~\ref{lem:lift} gives bounded operators
$\widehat S$ and $\widehat S_-$ on $Z(X)$, and the identities
$S_-S=I$ and $SS_-=P_{\ge2}$ lift to
\[
 \widehat S_-\widehat S=I,\qquad
 \widehat S\widehat S_-=\widehat P_{\ge2}.
\]
Hence $\widehat S_-^n\widehat S^n=I$, so $\widehat S^n$ is an
isomorphism onto its range. Moreover $\widehat S^n\widehat S_-^n$ is
the lifting of the coordinate projection onto $[e_j]_{j\ge n+1}$, so
this range is the FDD tail $[v_j]_{j\ge2n+1}$.
\end{proof}

\begin{corollary}\label{cor:shift}
For every $1\le p<\infty$ and every $n\ge0$,
$Z(T^p)\simeq[v_j]_{j\ge2n+1}$. The same holds for the real form $Z$ of
$Z(T^2)$; in particular, $Z\simeq Z\oplus\mathbb R^2$.
\end{corollary}
\begin{proof}
The right-shift equivalence for $T$ follows from
\cite[Theorem~IV.a.1]{CS}; see also the original result of
Casazza--Johnson--Tzafriri \cite{CJT}, as cited in
\cite[proof of Theorem~5.8]{JLS}: for some $C\ge1$,
\[
 C^{-1}\|x\|_T\le\|Sx\|_T\le C\|x\|_T.
\]
Since $|Sx|^p=S(|x|^p)$, $p$-convexification gives
\[
 C^{-1/p}\|x\|_{T^p}\le\|Sx\|_{T^p}
 \le C^{1/p}\|x\|_{T^p}.
\]
The projection $P_{\ge2}$ is contractive, and
$S_-=S^{-1}P_{\ge2}$ is therefore bounded on $T^p$.
Proposition~\ref{prop:shifts} applies. The shifts have real
coefficients, so $\widehat S_\pm$ commute with conjugation and the
conclusion passes to the real form. Finally, the tail
$[v_j]_{j\ge3}$ has codimension two and is complemented by the FDD
projections, so $Z\simeq\mathbb R^2\oplus[v_j]_{j\ge3}\simeq
\mathbb R^2\oplus Z$.
\end{proof}

\section{Uniform stabilization by \texorpdfstring{$\ell_2$}{ell2}}\label{sec:uniform}

We first construct uniformly controlled homeomorphisms on the real
derived coordinate blocks and then assemble them by a quantitative
gluing argument. The resulting absorption theorem supplies the
nonlinear input to the classification in Section~\ref{sec:classification}.

\subsection{Uniform block data}\label{subsec:block-data}

For the uniform estimates we use the analytic class
$\mathcal F_2(A,A^*)$ of Subsection~\ref{subsec:real-derived-spaces}, for
a lattice $A$ as there. When $\mathcal F_2(A,A^*)$ is uniformly convex, every fibre
$\delta_{1/2}^{-1}(x)$ contains a unique element of minimum norm, which
we denote by $B(x)$. This \emph{minimum-norm selector} is positively
homogeneous, and for real $x$ the function $B(x)$ is real
(Lemma~\ref{lem:real}). The associated centralizer is
$\Omega_2(x)=\delta'_{1/2}B(x)$; for real $x$ it is coordinatewise
real, but it need not belong to $\ell_2$.

The following proposition collects the uniform data used to construct
the block homeomorphisms. Its proof combines uniform concavity
estimates for far tails of $T^2$ with a uniform comparison of analytic
norms, and is given in Appendix~\ref{app:blocks}.

\begin{proposition}\label{prop:block-data}
Put $q_n=2+1/(n+1)$ for $n\ge1$. There are pairwise disjoint infinite
sets $\mathbb M_n\subseteq\mathbb N$, $n\ge1$, whose union has finite
complement, lattice norms $\|\cdot\|_{A_n^\#}$ on
$A_n=T^2(\mathbb M_n)$, and constants $L,c_1,C_1>0$ independent of $n$,
with the following properties.
\begin{enumerate}[label=\textup{(\alph*)}]
\item $L^{-1}\|a\|_{A_n}\le\|a\|_{A_n^\#}\le L\|a\|_{A_n}$, and
$A_n^\#$ is $2$-convex and $q_n$-concave with constants one.
\item The space $\mathcal F_{2,n}=\mathcal F_2(A_n^\#,(A_n^\#)^*)$
satisfies
$\delta_{\mathcal F_{2,n}}(\varepsilon)\ge\varepsilon^{q_n}/12$ for
$0\le\varepsilon\le2$.
\item Let $B_n$ be the minimum-norm selector of $\mathcal F_{2,n}$ and
$\Omega_{2,n}(x)=\delta'_{1/2}B_n(x)$. A real pair $(y,x)$ with
$x\in\elltwo(\mathbb M_n)$ belongs to $Z_{\mathbb M_n}$ if and only if
$y-\Omega_{2,n}(x)\in\elltwo(\mathbb M_n)$, and
\begin{equation}\label{eq:uniform-jet-quasinorm}
 c_1\|(y,x)\|_{\Omega_{2,n}}
 \le\|(y,x)\|_{Z_{\mathbb M_n}}
 \le C_1\|(y,x)\|_{\Omega_{2,n}},
\end{equation}
where $\|(y,x)\|_{\Omega_{2,n}}=\|y-\Omega_{2,n}(x)\|_2+\|x\|_2$ and
$Z_{\mathbb M_n}$ carries its $\mathcal F_\infty$ quotient norm.
\end{enumerate}
\end{proposition}

\subsection{Uniform real block homeomorphisms}
For the lattice blocks in \cite{JLS}, the local maps are obtained from
generalized Mazur maps \cite[Corollary~4.7]{JLS}. Here we replace
those maps by homeomorphisms on the real derived blocks. The next lemma
provides the quantitative selector and defect bounds needed in the
block construction; $B$ denotes the minimum-norm selector of a
uniformly convex space $\mathcal F_2(A,A^*)$, and
$\Omega_2=\delta'_{1/2}B$. For a map $H$ on a Banach space,
$\omega_{H,R}(t)$ denotes its modulus of continuity on the closed ball
of radius $R$.

\begin{lemma}
\label{lem:defect}
Suppose $\delta_{\mathcal F_2}(\varepsilon)\ge c\varepsilon^q$
for some $c>0$ and $2\le q\le5/2$, and set $\kappa=2/q$.
There exists $D$, depending only on $c$ (and not on the couple or on
$q$), such that the selector $B$ is uniformly continuous on each ball
$\{x:\|x\|_2\le R\}$ with modulus
\begin{equation}\label{eq:selector}
 \omega_{B,R}(t)=D\bigl(t+R^{1-\kappa}t^\kappa\bigr).
\end{equation}
Moreover, for $\|x\|_2,\|x'\|_2\le R$ and $d=\|x-x'\|_2$,
\begin{equation}\label{eq:defect}
 \|\Omega_2(x)-\Omega_2(x')-\Omega_2(x-x')\|_2
 \le D\bigl(d+R^{1-\kappa}d^\kappa\bigr).
\end{equation}
\end{lemma}
\begin{proof}
If $\|x\|_2=\|x'\|_2=1$, then $u=B(x)$ and $v=B(x')$
are unit vectors in $\mathcal F_2$.  Since evaluation is contractive,
\[
 c\|u-v\|_{\mathcal F_2}^q
 \le1-\Big\|\frac{u+v}{2}\Big\|_{\mathcal F_2}
 \le1-\Big\|\frac{x+x'}2\Big\|_2
 =1-\sqrt{1-d^2/4}\le\frac{d^2}{4}.
\]
Thus $\|u-v\|_{\mathcal F_2}\le Cd^\kappa$ on the unit sphere, with
$C=(4c)^{-1/q}\le\max\{1,(4c)^{-1/2}\}$, which depends only on $c$.  For $x,x'\ne0$ put
$r=\|x\|_2\le s=\|x'\|_2$; the other order is symmetric.
Positive homogeneity gives
\[
\begin{aligned}
 \|B(x)-B(x')\|_{\mathcal F_2}
 &\le\bigl\|B(x)-B((r/s)x')\bigr\|_{\mathcal F_2}
       +\bigl\|B((r/s)x')-B(x')\bigr\|_{\mathcal F_2}\\
 &\le C r^{1-\kappa}\|x-(r/s)x'\|_2^\kappa+(s-r)\\
 &\le C2^\kappa s^{1-\kappa}d^\kappa+d,
\end{aligned}
\]
where $\|x-(r/s)x'\|_2\le d+(s-r)\le2d$.
The case in which either argument is zero follows from
$\|B(x)\|=\|x\|_2$.  Since $s\le R$, this proves that
\eqref{eq:selector} is a modulus for $B$.

Put $g=B(x)-B(x')-B(x-x')$.  As $\delta_{1/2}g=0$,
Lemma~\ref{lem:derivative} and the preceding continuity
estimate give
\[
 \|\delta'_{1/2}g\|_2\le2\|g\|_{\mathcal F_2}
 \le2\bigl(\omega_{B,R}(d)+d\bigr).
\]
Increasing $D$ if necessary proves \eqref{eq:defect}.
\end{proof}

We shall use a radial normalization that preserves each vector's
norm while retaining quantitative control of both directions.

\begin{lemma}\label{lem:radial-block}
Let $F:E\to Y$ be a positively homogeneous homeomorphism between
real Banach spaces. Suppose that for some $c,C>0$,
\[
 c\|z\|\le\|F(z)\|\le C\|z\|\qquad(z\in E).
\]
Define the radial normalization by
\begin{equation}\label{eq:radial-normalization}
 \N(F)(0)=0,\qquad
 \N(F)(z)=\frac{\|z\|}{\|F(z)\|}\,F(z)\quad(z\ne0).
\end{equation}
Then $\N(F):E\to Y$ is a positively homogeneous,
norm-preserving homeomorphism and
$\N(F)^{-1}=\N(F^{-1})$.
Whenever the corresponding moduli are finite, for every $R>0$
and $t\ge0$ one has
\begin{equation}\label{eq:radial-moduli}
\begin{aligned}
 \omega_{\N(F),R}(t)&\le t+\frac2c\,\omega_{F,R}(t),\\
 \omega_{\N(F)^{-1},R}(t)&\le t+2C\,\omega_{F^{-1},R}(t).
\end{aligned}
\end{equation}
\end{lemma}
\begin{proof}
Positive homogeneity gives the formula for the inverse.
We shall use the elementary inequality
\begin{equation}\label{eq:normalized-vectors}
 \left\|\frac{a}{\|a\|}-\frac{b}{\|b\|}\right\|
 \le\frac{2\|a-b\|}{\|b\|},\qquad a,b\ne0,
\end{equation}
which follows from the triangle inequality and
$|\|a\|-\|b\||\le\|a-b\|$.
For $z,z'\ne0$, add and subtract
$\|z'\|F(z)/\|F(z)\|$ and apply \eqref{eq:normalized-vectors} to obtain
\[
 \|\N(F)(z)-\N(F)(z')\|
 \le\|z-z'\|+\frac2c\|F(z)-F(z')\|.
\]
The cases involving zero are immediate.  The same argument for
$F^{-1}$, with lower norm constant $1/C$, proves the asserted
inverse modulus.
\end{proof}

We can now construct the uniformly controlled block homeomorphisms
announced at the start of the subsection.

\begin{proposition}
\label{prop:uniform-block-homeomorphisms}
Let $(\mathbb M_n)_{n\ge1}$ be the pairwise disjoint infinite
sets of Proposition~\ref{prop:block-data}.
There are positively homogeneous, norm-preserving homeomorphisms
\[
 h_n:\ell_2\longrightarrow Z_{\mathbb M_n}
\]
such that $h_n$ and $h_n^{-1}$ have the common modulus
$\omega(t)=C(t+t^{4/5})$, $0\le t\le1$, on the balls
of radius $R_n=2^{n+5}$, where $C$ is independent of $n$.
\end{proposition}
\begin{proof}
Put $\kappa_n=2/q_n$ and write $\Omega_n=\Omega_{2,n}$. By
Proposition~\ref{prop:block-data}(b), Lemma~\ref{lem:defect} applies to
$B_n$ with $q=q_n$ and $c=1/12$, hence with a constant $D$ independent
of $n$. By Proposition~\ref{prop:block-data}(c), the comparison
\eqref{eq:uniform-jet-quasinorm} holds with constants $c_1,C_1$
independent of $n$. All constants $C_2,C_3,\dots$ below depend only on
$D,c_1,C_1$.

\emph{Step 1: the selector and its defect.} Let
$\Gamma_n(x)=(\Omega_n(x),x)$ for $x\in\elltwo(\mathbb M_n)$. It is not
additive, but its defect
\[
 \Gamma_n(x)-\Gamma_n(x')-\Gamma_n(x-x')=\bigl(\Delta_n(x,x'),0\bigr),
 \qquad
 \Delta_n(x,x')=\Omega_n(x)-\Omega_n(x')-\Omega_n(x-x'),
\]
lies in the kernel, and by Lemma~\ref{lem:defect},
\[
 \|\Delta_n(x,x')\|_2\le D\bigl(d+\rho^{1-\kappa_n}d^{\kappa_n}\bigr)
 \qquad(\|x\|_2,\|x'\|_2\le\rho,\ d=\|x-x'\|_2).
\]

\emph{Step 2: untwisting.} Subtracting the selector from a jet gives a
kernel vector, which we identify with an element of
$\elltwo(\mathbb M_n)$. This defines
\[
 \psi_n:Z_{\mathbb M_n}\longrightarrow
 \elltwo(\mathbb M_n)\oplus_2\elltwo(\mathbb M_n),\qquad
 \psi_n(z)=\bigl(z-\Gamma_n(qz),\,qz\bigr)=\bigl(y-\Omega_n(x),\,x\bigr)
\]
for $z=(y,x)$, with inverse $\psi_n^{-1}(u,x)=(u,0)+\Gamma_n(x)$. By
Proposition~\ref{prop:block-data}(c), $\psi_n$ is a well-defined,
positively homogeneous bijection, and \eqref{eq:uniform-jet-quasinorm}
gives
\begin{equation}\label{eq:raw-equivalence}
 c_1\|w\|_2\le\|\psi_n^{-1}(w)\|_{Z_{\mathbb M_n}}\le\sqrt2\,C_1\|w\|_2
 \qquad(w\in\elltwo(\mathbb M_n)\oplus_2\elltwo(\mathbb M_n)).
\end{equation}
Both maps are additive up to the defect of $\Gamma_n$: for
$z=(y,x)$, $z'=(y',x')$ and $w=(u,x)$, $w'=(u',x')$,
\[
\begin{aligned}
 \psi_n(z)-\psi_n(z')&=\psi_n(z-z')-\bigl(\Delta_n(x,x'),0\bigr),\\
 \psi_n^{-1}(w)-\psi_n^{-1}(w')&=\psi_n^{-1}(w-w')+\bigl(\Delta_n(x,x'),0\bigr).
\end{aligned}
\]
By \eqref{eq:raw-equivalence}, $\|\psi_n(v)\|_2\le c_1^{-1}\|v\|$ and
$\|\psi_n^{-1}(w)\|\le\sqrt2C_1\|w\|_2$; this controls the first terms.
The defect is controlled by Step~1. If $z,z'$ lie in the ball of radius $R$ of
$Z_{\mathbb M_n}$, then $\|x\|_2,\|x'\|_2\le R/c_1$ and
$\|x-x'\|_2\le\|z-z'\|/c_1$; if $w,w'$ lie in the ball of radius $R$,
then $\|x\|_2,\|x'\|_2\le R$ and $\|x-x'\|_2\le\|w-w'\|_2$. Since
$\|(\Delta,0)\|_{Z_{\mathbb M_n}}\le C_1\|\Delta\|_2$ and
$\kappa_n\in[4/5,1]$, we obtain, on balls of radius $R$,
\begin{equation}\label{eq:block-moduli}
 \omega_{\psi_n,R}(t),\ \omega_{\psi_n^{-1},R}(t)
 \le C_2\bigl(t+R^{1-\kappa_n}t^{\kappa_n}\bigr).
\end{equation}

\emph{Step 3: normalization.} Choose a linear onto isometry
$\Theta_n:\elltwo\to\elltwo(\mathbb M_n)\oplus_2\elltwo(\mathbb M_n)$
and put $F_n=\psi_n^{-1}\Theta_n$. By \eqref{eq:raw-equivalence},
$c_1\|z\|_2\le\|F_n(z)\|\le\sqrt2C_1\|z\|_2$. By
Lemma~\ref{lem:radial-block}, $h_n=\N(F_n)$ is a positively homogeneous,
norm-preserving homeomorphism with $h_n^{-1}=\N(F_n^{-1})$, and
\eqref{eq:radial-moduli} together with \eqref{eq:block-moduli} gives
\[
 \omega_{h_n,R}(t),\ \omega_{h_n^{-1},R}(t)
 \le C_3\bigl(t+R^{1-\kappa_n}t^{\kappa_n}\bigr).
\]

\emph{Step 4: the scale.} The factor $R^{1-\kappa_n}$ is the only
obstruction to uniformity: the gluing of
Theorem~\ref{thm:quantitative-real-gluing} uses the $n$-th block on
balls of radius $R_n\to\infty$, and this is why the exponents
$q_n\to2$ were chosen. Since $1-\kappa_n=1/(2n+3)$,
\[
 R_n^{1-\kappa_n}=2^{(n+5)/(2n+3)}\le2^{6/5},\qquad \kappa_n\ge4/5,
\]
and $t^{\kappa_n}\le t^{4/5}$ for $0\le t\le1$. This gives the common
modulus $C(t+t^{4/5})$ with $C=2^{6/5}C_3$.
\end{proof}

\subsection{Quantitative real gluing}\label{subsec:quantitative-gluing}

The transfer between consecutive blocks uses a path of real isometries
with an explicit Lipschitz bound. Such a path could be obtained from the
real version of Kuiper's theorem \cite{Kui}: since only one fixed
orthogonal operator has to be connected to the identity, a
norm-continuous path can be replaced by a piecewise exponential one,
which is Lipschitz. We give instead a self-contained construction, with
the explicit constant $\pi$. We first
record an explicit logarithm of the bilateral shift.

\begin{lemma}\label{lem:log-shift}
On the real space $\ell_2(\mathbb Z)$ let $Se_m=e_{m+1}$, and let $\Lambda$ be
the operator with matrix
\[
 \Lambda_{mn}=\frac{(-1)^{m-n+1}}{m-n}\quad(m\ne n),\qquad \Lambda_{mm}=0 .
\]
Then $\Lambda$ is bounded, $\Lambda^*=-\Lambda$, $\|\Lambda\|\le\pi$, and $e^{\Lambda}=S$.
\end{lemma}
\begin{proof}
Let $\mathcal F$ be the Fourier isometry of the complex space
$\ell_2(\mathbb Z;\mathbb C)$ onto $L_2(-\pi,\pi)$, with normalized
measure, given by $e_m\mapsto e^{im\theta}$. Then
$\mathcal FS\mathcal F^{-1}$ is multiplication by $e^{i\theta}$. The
Fourier series $\theta=2\sum_{n\ge1}(-1)^{n+1}\sin(n\theta)/n$ (see, e.g.,
\cite{SS}) gives
\[
 i\theta=\sum_{m\ne0}\frac{(-1)^{m+1}}{m}\,e^{im\theta}
\]
in $L_2(-\pi,\pi)$, so $\mathcal F\Lambda\mathcal F^{-1}$ is multiplication by
$i\theta$, $-\pi<\theta<\pi$. Hence $\|\Lambda\|\le\pi$, $\Lambda^*=-\Lambda$, and
$e^{\Lambda}=S$, since $e^{i\theta}$ is pointwise the exponential of
$i\theta$. The matrix of $\Lambda$ is real, so $\Lambda$ and $e^{s\Lambda}$ preserve the
real space.
\end{proof}

\begin{lemma}\label{lem:orth}
Let $\Theta:\elltwo\oplus_2\elltwo\to\elltwo$ be the onto isometry
$\Theta(u,a)=\sum_k u_ke_{2k}+\sum_k a_ke_{2k-1}$, and set
\[
 \Theta_0(u,a,b)=(\Theta(u,a),b),\qquad \Theta_1(u,a,b)=(a,\Theta(u,b)).
\]
There is a path $U_s$, $0\le s\le1$, of linear onto isometries
$\elltwo\oplus_2\elltwo\oplus_2\elltwo\to\elltwo\oplus_2\elltwo$ such that
\[
 U_0=\Theta_0,\qquad U_1=\Theta_1,\qquad\|U_s-U_t\|\le \pi|s-t|.
\]
\end{lemma}
\begin{proof}
The map $\Theta$ interlaces two sequences, placing $u$ on the even
coordinates and $a$ on the odd ones. Thus $\Theta_0$ absorbs the extra
Hilbert coordinate $u$ into the first block, and $\Theta_1$ absorbs it
into the second. It suffices to find a path of orthogonal operators on
$H=\elltwo\oplus_2\elltwo$ from $I$ to $V=\Theta_1\Theta_0^{-1}$, with
Lipschitz constant $\pi$, and then compose with $\Theta_0$: if
$e^{s\Lambda}$ is such a path, then $U_s=e^{s\Lambda}\Theta_0$ goes from
$\Theta_0$ to $V\Theta_0=\Theta_1$.

\emph{$V$ permutes the canonical basis.} Write $a_j=(e_j,0)$ and
$b_j=(0,e_j)$ for the canonical orthonormal basis of $H$. The images of
the basis vectors of $\elltwo\oplus_2\elltwo\oplus_2\elltwo$ are:
\[
\begin{array}{c|cc}
 & \Theta_0 & \Theta_1\\ \hline
 (e_k,0,0) & a_{2k} & b_{2k}\\
 (0,e_k,0) & a_{2k-1} & a_k\\
 (0,0,e_k) & b_k & b_{2k-1}
\end{array}
\]
Since $V$ sends the middle column to the right one,
\[
 Va_{2k}=b_{2k},\qquad Va_{2k-1}=a_k,\qquad Vb_k=b_{2k-1}\qquad(k\ge1),
\]
and $V$ is a bijection of the basis onto itself.

\emph{The orbits.} The vectors $a_1$ and $b_1$ are fixed, and every
other orbit is infinite. Starting from $a_j$ with $j\ge3$ odd, the index
decreases, $j\mapsto(j+1)/2$, while it is odd, and never reaches $1$.
Once an even index is reached,
$a_{2k}\mapsto b_{2k}$, and from then on the index strictly increases,
$b_{2k}\mapsto b_{4k-1}\mapsto\cdots$. Starting from $b_j$ with $j\ge2$,
the index always increases. Thus no orbit other than the two fixed
points returns to its starting vector. Since $V$ is a bijection of the
basis, each of these orbits is a copy of $\mathbb Z$. Accordingly,
\[
 H=[a_1,b_1]\oplus\bigoplus_iH_i,
\]
where $H_i$ is the closed span of the $i$-th infinite orbit, and
$S_i=V|_{H_i}$ is a bilateral shift in the basis given by that orbit.

\emph{The logarithm.} By Lemma~\ref{lem:log-shift}, applied in the
orbit basis of $H_i$, there is a real skew-adjoint operator $\Lambda_i$
on $H_i$ with $\|\Lambda_i\|\le\pi$ and $e^{\Lambda_i}=S_i$. Under the
Fourier transform, $S_i$ is multiplication by $e^{i\theta}$ and
$\Lambda_i$ is multiplication by $i\theta$, $|\theta|\le\pi$. Let
$\Lambda=0\oplus\bigoplus_i\Lambda_i$. Since the orbits partition the
basis, the subspaces $H_i$ are mutually orthogonal, and since
$\|\Lambda_i\|\le\pi$ for every $i$, $\Lambda$ is a bounded, real,
skew-adjoint, block-diagonal operator with $\|\Lambda\|\le\pi$. Its
powers act blockwise, $\Lambda^m=0\oplus\bigoplus_i\Lambda_i^m$ with
$\|\Lambda_i^m\|\le\pi^m$, so the exponential series converges in norm
blockwise and
\[
 e^{\Lambda}=I_{[a_1,b_1]}\oplus\bigoplus_ie^{\Lambda_i}
 =I_{[a_1,b_1]}\oplus\bigoplus_iS_i=V,
\]
because $V$ fixes $a_1$ and $b_1$ and coincides with $S_i$ on each
$H_i$. Hence each $e^{s\Lambda}$ is orthogonal, and
\[
 \|e^{s\Lambda}-e^{t\Lambda}\|\le\|\Lambda\|\,|s-t|\le\pi|s-t|.
 \qedhere
\]
\end{proof}

The endpoint identities for $U_s$ make adjacent transition
maps agree exactly, while its Lipschitz estimate controls their
variation in the gluing argument.

\medskip
\noindent\textit{The gluing construction.}\quad
The annular gluing and the matching endpoint conditions are adapted
from \cite[Theorem~5.1 and Proposition~5.2]{JLS}. As those authors
explain, this scheme goes back to Ribe~\cite{Ribe},
Aharoni--Lindenstrauss~\cite{AharoniLindenstrauss}, and
Benyamini's treatment~\cite{BenyaminiUniform}. Here the path of
real Hilbert-space isometries constructed above replaces the relevant
transition between blocks, and we give explicit joint estimates in
the input and the transition parameter.
Let $W=[W_n]_{n\ge1}$ be a real Banach space with an unconditional Schauder decomposition.
We formulate the gluing for abstract blocks, but the reader may keep in
mind the case $W_n=Z_{\mathbb M_n}$, with the homeomorphisms $h_n$ of
Proposition~\ref{prop:uniform-block-homeomorphisms}, to which it is
applied in Theorem~\ref{thm:absorb}.  After replacing the norm of $W$ by the equivalent norm
\[
 \|x\|_{\mathrm s}=\sup\left\{\left\|\sum_{n}a_n x_n\right\|:\ |a_n|\le1\right\}
\]
(where $x=\sum x_n$ and finite sums suffice), we may and shall assume that the projections $P_M$ onto arbitrary unions $M$ of summands are contractions.
Indeed, if $K_u$ denotes the unconditionality constant of the decomposition,
then
\[
 \|x\|\le\|x\|_{\mathrm s}\le K_u\|x\|.
\]
The first inequality uses $a_n=1$; the second is the uniform bound
for the diagonal multipliers with $|a_n|\le1$.
This replacement leaves the norm on each individual $W_n$ unchanged.
We write $P_n=P_{\{n\}}$ and $Q_n=I-P_n-P_{n+1}$;
then $\|P_n\|,\|Q_n\|\le1$.
Equip $E=\elltwo\oplus_2 W$ with its Hilbertian external sum norm.

The most direct way to absorb an extra copy of $\elltwo$ is to choose
one block, say $W_1$. If $h_1:\elltwo\to W_1$ is one of the
homeomorphisms appearing in the theorem below, the isometry $\Theta$ from
Lemma~\ref{lem:orth} gives a homeomorphism
\[
 I_1:\elltwo\oplus_2W_1\longrightarrow W_1,\qquad
 I_1(u,x_1)=h_1\bigl(\Theta(u,h_1^{-1}(x_1))\bigr).
\]
This absorbs the additional Hilbert coordinate in a fixed block.
The difficulty is quantitative: the available common continuity
estimates for $h_1$ and $h_1^{-1}$ hold only on a bounded ball, and
thus do not control this fixed-block absorption at arbitrarily large
scales. The remedy is to move the \emph{site of absorption} from
$W_n$ to $W_{n+1}$ as the scale increases, using the path of real
isometries $U_s$ to connect the two choices without discontinuities.

\begin{theorem}\label{thm:quantitative-real-gluing}
Suppose that, for some $C_h\ge1$ and $0<\kappa\le1$, there are positively
homogeneous, norm-preserving homeomorphisms $h_n:\elltwo\to W_n$ such that,
on balls of radius $R_n\ge2^{n+5}$,
\begin{equation}\label{eq:block}
 \omega_{h_n}(t),\ \omega_{h_n^{-1}}(t)
 \le C_h(t+t^\kappa),\qquad 0\le t\le1,
\end{equation}
with $C_h$ and $\kappa$ independent of $n$. Then, with $W$ equipped with the equivalent suppression norm
$\|\cdot\|_{\mathrm s}$ defined above, there exists a
norm-preserving uniform homeomorphism $G:\elltwo\oplus_2W\to W$ satisfying
\[
 \omega_G(t),\ \omega_{G^{-1}}(t)
 \le Ct^{\kappa^2},\qquad 0\le t\le\frac13,
\]
where $C$ depends only on $C_h$ and $\kappa$.
\end{theorem}

Only the unconditionality of the outer decomposition is assumed;
no unconditional basis inside the blocks $W_n$ is needed.

The moduli in the hypothesis \eqref{eq:block} are understood on the
indicated balls, as in Proposition~\ref{prop:uniform-block-homeomorphisms};
those of $G$ and $G^{-1}$ in the conclusion are global. Since the suppression norm is equivalent to
the original norm of $W$, the same uniform homeomorphism conclusion holds
for the original norms (without asserting norm preservation there).
The exponent $\kappa^2$ gives
$16/25$ in our application $\kappa=4/5$. More generally, a common
modulus in place of the power bound still gives uniform stabilization by $\ell_2$.

\begin{proof}
The hypothesis \eqref{eq:block} concerns only distances $t\le1$, but in
the gluing the moduli are evaluated at larger arguments (see
Lemma~\ref{lem:modulus}). We therefore enlarge $C_h$ once so that
\eqref{eq:block} holds for all distances $d\ge0$ between two points of
the relevant balls. Indeed, for $d\ge1$, subdivide the segment joining
the two points, which lies in the ball by convexity, into
$\lceil d\rceil\le2d$ pieces of length at most one. Summing the
estimates gives a bound $2d\cdot2C_h\le4C_h(d+d^\kappa)$, so replacing
$C_h$ by $4C_h$ suffices.
Write throughout
\[
 \omega(t)=C_h(t+t^\kappa),\qquad t\ge0.
\]

\medskip
\noindent\textbf{Step 1. Local transfer between consecutive blocks.}
Fix $n\ge1$. In analogy with the fixed-block map preceding the
theorem, put
\[
 I_n(u,x)=h_n\bigl(\Theta(u,h_n^{-1}(x))\bigr)
 \qquad(u\in\elltwo,\ x\in W_n).
\]
To transfer this absorption from $W_n$ to $W_{n+1}$, we first work
only on the two consecutive blocks. For $0\le s\le1$, define
\[
 T_{n,s}(u,x,y)
 =(h_n,h_{n+1})\,U_s\bigl(u,h_n^{-1}(x),h_{n+1}^{-1}(y)\bigr),
\]
where $T_{n,s}:\elltwo\oplus_2W_n\oplus_2W_{n+1}
\to W_n\oplus_2W_{n+1}$. We pass to Hilbert coordinates,
apply $U_s$, and return to the original blocks. The endpoint
identities for $U_s$ yield
\[
 T_{n,0}(u,x,y)=(I_n(u,x),y),\qquad
 T_{n,1}(u,x,y)=(x,I_{n+1}(u,y)).
\]
Thus $U_s$ moves the \emph{site} at which the extra Hilbert copy is
absorbed, from $W_n$ to $W_{n+1}$, rather than literally moving a
vector between these blocks.

\medskip
\noindent\textbf{Step 2. Global extension and exact endpoint matching.}
Extend the local transfer to $E=\elltwo\oplus_2W$ by leaving
all the other blocks unchanged:
\[
 F_{n,s}(u,x)=Q_nx+T_{n,s}\bigl(u,P_nx,P_{n+1}x\bigr),
 \qquad Q_n=I-P_n-P_{n+1}.
\]
Here the two components of $T_{n,s}$ are viewed in $W$, while
$Q_nx$ is precisely the part of $x$ outside $W_n$ and $W_{n+1}$.
Each $F_{n,s}:E\to W$ is an onto, positively homogeneous
homeomorphism. The local endpoint identities give
\[
 F_{n,0}(u,x)=Q_nx+I_n(u,P_nx)+P_{n+1}x,
\]
\[
 F_{n,1}(u,x)=Q_nx+P_nx+I_{n+1}(u,P_{n+1}x)
              =F_{n+1,0}(u,x).
\]
In particular, one transition ends at \emph{exactly} the map
with which the next begins; this identity is the compatibility
required for radial gluing.

\medskip
\noindent\textbf{Step 3. Uniform estimates and radial normalization.}
Although $U_s$ is an isometry and the $h_j$ preserve norms, they
preserve an auxiliary Hilbertian sum of the block norms, not
necessarily the norm induced by $W$ on $W_n+W_{n+1}$.
Consequently $F_{n,s}$ need not be norm preserving. We first
obtain bounds uniform in $n,s$, and then normalize the maps
radially without losing the matching endpoint identities.

\smallskip
\noindent\emph{Uniform bounds for the transition maps.}
The slack $R_n\ge2^{n+5}$ ensures
$\sqrt2\,2^{n+1}<R_n$, so every argument of $h_j$ or
$h_j^{-1}$ in the following estimates lies in a ball where its
common modulus applies.

The estimates below use the functions
\begin{equation}\label{eq:transition-functions}
\begin{aligned}
 a(v)&=(1+\sqrt2\pi)v+2\omega(v), &
 f(v)&=v+2\omega(a(v)),\\
 b(v)&=\sqrt2\pi v+2\omega(v), &
 g(v)&=v+b(v)+2\omega(b(v)).
\end{aligned}
\end{equation}
The auxiliary lemmas proved in Appendix~\ref{app:uniform-estimates}
provide the following quantitative bounds:
\[
 \frac1{\sqrt{11}}\|z\|_E\le \|F_{n,s}z\|_W\le3\|z\|_E
 \qquad(z\in E),
\]
and, for $z,z'\in B_E(2^{n+1})$, $w,w'\in B_W(2^{n+1})$ and
$s,t\in[0,1]$, where $B_E(r)$ and $B_W(r)$ denote the closed balls of
radius $r$ about $0$,
\[
\begin{aligned}
\|F_{n,s}z-F_{n,t}z'\|
 &\le f\bigl(\|z-z'\|+2^{n+1}|s-t|\bigr),\\
\|F_{n,s}^{-1}w-F_{n,t}^{-1}w'\|
 &\le g\bigl(\|w-w'\|+2^{n+1}|s-t|\bigr).
\end{aligned}
\]
The coarse bounds and the joint estimates are proved in
Lemmas~\ref{lem:coarse} and \ref{lem:modulus} of
Appendix~\ref{app:uniform-estimates}. The same lemmas show
that, for arguments in $[0,1]$, both $f$ and $g$ are bounded
by a common constant times the $\kappa^2$-power of their argument,
with this constant independent of $n$.

\smallskip
\noindent\emph{Radial normalization and its estimates.}
Set $G_{n,s}=\N(F_{n,s}):E\to W$, as in
\eqref{eq:radial-normalization}. The bounds above permit us to
apply radial normalization; for a fixed parameter its moduli obey
\eqref{eq:radial-moduli}, while the simultaneous estimate in
Lemma~\ref{lem:radial} also controls variations in $s$.
Together with Lemma~\ref{lem:coarse}, this shows that each
$G_{n,s}$ is a norm-preserving homeomorphism and
\begin{equation}\label{eq:Bnends}
 G_{n,1}=G_{n+1,0},\qquad G_{n,s}^{-1}=\N(F_{n,s}^{-1}).
\end{equation}
Lemmas~\ref{lem:modulus} and \ref{lem:radial}, together with
the preceding uniform bounds, therefore give a constant $C>0$,
depending only on $C_h$ and $\kappa$, for which
\begin{align}
 \|G_{n,s}z-G_{n,t}z'\|_W
 &\le C\bigl(\|z-z'\|_E+2^{n+1}|s-t|\bigr)^{\kappa^2},
 \label{eq:Bforward}\\
 \|G_{n,s}^{-1}w-G_{n,t}^{-1}w'\|_E
 &\le C\bigl(\|w-w'\|_W+2^{n+1}|s-t|\bigr)^{\kappa^2}.
 \label{eq:Binverse}
\end{align}
Here $z,z'\in B_E(2^{n+1})$, $w,w'\in B_W(2^{n+1})$,
and $s,t\in[0,1]$; each inequality is asserted when the quantity
in its parentheses is at most $1$. The constant is independent
of $n,s,t$.

\medskip
\noindent\textbf{Step 4. Scale selection and radial gluing.}
We now choose where to absorb according to the radius: on the
annulus $2^n\le r\le2^{n+1}$ the parameter $s_n(r)$ runs
from $0$ to $1$, so the absorption passes from $W_n$ to
$W_{n+1}$. Define a norm-preserving homeomorphism
$G_r:E\to W$ for each $r\ge0$ by
\[
 G_r=\begin{cases}
 G_{1,0},&0\le r\le2,\\
 G_{n,s_n(r)},&2^n\le r\le2^{n+1},\quad n\ge1,
 \end{cases}
 \qquad s_n(r)=\frac{r-2^n}{2^n}.
\]
This is consistent at every boundary by \eqref{eq:Bnends}.
Define
\[
 G(z)=G_{\|z\|}(z).
\]
Because each $G_r$ preserves norms, the inverse of $G$ is given by
\[
 G^{-1}(w)=G_{\|w\|}^{-1}(w).
\]
Indeed, $\|G(z)\|=\|z\|$ and
$\|G_r^{-1}(w)\|=\|w\|$, so
\[
 \begin{aligned}
 G^{-1}(G(z))&=G_{\|z\|}^{-1}G_{\|z\|}(z)=z,\\
 G(G^{-1}(w))&=G_{\|w\|}G_{\|w\|}^{-1}(w)=w.
 \end{aligned}
\]

Let $d=\|z-z'\|\le1/3$. When both radii lie in the same
annulus $[2^n,2^{n+1}]$, we have
\[
 2^{n+1}|s_n(\|z\|)-s_n(\|z'\|)|
 =2|\|z\|-\|z'\||\le2d.
\]
Consequently,
\[
 \|z-z'\|+2^{n+1}|s_n(\|z\|)-s_n(\|z'\|)|
 \le3d\le1,
\]
and \eqref{eq:Bforward} yields
\[
 \|G(z)-G(z')\|\le C(3d)^{\kappa^2}.
\]
The core $[0,2]$ has the same estimate with fixed $G_{1,0}$.
If the two radii straddle a boundary, choose a point $z_*$ on
the segment $[z,z']$ whose norm equals that boundary radius.
Since distinct boundaries are at least two units apart, at most
one can be crossed when $d\le1/3$. Each subsegment has length
at most $d$, whence
\[
 \|G(z)-G(z')\|\le2C(3d)^{\kappa^2}.
\]
The identical argument using \eqref{eq:Binverse} gives
\[
 \|G^{-1}(w)-G^{-1}(w')\|
 \le2C(3\|w-w'\|)^{\kappa^2}
\]
for $\|w-w'\|\le1/3$. Thus both $G$ and its inverse
are uniformly continuous, proving the theorem.
\end{proof}

\subsection{Application to the derived Tsirelson space}\label{subsec:application-stabilization}

We now apply the block construction and the gluing theorem to $Z$.

\begin{theorem}\label{thm:absorb}
The spaces $Z$ and $Z\oplus\ell_2$ are uniformly homeomorphic but not
linearly isomorphic.
\end{theorem}
\begin{proof}
Let $(\mathbb M_n)_{n\ge1}$ be the sets of
Proposition~\ref{prop:block-data}, and let $\mathbb M_0$ be the finite
complement of their union. The coordinate projections are contractions
on both $T^2$ and its dual; they therefore act contractively on
quotient jets. Hence the real derived blocks $Z_{\mathbb M_n}$ form an
unconditional decomposition of $\widetilde Z=[Z_{\mathbb M_n}]_{n\ge1}$,
and $Z\simeq Z_{\mathbb M_0}\oplus\widetilde Z$. In fact, multiplication
by a sequence $(a_n)$ with $|a_n|\le1$, constant on each $\mathbb M_n$,
is contractive on $T^2$ and on its dual, hence on $\widetilde Z$ by
Lemma~\ref{lem:lift}; so the suppression norm of
Theorem~\ref{thm:quantitative-real-gluing} coincides with the norm of
$\widetilde Z$. Proposition~\ref{prop:uniform-block-homeomorphisms}
provides the needed norm-preserving real homeomorphisms on balls of
radius $R_n=2^{n+5}$; Theorem~\ref{thm:quantitative-real-gluing},
applied with $W=\widetilde Z$ and $W_n=Z_{\mathbb M_n}$, shows that
$\widetilde Z$ and $\widetilde Z\oplus_2\ell_2$ are uniformly
homeomorphic. Reinserting the finite-dimensional block
$Z_{\mathbb M_0}$ proves the uniform
homeomorphism assertion.

By Corollary~\ref{cor:nohilbert-real},
$Z$ contains no complemented copy of $\ell_2$, whereas
$Z\oplus\ell_2$ contains one. Thus the two spaces cannot
be linearly isomorphic.
\end{proof}

\section{Uniform classification of \texorpdfstring{$Z$}{Z}}\label{sec:classification}

The absorption theorem supplies one of the three candidate linear
types. We now use asymptotic Hilbertian geometry and the
JLS stabilization and Edelstein--Wojtaszczyk splitting arguments
to show that there are no others, leaving the hyperplane obstruction
to the next section.

Recall that a Banach space $E$ is \emph{asymptotically Hilbertian}
if there is a constant $D\ge1$ such that, for every $n$, some
finite-codimensional subspace $E_n\subseteq E$ has the property that
every $n$-dimensional subspace of $E_n$ is $D$-isomorphic to a Hilbert
space. This is the notion called asymptotically $\mathcal L_2$ in
\cite[Definition~2.3]{JLS}; as JLS note, the two notions agree.

\begin{lemma}
\label{lem:Z0-asymptotic-L2}
The real derived space $Z$ is separable and asymptotically
Hilbertian.
\end{lemma}
\begin{proof}
The complex derived space $Z(T^2)$ is a weak Hilbert space
by \cite{JS}, hence it is asymptotically Hilbertian.  The comparison
\eqref{eq:F2Finfty} allows us to use the equivalent jet norm adopted
here.  Thus there is a constant $D$ such that for every $n$ one can
find a complex finite-codimensional subspace $F_n$ of
$Z(T^2)$ whose complex subspaces of dimension at most $n$
are $D$-isomorphic to Hilbert spaces.

Fix $n$ and put $G_n=F_n\cap Z$. This is a real
finite-codimensional subspace of $Z$.  For any real subspace
$E\subset G_n$ of dimension $n$, its complex linear span
$E+iE$ is contained in $F_n$ and has complex dimension $n$:
indeed the coordinate conjugation fixes $E$, so
$E\cap iE=\{0\}$ in the underlying real space.
The $D$-isomorphism of $E+iE$ onto a complex Hilbert space,
restricted to $E$, is a real-linear $D$-isomorphism onto a
real Hilbert subspace.  Thus the $n$-dimensional real subspaces
of $G_n$ are uniformly Hilbertian, which is the required property.
Separability follows from the construction of $Z$ as a
closed real subspace of the separable complex derived space.
\end{proof}

We recall the reduction implicit in the proof of
\cite[Proposition~2.9]{JLS}. The first step is nonlinear-to-linear stabilization; the
second is a linear splitting argument of Edelstein--Wojtaszczyk.

\begin{proposition}[JLS stabilization]
\label{prop:jls-stabilization}
Let $E$ be a separable real asymptotically Hilbertian space,
and let $F$ be uniformly homeomorphic to $E$. Then
\begin{equation}\label{eq:jls-real-stable}
E\oplus\ell_2\simeq{}F\oplus\ell_2.
\end{equation}
\end{proposition}
\begin{proof}
This is the claim in \cite[proof of Proposition~2.9]{JLS}.
The authors state explicitly in the remark following that proof that
the assumptions about complemented copies of $\ell_2$ and about
hyperplanes are not used in establishing the claim. Their proof first
obtains a Lipschitz equivalence after Hilbert stabilization and then
uses its derivative and ultrapower arguments to deduce the
\emph{linear} isomorphism \eqref{eq:jls-real-stable}.
\end{proof}

The second part of the argument is independent of uniform maps.

\begin{proposition}[The Edelstein--Wojtaszczyk reduction]
\label{jlsas}
Let $E,F$ be infinite-dimensional Banach spaces over $\mathbb R$.
Suppose that $E$ contains no complemented copy of $\ell_2$ and that
\begin{equation}\label{eq:stable-F}
E\oplus \ell_2\simeq
F\oplus \ell_2.
\end{equation}
Then either
\[
F\simeq E\oplus \ell_2,
\]
or there are $m,n\in\mathbb N_0$ and a Banach space $U$ such that
\begin{equation}\label{eq:finite-dim-common-core}
E\simeq U\oplus\mathbb R^n,
\qquad
F\simeq U\oplus\mathbb R^m.
\end{equation}
Consequently, in the second case, $F$ is isomorphic to
$E\oplus\mathbb R^{m-n}$ if $m\ge n$, and to a finite-codimensional
subspace (equivalently, a finite-dimensional quotient) of $E$ if $n>m$.
\end{proposition}
\begin{proof}
If $F$ contains a complemented copy of $\ell_2$, then
$F\simeq F\oplus \ell_2$ because
$\ell_2\simeq \ell_2\oplus \ell_2$.
Together with \eqref{eq:stable-F} this yields the first alternative.

Suppose that $F$ contains no complemented copy of $\ell_2$.
Every bounded operator $E\to\ell_2$ is strictly singular, by the
argument in the proof of Corollary~\ref{cor:allss-real}, which uses only
that $E$ contains no complemented copy of $\ell_2$.

Use \eqref{eq:stable-F} to write $E\oplus\ell_2=F'\oplus W$ with
$F'\simeq F$ and $W\simeq\ell_2$. Since all bounded operators
$E\to\ell_2$ are strictly singular, the decomposition theorem of
Edelstein and Wojtaszczyk \cite{EW} (see also \cite[Theorem~A]{CKT}),
applied to the complemented subspace $W$, gives an automorphism $f$ of
$E\oplus\ell_2$ such that $f(W)=G\oplus H$, where $G=f(W)\cap E$ is
complemented in $E$ and $H=f(W)\cap\ell_2$ is complemented in $\ell_2$.
The space $G$ is complemented in $E$ and isomorphic to a complemented
subspace of $W\simeq\ell_2$; hence it is finite-dimensional, say
$n=\dim G$. Since $f(F')$ is a complement of $f(W)$,
\[
 F\simeq (E\oplus\ell_2)/(G\oplus H)\simeq E/G\oplus\ell_2/H .
\]
The Hilbert space $\ell_2/H$ is finite-dimensional, since otherwise $F$
would contain a complemented copy of $\ell_2$; say $m=\dim\ell_2/H$. Let
$U$ be a complement of $G$ in $E$, so that $U\simeq E/G$. Then
$E\simeq U\oplus\mathbb R^n$ and $F\simeq U\oplus\mathbb R^m$, which proves
\eqref{eq:finite-dim-common-core}.

If $m\ge n$, the common-core expressions immediately give
$F\simeq E\oplus\mathbb R^{m-n}$. If $n>m$, they give
$E\simeq F\oplus\mathbb R^{n-m}$, and the inverse image of $F$
under this isomorphism is a finite-codimensional complemented
subspace of $E$. Since finite-dimensional subspaces of Banach spaces are complemented,
this also gives the corresponding realization as a quotient by a
finite-dimensional subspace.
\end{proof}

\begin{corollary}
\label{cor:jls-real-finite}
Let $E$ be a separable real asymptotically Hilbertian space
without complemented copies of $\ell_2$. If $F$ is uniformly
homeomorphic to $E$, then either $F\simeq{}E\oplus\ell_2$
or $F$ is a finite-dimensional enlargement or a finite-codimensional
subspace of $E$.
\end{corollary}
\begin{proof}
Combine Proposition~\ref{prop:jls-stabilization} with
Proposition~\ref{jlsas} over $\mathbb R$.
\end{proof}

\medskip
We can now describe the entire uniform homeomorphism class of $Z$
up to linear isomorphism, without using the hyperplane obstruction.

\begin{theorem}\label{thm:uniform-classification}
Every real Banach space uniformly homeomorphic to $Z$ is linearly
isomorphic to one of
\[
Z,\qquad Z\oplus\mathbb R,\qquad
Z\oplus\ell_2.
\]
Conversely, all three spaces are uniformly homeomorphic to $Z$.
\end{theorem}
\begin{proof}
Suppose that $E$ is uniformly homeomorphic to $Z$.
By Lemma~\ref{lem:Z0-asymptotic-L2},
Corollary~\ref{cor:nohilbert-real}, and the JLS--Edelstein--Wojtaszczyk
reduction (Corollary~\ref{cor:jls-real-finite}), either
$E\simeq{}Z\oplus\ell_2$ or $E$ differs
from $Z$ by a finite-dimensional enlargement or a
finite-codimensional subspace.
By Corollary~\ref{cor:shift}, $Z$ is isomorphic to each of its
even-codimensional coordinate tails $[v_j]_{j\ge2n+1}$. Any two closed
subspaces of the same finite codimension in a Banach space are related
by a bounded automorphism. Hence every even-codimensional subspace of
$Z$ is isomorphic to $Z$.
If $Y\subset Z$ has odd finite codimension, choose a hyperplane
$Y'\subset Y$. Then $Y'$ has even codimension in $Z$, so
$Y\simeq Y'\oplus\mathbb R\simeq Z\oplus\mathbb R$.
Finally, $Z\simeq Z\oplus\mathbb R^2$ by Corollary~\ref{cor:shift},
and hence all finite-dimensional enlargements of $Z$ reduce to the
same two types.

Conversely, $Z\oplus\ell_2$ is uniformly
homeomorphic to $Z$ by Theorem~\ref{thm:absorb}. Taking the
$\ell_2$-sum of that uniform homeomorphism with the identity on
$\mathbb R$ and using
$\ell_2\oplus_2\mathbb R\simeq\ell_2$
shows that $Z\oplus\mathbb R$ is uniformly homeomorphic to
$Z$ as well. Finally, a linear isomorphism is a uniform
homeomorphism, proving the converse for each of the three types.
\end{proof}

Uniform quotient maps were introduced by Bates, Johnson, Lindenstrauss,
Preiss and Schechtman \cite{BJLPS}: a map $f:X\to Y$ between Banach
spaces is a \emph{uniform quotient map} if it is uniformly continuous
and onto, and for every $\varepsilon>0$ there is $\delta>0$ such that
$f(B(x,\varepsilon))\supseteq B(f(x),\delta)$ for every $x\in X$.
Benyamini and Lindenstrauss classified the uniform quotients of $T^2$
\cite[Corollary~11.20]{BL}. Theorem~\ref{thm:absorb} gives the analogue
for $Z$.

\begin{corollary}\label{cor:uniform-quotients}
A Banach space is a uniform quotient of $Z$ if and only if it is
isomorphic to a linear quotient of $Z\oplus\ell_2$.
\end{corollary}
\begin{proof}
We follow \cite[Corollary~11.20]{BL}. By Theorem~\ref{thm:absorb}, $Z$
and $Z\oplus\ell_2$ are uniformly homeomorphic, so they have the same
uniform quotients; this gives one implication. Conversely, let $F$ be a
uniform quotient of $Z$. The space $Z$ is superreflexive, being a
twisted sum of Hilbert spaces \cite[Theorem~2]{ELP}. Hence, by
\cite[Theorem~11.18]{BL}, $F$ is isomorphic to a linear quotient of an
ultrapower $Z_{\mathcal U}$. Since $Z$ is reflexive,
$(x_i)_{\mathcal U}\mapsto\text{w-}\lim_{\mathcal U}x_i$ is a norm-one
projection of $Z_{\mathcal U}$ onto $Z$. Its kernel $Z_{\mathcal U,0}$ is
isomorphic to a Hilbert space. Indeed, let $G\subseteq Z_{\mathcal U,0}$
have dimension $n$ and basis $g^k=(x_i^k)_{\mathcal U}$, and let
$E_n=\bigcap_{j\le m}\ker\varphi_j$ be as in
Lemma~\ref{lem:Z0-asymptotic-L2}. Since $\varphi_j(x_i^k)\to0$ along
$\mathcal U$, for $\mathcal U$-almost all $i$ the span of
$x_i^1,\dots,x_i^n$ is a small perturbation of an $n$-dimensional
subspace of $E_n$. Hence $G$ is $D$-isomorphic to a Hilbert space. A
Banach space whose finite-dimensional subspaces are uniformly Euclidean
is isomorphic to a Hilbert space, so $Z_{\mathcal U}\simeq Z\oplus H$
for a Hilbert space $H$. Finally, $F$ is reflexive and separable, and
$F^*$ embeds in $Z^*\oplus H$ as the annihilator of the kernel of the
quotient map. Being separable, it lies in $Z^*\oplus H_0$ for a
separable closed subspace $H_0$ of $H$. By duality, $F$ is a quotient
of $Z\oplus H_0$, and hence of $Z\oplus\ell_2$.
\end{proof}

\begin{remark}\label{rem:pavings}
$Z$ is not determined by its pavings in the sense of
\cite[Definition~7.1]{JLS}: $Z$ and $Z\oplus\ell_2$ have a common
paving, but they are not isomorphic by Theorem~\ref{thm:absorb}.
Indeed, if $C\subseteq\mathbb N$ is finite with $|C|\le\min C$, the
definition of the Tsirelson norm gives
$\frac12\sum_{k\in C}|a_k|\le\|\sum_{k\in C}a_ke_k\|_T\le\sum_{k\in C}|a_k|$.
Hence the identity on $\mathbb R^C$ is $\sqrt2$-bounded in both
directions between $T^2(C)$ and $\ell_2(C)$, and between their duals.
As in Lemma~\ref{lem:lift}, it induces a uniform isomorphism between
$Z_C$ and the derived space $\ell_2(C)\oplus_2\ell_2(C)$ of the couple
$(\ell_2(C),\ell_2(C))$. Choose integers $a_1<a_2<\cdots$ and finite
intervals $C_N$ with $|C_N|=N$, $a_N<\min C_N$, $N\le\min C_N$ and
$\max C_N\le a_{N+1}$. Since the FDD is unconditional, the spaces
\[
 Z_{\{1,\dots,a_N\}\cup C_N}\simeq Z_{\{1,\dots,a_N\}}\oplus Z_{C_N}
\]
form a paving of $Z$, uniformly isomorphic to the paving
$Z_{\{1,\dots,a_N\}}\oplus\ell_2^{2N}$ of $Z\oplus\ell_2$. Since spaces
with a common paving have the same finite-dimensional subspaces, $Z$ is
not determined by its finite-dimensional subspaces in the sense of
\cite[Definition~7.2]{JLS} either.
\end{remark}

The distinction between the first two linear types will be
established in the next section. By Theorem~\ref{thm:absorb},
the Hilbert-stabilized type is distinct from the others, and
Theorem~\ref{thm:uniform-classification} leaves exactly one question: whether $Z$ is linearly isomorphic to
$Z\oplus\mathbb R$. The next section resolves this by studying the
hyperplanes of $Z$.

\section{Linear rigidity}\label{sec:rigidity}
The uniform classification obtained above leaves the distinction
between $Z$ and its hyperplanes as the remaining linear obstruction.
In this section we prove Theorems~B and~C. Our route follows the
symplectic--Fredholm strategy of Das, Ferenczi and Rosendal~\cite{DFR}
for the real Kalton--Peck space $Z_2$, but the Fredholm property is
obtained from a compact discrepancy theorem which uses only conditions
($\alpha$)--($\gamma$) of the Introduction. We first establish the symplectic form,
then prove compact discrepancy for triangular operators, and finally
derive the Fredholm and parity obstructions to hyperplanes.

\smallskip
\noindent\emph{Standing assumptions.} Throughout this section, except in
Subsection~\ref{subsec:examples}, $X$ is a reflexive Banach sequence lattice with a normalized
$1$-unconditional basis satisfying ($\alpha$)--($\gamma$), and we write $Z_X=Z_{\mathbb R}(X)$
for the real form of its derived space; for $X=T^2$ this is the
space $Z$ of the rest of the paper. As in Section~\ref{sec:prelim},
$Z_{\mathbb M}$ is the real derived space of the coordinate couple
$(X(\mathbb M),X(\mathbb M)^*)$, with canonical maps $i_{\mathbb M}$ and
$q_{\mathbb M}$, and $\Omega$ is the Lozanovski\u{\i} centralizer. As
noted in Subsection~\ref{subsec:singular}, the dual part of
Lemma~\ref{lem:block}, Lemmas~\ref{lem:lift}
and~\ref{lem:analytic-retract}, and Remark~\ref{rem:real-retract} hold for
$X$, with constants depending only on the constant in ($\alpha$).
By ($\beta$) and duality, the maps $r_0,r_1$ of
Lemma~\ref{lem:evenodd-transport} are isomorphisms of $X$ onto
$X(\mathbb M^j)$ and of $X^*$ onto $X(\mathbb M^j)^*$, so the conclusion of
that lemma holds for $Z_X$.

We begin by recalling the terminology.
A bounded bilinear form $\Phi:E\times E\to\mathbb R$ on a real Banach space is
\emph{alternating} if $\Phi(z,z)=0$ for every $z\in E$, or equivalently
$\Phi(z,w)=-\Phi(w,z)$. It determines a bounded operator
\[
 D_\Phi:E\longrightarrow E^*,\qquad
 (D_\Phi z)(w)=\Phi(z,w).
\]
The form is \emph{nondegenerate} if $D_\Phi$ is injective. A bounded,
alternating, nondegenerate form is called \emph{symplectic}; it is
\emph{strongly symplectic} if $D_\Phi$ is an isomorphism of $E$
onto $E^*$. In infinite dimension, nondegeneracy alone does not imply
this stronger property. Thus $D_\Phi$ plays the role of the Riesz
identification with the dual, but is induced by a skew pairing rather
than an inner product.

For finite-coordinate pairs in $Z_X$ define
\begin{equation}\label{eq:omega}
 \sigma\big((y,x),(v,u)\big)
 =\langle y,u\rangle-\langle x,v\rangle,
\end{equation}
where the brackets denote the real bilinear pairing. Initially
\eqref{eq:omega} is defined on finite-coordinate pairs; for the twisted
norm of $Z_X$, its boundedness and strong nondegeneracy are proved in the
next lemma.

\begin{lemma}\label{lem:symplectic}
The formula \eqref{eq:omega} defines a bounded, alternating,
strong symplectic form on $Z_X$.
\end{lemma}
\begin{proof}
Let $F,G\in\cF(X_{\mathbb C},(X^*)_{\mathbb C})$ have real
value and derivative at $1/2$. The scalar function
\[
 h(z)=\langle F(z),G(1-z)\rangle
\]
is analytic and bounded in the strip: on each boundary one factor
belongs to $X_{\mathbb C}$ and the other to $(X^*)_{\mathbb C}$,
with bounds controlled by $\|F\|_{\cF}\|G\|_{\cF}$. Since the disc of radius $1/2$ about $1/2$ lies in $\mathbb S$, the
Cauchy estimate and the maximum principle give
$|h'(1/2)|\le2\sup_{\mathbb S}|h|\le2\|F\|_{\cF}\|G\|_{\cF}$. Differentiation gives
\[
 h'(1/2)=\langle F'(1/2),G(1/2)\rangle-
 \langle F(1/2),G'(1/2)\rangle.
\]
Taking the infima over representations proves that \eqref{eq:omega}
extends continuously. Alternation is immediate.

Consider the operator $D_\sigma:Z_X\to Z_X^*$ associated with
the extended form. On the inclusion and quotient in
\eqref{eq:extension} one has
\[
 D_\sigma i=q^*,\qquad i^*D_\sigma=-q,
\]
where the real Hilbert space is identified with its dual. Thus
$D_\sigma$ maps the canonical exact sequence to the dual exact
sequence, with isomorphisms on its first and third terms (one
of them with sign $-$). By the five lemma for short exact
sequences of Banach spaces, $D_\sigma$ is an isomorphism.
\end{proof}

Since the form is strong, every $T\in\mathcal L(Z_X)$ has a
unique \emph{symplectic adjoint} $T^+$, characterized by
\begin{equation}\label{eq:symplectic-adjoint}
 \sigma(Tz,w)=\sigma(z,T^+w),\qquad z,w\in Z_X.
\end{equation}
With the convention $(D_\sigma z)(w)=\sigma(z,w)$ fixed above,
its formula is
\[
 T^+=D_\sigma^{-1}T^*D_\sigma.
\]
Indeed, alternation gives
\[
 \sigma(z,T^+w)
 =-\bigl(D_\sigma T^+w\bigr)(z)
 =-\bigl(T^*D_\sigma w\bigr)(z)
 =-\sigma(w,Tz)
 =\sigma(Tz,w).
\]
Thus $T^+$ is the ordinary Banach-space adjoint transported through
the identification $D_\sigma$; it satisfies
$(ST)^+=T^+S^+$ and $(T^+)^+=T$.

\subsection{Triangular regularization and compact discrepancy}\label{subsec:compact-discrepancy}

The idea of comparing the operators induced on the kernel and on the
quotient goes back to Johnson, Lindenstrauss and Schechtman
\cite[Section~5]{JLS80}, who showed that a strictly singular perturbation
of every operator on $Z_2$ into one preserving the kernel would yield
their conjecture. For $Z_2$, Castillo, Cuellar, Ferenczi and Moreno
proved that a kernel-preserving operator induces operators on the kernel
and on the quotient that differ by a compact operator
\cite[Corollary~5.9]{CCFM}, and deduced that no complex structure on a
hyperplane of $Z_2$ is compatible with the Kalton--Peck map
\cite[Theorem~5.6]{CCFM}. Proposition~\ref{prop:regularize} and
Theorem~\ref{thm:compact} provide a local version of this
perturbation and extend the compact discrepancy to $Z_X$.

We use the block estimate ($\alpha$), together with its dual form
(Lemma~\ref{lem:block}). The indices representing successive blocks may
lie outside their supports; the corresponding coordinate maps are
bounded at both endpoints, so Lemma~\ref{lem:lift} applies to them. By
($\gamma$) and Proposition~\ref{prop:singular}, the canonical quotient map
$q:Z_X\to\elltwo$ is strictly singular, and
so are the coordinate quotients $q_{\mathbb M}$, which are restrictions
of $q$.

The real analytic retractions from Lemma~\ref{lem:analytic-retract}
and Remark~\ref{rem:real-retract} apply to $X$, with bounds
independent of the selected blocks and with the exact identities
\eqref{eq:retract-arrows} on the kernel and quotient levels.

We shall use the standard fact that a compact operator on a
Hilbert space sends orthonormal coordinate vectors to a norm-null
sequence. We also need the following coordinate estimate.

\begin{lemma}\label{lem:coordinate}
Let $\mathbb M\subseteq\mathbb N$ be infinite. For the normalized
real Lozanovski\u{\i} centralizer,
\[
 \sup_{k\in\mathbb M}|\Omega_{\mathbb M}(x)_k|\le\frac2e\|x\|_2
 \qquad (x\in \elltwo(\mathbb M)).
\]
Consequently the first-coordinate functionals
$\phi_k(y,x)=y_k$ are uniformly bounded on $Z_{\mathbb M}$.
\end{lemma}
\begin{proof}
By homogeneity suppose $\|x\|_2=1$ and write
$|x_k|^2=a_kb_k$, with $0\le a_k,b_k\le1$.
For $x_k\ne0$ one has $|x_k|^2\le a_k,b_k\le1$. Thus
\[
 |\Omega_{\mathbb M}(x)_k|=|x_k|\left|\log\frac{b_k}{a_k}\right|
 \le 2|x_k|\log(1/|x_k|)\le 2/e.
\]
The estimate for $y_k$ follows from
$y=(y-\Omega_{\mathbb M}(x))+\Omega_{\mathbb M}(x)$ and \eqref{eq:quasi}.
\end{proof}

Recall that an operator is \emph{upper semi-Fredholm} if it has closed
range and finite-dimensional kernel; equivalently, it is bounded below
on some finite-codimensional subspace. The next lemma controls the
operator induced on the quotient by a bounded-below triangular map: if
the twisting of $E_1$ is genuine, this operator cannot crush an
infinite-dimensional direction of the quotient.

\begin{lemma}\label{lem:semi-fredholm-quotient}
Suppose $0\to \elltwo\xrightarrow{i_1}E_1\xrightarrow{q_1}\elltwo\to0$
 and $0\to \elltwo\xrightarrow{i_2}E_2\xrightarrow{q_2}\elltwo\to0$
are real Hilbert extensions, with $q_1$ strictly singular.
If $V:E_1\to E_2$ is bounded below and
$Vi_1=i_2A$, $q_2V=Bq_1$ for bounded $A,B$, then $B$ is upper
semi-Fredholm.
\end{lemma}
\begin{proof}
Suppose that $B$ is not upper semi-Fredholm. Then $B$ is not bounded
below on any finite-codimensional subspace of $\elltwo$, so choosing
unit vectors one at a time, each orthogonal to the previous ones, we
obtain an orthonormal sequence $(h_n)$ with $\sum_n\|Bh_n\|$ as small as
we wish. Put $F=[h_n]_{n\ge1}$ and $W=q_1^{-1}(F)$.

We correct $V$ so that it maps $W$ into the kernel. Lift each $Bh_n$ to
$r_n\in E_2$ with $q_2r_n=Bh_n$ and $\|r_n\|\le c\|Bh_n\|$, where $c$ is
an open mapping constant for $q_2$, and put
\[
 Lz=\sum_n\langle q_1z,h_n\rangle r_n .
\]
Then $\|L\|\le c\|q_1\|\sum_n\|Bh_n\|$ is as small as we wish. For
$z\in W$ we have $q_1z=\sum_n\langle q_1z,h_n\rangle h_n$, hence
\[
 q_2Vz=Bq_1z=\sum_n\langle q_1z,h_n\rangle Bh_n=q_2Lz ,
\]
and $V-L$ maps $W$ into $\ker q_2=i_2(\elltwo)$. If $\|L\|$ is smaller
than the lower bound of $V$, then $V-L$ is bounded below, so $W$ is
isomorphic to a closed subspace of the Hilbert space $i_2(\elltwo)$.

This contradicts the strict singularity of $q_1$. Since $W$ is
Hilbertian, the kernel $i_1(\elltwo)$ of the surjection
$q_1|_W:W\to F$ is complemented in $W$, so $q_1|_W$ has a bounded
linear section $s:F\to W$. Then $q_1$ is bounded below on the
infinite-dimensional subspace $s(F)$.
\end{proof}

These preparations yield the following \emph{local triangular
regularization}: after restricting to an infinite coordinate subset,
a bounded-below operator can be approximated by one respecting the
kernel and quotient of the derived extension.

\begin{proposition}\label{prop:regularize}
Let $\mathbb M_1,\mathbb M_2\subseteq\mathbb N$ be infinite, and let
$U:Z_{\mathbb M_1}\to Z_{\mathbb M_2}$ be bounded below. For every
$\eta>0$ there are an infinite $\mathbb M_1''\subseteq\mathbb M_1$ and a bounded-below
$U_0:Z_{\mathbb M_1''}\to Z_{\mathbb M_2}$ such that
$\|U_0-U|_{Z_{\mathbb M_1''}}\|<\eta$ and
\[
 U_0i_{\mathbb M_1''}=i_{\mathbb M_2}A,\qquad q_{\mathbb M_2}U_0=Bq_{\mathbb M_1''},
\]
where $A$ and $B$ are bounded below.
\end{proposition}
\begin{proof}
Let $\lambda>0$ be a lower bound for $U$, let $c$ be an open mapping
constant for $q_{\mathbb M_2}$, and let $\phi_k(y,x)=y_k$ be the
coordinate functionals, which are uniformly bounded by
Lemma~\ref{lem:coordinate}. Fix $\delta>0$ with
$c\,\delta\sup_k\|\phi_k\|<\min\{\eta,\lambda/2\}$.

\emph{The part crossing from kernel to quotient is compact.} The operator
$G_0=q_{\mathbb M_2}Ui_{\mathbb M_1}:\elltwo(\mathbb M_1)\to\elltwo(\mathbb M_2)$
factors through the strictly singular map $q_{\mathbb M_2}$ and acts
between Hilbert spaces, so it is compact. Hence $\|G_0e_k\|\to0$, and we
may choose an infinite $\mathbb M_1'\subseteq\mathbb M_1$ with
$\sum_{k\in\mathbb M_1'}\|G_0e_k\|<\delta$.

\emph{Triangular correction.} As in the proof of
Lemma~\ref{lem:semi-fredholm-quotient}, lift each $G_0e_k$ to
$r_k\in Z_{\mathbb M_2}$ with $\|r_k\|\le c\|G_0e_k\|$, and put
\[
 L(y,x)=\sum_{k\in\mathbb M_1'}\phi_k(y,x)\,r_k,
 \qquad (y,x)\in Z_{\mathbb M_1'}.
\]
Then, for $(y,x)\in Z_{\mathbb M_1'}$,
\[
 \|L(y,x)\|\le\sum_{k\in\mathbb M_1'}|\phi_k(y,x)|\,\|r_k\|
 \le\sup_k\|\phi_k\|\,\|(y,x)\|\,c\sum_{k\in\mathbb M_1'}\|G_0e_k\|,
\]
and $\sup_k\|\phi_k\|<\infty$ by Lemma~\ref{lem:coordinate}. Hence
$\|L\|\le c\,\delta\sup_k\|\phi_k\|<\min\{\eta,\lambda/2\}$. Since
$L(e_k,0)=r_k$, the operator $U_0=U|_{Z_{\mathbb M_1'}}-L$ satisfies
\[
 q_{\mathbb M_2}U_0i_{\mathbb M_1'}e_k=G_0e_k-q_{\mathbb M_2}r_k=0 .
\]
Thus $U_0$ maps the kernel into the kernel and induces bounded maps $A$
and $B$. Since $\|L\|<\lambda/2$, $U_0$ is bounded below by $\lambda/2$,
and so is its restriction $A$ to the kernel.

\emph{The quotient part on a tail.} By
Lemma~\ref{lem:semi-fredholm-quotient}, $B$ is upper semi-Fredholm. Let
$P_K$ be the orthogonal projection onto $\ker B$, and let $c_1>0$ be a
lower bound for $B$ on $(\ker B)^\perp$. As in the claim in the proof
of Theorem~D, a tail almost avoids the
finite-dimensional kernel: if $Q_{\ge N}$ is the coordinate projection
onto $\{k\in\mathbb M_1':k\ge N\}$, then
$\|P_KQ_{\ge N}\|=\|Q_{\ge N}P_K\|\to0$. Choose $N$ with
$\|P_KQ_{\ge N}\|\le1/2$. For $x$ in the range of $Q_{\ge N}$,
\[
 \|Bx\|=\|B(x-P_Kx)\|\ge c_1\|x-P_Kx\|\ge\tfrac{c_1}{2}\|x\| .
\]
Put $\mathbb M_1''=\{k\in\mathbb M_1':k\ge N\}$ and restrict $U_0$ to
$Z_{\mathbb M_1''}$. The induced maps are the restrictions of $A$ and
$B$, both bounded below, and
$\|U_0-U|_{Z_{\mathbb M_1''}}\|\le\|L\|<\eta$.
\end{proof}

\begin{theorem}\label{thm:compact}
Let $\mathbb M_1,\mathbb M_2\subseteq\mathbb N$ be infinite coordinate sets and let
$U:Z_{\mathbb M_1}\to Z_{\mathbb M_2}$ be bounded. Suppose that
\[
 Ui_{\mathbb M_1}=i_{\mathbb M_2}A,\qquad q_{\mathbb M_2}U=Bq_{\mathbb M_1}
\]
for bounded $A,B:\elltwo(\mathbb M_1)\to \elltwo(\mathbb M_2)$. Then
\[
\boxed{\ A-B\in\calK(\elltwo(\mathbb M_1),\elltwo(\mathbb M_2)).\ }
\]
\end{theorem}
\begin{proof}
Put $S=A-B$ and assume that $S$ is not compact. We first find blocks on
which $S$ is large. Since strictly singular operators between Hilbert
spaces are compact, $S$ is not strictly singular, so there are an
infinite-dimensional closed $W\subseteq \elltwo(\mathbb M_1)$ and
$\delta>0$ such that $\|Sw\|_2\ge\delta\|w\|_2$ for $w\in W$.
Inductively construct normalized finite blocks $u_n\in \elltwo(\mathbb M_1)$ and
$v_n\in \elltwo(\mathbb M_2)$, whose two supports lie jointly in successive,
disjoint coordinate intervals, such that
\begin{equation}\label{eq:Smatches}
\|Su_n-\lambda_nv_n\|_2\longrightarrow0,
\qquad \lambda_n\ge\delta/2.
\end{equation}
Indeed, after ending the preceding supports at $r$ and writing
$P_{\le r}$ for the coordinate projection onto $[1,r]$, take a unit
vector in the infinite-dimensional subspace
$W\cap\ker P_{\le r}\cap\ker(P_{\le r}S)$, approximate it by a
normalized finite block $u_n$ beyond $r$, and approximate $Su_n$
by a finite block $z_n$ beyond $r$. Take $\lambda_n=\|z_n\|_2$,
$v_n=z_n/\|z_n\|_2$, and make the approximation errors summable.

Next we transfer this information to the diagonal of an operator
between coordinate derived spaces. Choose $k_n\in\supp u_n$ and
$l_n\in\supp v_n$, and write $\mathbb M_1'=\{k_n\}$,
$\mathbb M_2'=\{l_n\}$. For each $n$, the indices $k_n$ and $l_n$ lie in
the same interval of a successive sequence of intervals. Hence
($\alpha$), in the form \eqref{eq:blockXp}, applied to the blocks
$b_ne_{l_n}$ with representatives $k_n$, gives
\[
 K^{-1}\Big\|\sum_nb_ne_{k_n}\Big\|_X\le\Big\|\sum_nb_ne_{l_n}\Big\|_X
 \le K\Big\|\sum_nb_ne_{k_n}\Big\|_X,
\]
and the dual form of \eqref{eq:blockXp} gives the same in $X^*$. Thus
the coordinate correspondence $\Pi:e_{k_n}\mapsto e_{l_n}$ and its
inverse are bounded on both endpoint lattices. Using
Lemma~\ref{lem:analytic-retract} (and Remark~\ref{rem:real-retract} for
real scalars) twice, we form
\[
 \mathcal U=\widehat R_v U\widehat B_u:
 Z_{\mathbb M_1'}\longrightarrow Z_{\mathbb M_2'}.
\]
By the identities \eqref{eq:retract-arrows}, $\mathcal U$ is triangular
with induced Hilbert maps $A'=V_v^*AV_u$ and $B'=V_v^*BV_u$; in
particular,
\[
\langle(A'-B')e_{k_n},e_{l_n}\rangle=\langle Su_n,v_n\rangle.
\]

We now average over signs to keep only the diagonal. We use the
sign-averaging construction of Cabello S\'anchez and
Garc\'ia~\cite[Section~3]{CabGarTwistedIdeals}. Let
$\Delta=\{-1,1\}^{\mathbb N}$ be the Cantor group, with coordinatewise
multiplication, and let
$\mu=\bigotimes_{n\ge1}\tfrac12(\delta_{-1}+\delta_1)$ be its
normalized Haar measure. For $\varepsilon=(\varepsilon_n)\in\Delta$, let
$D_\varepsilon^{\mathbb M_1'}$ and $D_\varepsilon^{\mathbb M_2'}$ denote
the synchronized sign changes
\[
 D_\varepsilon^{\mathbb M_1'}\Big(\sum_n a_n e_{k_n}\Big)
   =\sum_n\varepsilon_n a_n e_{k_n},\qquad
 D_\varepsilon^{\mathbb M_2'}\Big(\sum_n b_n e_{l_n}\Big)
   =\sum_n\varepsilon_n b_n e_{l_n},
\]
and $\widehat D_\varepsilon^{\mathbb M}(y,x)
=\bigl(D_\varepsilon^{\mathbb M}y,D_\varepsilon^{\mathbb M}x\bigr)$ for
$\mathbb M\in\{\mathbb M_1',\mathbb M_2'\}$. Sign changes are isometries
of both endpoint lattices, so by Lemma~\ref{lem:lift} their derived
operators have norm at most one. Define the average, with the integral
taken in the Bochner sense for each vector, by
\[
 \mathcal V(z)=\int_{\Delta}
 \bigl(\widehat D_\varepsilon^{\mathbb M_2'}\,\mathcal U\,
 \widehat D_\varepsilon^{\mathbb M_1'}\bigr)(z)\,d\mu(\varepsilon),
 \qquad z\in Z_{\mathbb M_1'}.
\]
The integrand is norm-continuous in $\varepsilon$. Indeed, if
$\varepsilon,\varepsilon'$ agree in their first $N$ coordinates, then
$\|\widehat D^{\mathbb M}_\varepsilon w-\widehat D^{\mathbb M}_{\varepsilon'}w\|
\le2\|w-\widehat P_Nw\|$, where $\widehat P_N$ is the projection onto
the first $N$ blocks of the FDD, and this tends to zero as
$N\to\infty$. Thus $\varepsilon\mapsto\widehat D^{\mathbb M}_\varepsilon$
is strongly continuous and uniformly bounded, and so is the integrand,
a composition of such families with $\mathcal U$. It is therefore
Bochner measurable and bounded by $\|\mathcal U\|\|z\|$, so $\mathcal V$
is a bounded linear map. Since the canonical inclusions and quotient
maps are bounded and linear, they commute with the integral; hence
$\mathcal V$ is triangular, and its induced Hilbert maps are the
averages of $A'$ and $B'$. These averages are diagonal: if
$a_{mn}=\langle A'e_{k_n},e_{l_m}\rangle$, the average of this
coefficient is
\[
 a_{mn}\int_{\Delta}\varepsilon_m\varepsilon_n\,
 d\mu(\varepsilon)=\delta_{mn}a_{nn}.
\]
Writing $a_n=a_{nn}$, and $c_n$ for the corresponding diagonal
coefficients of $B'$, the induced maps of $\mathcal V$ are
\[
 A_0e_{k_n}=a_ne_{l_n},\qquad
 B_0e_{k_n}=c_ne_{l_n},\qquad
 a_n-c_n=\langle Su_n,v_n\rangle.
\]

Next we remove the kernel part. Since $(a_n)$ is bounded and the bases
are $1$-unconditional, the diagonal multiplier
$D_a:e_{k_n}\mapsto a_ne_{k_n}$ is bounded on both endpoint lattices,
and so is $A_0=\Pi D_a$. Lemma~\ref{lem:lift} gives a bounded operator
$\widehat A_0:Z_{\mathbb M_1'}\to Z_{\mathbb M_2'}$ inducing $A_0$ on
both Hilbert levels. The difference $\mathcal V-\widehat A_0$ vanishes on
$i_{\mathbb M_1'}\elltwo(\mathbb M_1')$, so it factors as
$Fq_{\mathbb M_1'}$ for a bounded
$F:\elltwo(\mathbb M_1')\to Z_{\mathbb M_2'}$. Applying
$q_{\mathbb M_2'}$ and using the surjectivity of $q_{\mathbb M_1'}$,
\[
 B_0-A_0=q_{\mathbb M_2'}F.
\]

Finally, this leads to a contradiction. The canonical quotient
$q_{\mathbb M_2'}$ is strictly singular, so the right-hand side is
strictly singular between Hilbert spaces, and therefore compact. Being
diagonal between orthonormal bases, it satisfies $a_n-c_n\to0$. But
$\langle Su_n,v_n\rangle=\lambda_n+o(1)$ by \eqref{eq:Smatches}, and
$\inf_n\lambda_n\ge\delta/2$.
\end{proof}

\subsection{Fredholm rigidity and the hyperplane obstruction}\label{subsec:fredholm-parity}

For $T\in\mathcal L(Z_X)$ put $D_T=I+T^+T$.
The symplectic adjoint identity \eqref{eq:symplectic-adjoint}
gives
\begin{equation}\label{eq:transported-form}
 \sigma(z,D_Tw)=\sigma(z,w)+\sigma(Tz,Tw),
 \qquad z,w\in Z_X.
\end{equation}
Thus $D_T$ represents the sum of the original symplectic form
and its pullback by $T$. We shall prove that $D_T$ is Fredholm
for every bounded $T$; no positivity is implied by
$T^+T$.

The remaining obstacle is to exclude an infinite-dimensional
degeneracy of $D_T$. We do so using the triangular regularization of
Proposition~\ref{prop:regularize} and the compact discrepancy of
Theorem~\ref{thm:compact}. The construction realizes the sum in
\eqref{eq:transported-form} by two symplectically orthogonal copies
of $Z_X$. Two preparatory lemmas supply these copies and an
almost-kernel block sequence when $D_T$ fails to be upper semi-Fredholm.

\begin{lemma}\label{lem:symplectic-orthogonal-copies}
Let $R_0,R_1:Z_X\to Z_X$ be the maps $R_j(y,x)=(r_jy,r_jx)$ of
Lemma~\ref{lem:evenodd-transport}, which are isomorphisms onto the even and
odd coordinate subspaces $Z_{\mathbb M^0}$ and $Z_{\mathbb M^1}$. Then
\begin{equation}\label{eq:orthog}
 R_j^+R_k=\delta_{jk}I,
 \qquad j,k\in\{0,1\}.
\end{equation}
In other words, $R_0$ and $R_1$ preserve $\sigma$ and have symplectically
orthogonal ranges.
\end{lemma}
\begin{proof}
By ($\beta$) and the standing assumptions,
Lemma~\ref{lem:evenodd-transport} applies to $Z_X$. The maps $r_0,r_1$ are
isometries of $\elltwo$ with orthogonal ranges, so
$r_j^*r_k=\delta_{jk}I$. Hence, for finitely supported $z=(y,x)$ and
$w=(v,u)$,
\[
 \sigma(R_jz,R_kw)
 =\langle r_jy,r_ku\rangle-\langle r_jx,r_kv\rangle
 =\langle y,r_j^*r_ku\rangle-\langle x,r_j^*r_kv\rangle
 =\delta_{jk}\,\sigma(z,w),
\]
and by continuity this holds for all $z,w\in Z_X$. Thus
$\sigma(z,R_j^+R_kw)=\delta_{jk}\sigma(z,w)$ for every $z$, and the
strong nondegeneracy of $\sigma$ gives $R_j^+R_kw=\delta_{jk}w$.
\end{proof}

\begin{lemma}\label{lem:smallblocks}
Let $D:Z_X\to Z_X$ be bounded. If $D$ is not upper semi-Fredholm, then
there exists a normalized successive finitely supported block
sequence $(u_n)\subset \elltwo$ such that
\[
 \|Di(u_n)\|\longrightarrow0.
\]
\end{lemma}
\begin{proof}
Since $D$ is not upper semi-Fredholm, every finite-codimensional subspace
of $Z_X$ contains unit vectors $z$ with $\|Dz\|$ arbitrarily small. By
Mazur's construction, as in the proof of Lemma~\ref{lem:saturated}, we
obtain a normalized basic sequence $(z_n)$ with basis constant at most
$2$ and $\sum_n\|Dz_n\|<\infty$. Its coordinate functionals on
$G=[z_n]$ satisfy $\|z_n^*\|\le4$, so
$D|_G=\sum_nz_n^*(\cdot)\,Dz_n$ converges in norm, and $D|_G$ is
compact.

We now push this almost-kernel towards the kernel of the extension. By
($\gamma$) and Proposition~\ref{prop:singular}, the quotient map $q$ is
strictly singular, so it is not bounded below on any tail
$[z_k]_{k>N}$. Choose $N_n\to\infty$ and unit vectors
$w_n\in[z_k]_{k>N_n}$ with $\|qw_n\|\to0$. Since $Z_X$ is reflexive, the
basic sequence $(z_n)$ is shrinking, so $(w_n)$ is weakly null, since
$w_n\in[z_k]_{k>N_n}$ with $N_n\to\infty$, and the compactness of
$D|_G$ gives $Dw_n\to0$. By the open mapping theorem,
$\operatorname{dist}(w_n,i(\elltwo))\le c\|qw_n\|$ for some constant
$c$, so there are $h_n\in\elltwo$ with $\|w_n-i(h_n)\|\to0$; since $i$
is an isomorphism onto its range, the sequence $(h_n)$ is weakly null
and seminormalized.

Finally we pass to blocks. By a gliding hump argument, after passing to
a subsequence there are successive finitely supported blocks $y_n$ with
$\|h_n-y_n\|_2\to0$ and $\inf_n\|y_n\|_2>0$. Put
$u_n=y_n/\|y_n\|_2$. Since
\[
 \|Di(y_n)\|\le\|Dw_n\|+\|D\|\,\bigl(\|w_n-i(h_n)\|+\|i\|\,\|h_n-y_n\|_2\bigr)
 \longrightarrow0,
\]
we get $\|Di(u_n)\|\to0$.
\end{proof}

Lemma~\ref{lem:symplectic-orthogonal-copies} provides symplectically orthogonal embeddings,
while Lemma~\ref{lem:smallblocks} supplies an almost-kernel block
sequence. In combination with triangular regularization and compact
discrepancy, they yield the following Fredholm statement, the main
step toward hyperplane rigidity.

\begin{theoremC}
If $X$ satisfies \textup{($\alpha$)}--\textup{($\gamma$)}, then $I+T^+T$
is Fredholm for every bounded operator $T$ on $Z_{\mathbb R}(X)$.
\end{theoremC}
\begin{proof}
Let $W=R_0+R_1T$. By Lemma~\ref{lem:symplectic-orthogonal-copies},
$R_0^+W=I$ and
\[
 W^+W=I+T^+T=:D.
\]
In particular, $\|z\|=\|R_0^+Wz\|\le\|R_0^+\|\,\|Wz\|$, so $W$ is
bounded below. We first reduce to the case where $D$ is not upper
semi-Fredholm. Since $D=D^+=D_\sigma^{-1}D^*D_\sigma$, the operators $D$
and $D^*$ have kernels of the same dimension. Hence, if $D$ were upper
semi-Fredholm, its range would be closed with
$\operatorname{codim}\operatorname{ran}D=\dim\ker D^*=\dim\ker D<\infty$,
and $D$ would be Fredholm. Suppose that $D$ is not Fredholm. Then
Lemma~\ref{lem:smallblocks} gives normalized real blocks $(u_n)$ with
$\|Di(u_n)\|\to0$.

Next we embed a block derived space by means of $W$. Use
Lemma~\ref{lem:analytic-retract} and Remark~\ref{rem:real-retract} for
$(u_n)$, with the representative index set $\mathbb M=\{k_n\}$. By
Lemma~\ref{lem:analytic-retract}, $\|\widehat B_u\|\le K$ and
$\|\widehat R_u\|\le K$, and since $\widehat R_u\widehat B_u=I$, the map
$\widehat B_u:Z_{\mathbb M}\to Z_X$ is bounded below by $K^{-1}$. Hence
$U=W\widehat B_u:Z_{\mathbb M}\to Z_X$ is bounded below by
\[
 m=(K\|R_0^+\|)^{-1}>0,\qquad\text{and}\qquad \|U\|\le K\|W\|.
\]
Choose $\eta>0$ so small that
\begin{equation}\label{eq:chooseeta}
 c_\sigma c_a^2\,\eta(2K\|W\|+\eta)<m^2/(64c_a^2),
\end{equation}
where $c_\sigma$ bounds $\sigma$ on $Z_X\times Z_X$ and $c_a$ is the
constant of \eqref{eq:kernel-jets}. By Proposition~\ref{prop:regularize},
after passage to an infinite $\mathbb M'\subseteq\mathbb M$ there is a
triangular $U_0:Z_{\mathbb M'}\to Z_X$ with
$\|U_0-U|_{Z_{\mathbb M'}}\|<\eta$, bounded below by $m/2$, inducing
$A,B:\elltwo(\mathbb M')\to\elltwo$. Theorem~\ref{thm:compact} gives
$A-B\in\calK$.

We now compute $\sigma$ on the coordinate pairs in two ways. For
$k_n\in\mathbb M'$ consider $v_{2k_n-1}=(e_{k_n},0)$ and
$v_{2k_n}=(0,e_{k_n})$. By \eqref{eq:kernel-jets},
$\|v_{2k_n-1}\|\le c_a$; lifting $v_{2k_n}$ by the constant function
$e_{k_n}$ gives $\|v_{2k_n}\|\le1$; and
$\sigma(v_{2k_n-1},v_{2k_n})=1$. On the one hand, for the triangular map
$U_0$,
\[
 \sigma(U_0v_{2k_n-1},U_0v_{2k_n})
 =\langle Ae_{k_n},Be_{k_n}\rangle
 =\|Ae_{k_n}\|_2^2+\langle Ae_{k_n},(B-A)e_{k_n}\rangle.
\]
By \eqref{eq:kernel-jets}, $\|v_{2k_n-1}\|\ge1/2$ and
$\|U_0v_{2k_n-1}\|=\|(Ae_{k_n},0)\|\le c_a\|Ae_{k_n}\|_2$; hence the
lower bound $m/2$ for $U_0$ gives $\|Ae_{k_n}\|_2\ge m/(4c_a)$.
Compactness of $B-A$ gives $\|(B-A)e_{k_n}\|_2\to0$. Thus, for all
large $n$ with $k_n\in\mathbb M'$,
\begin{equation}\label{eq:positive}
 \sigma(U_0v_{2k_n-1},U_0v_{2k_n})\ge m^2/(32c_a^2).
\end{equation}
On the other hand, from the construction of $\widehat B_u$,
\[
 \widehat B_uv_{2k_n-1}=i(u_n),\qquad
 \widehat B_uv_{2k_n}=(\Omega(u_n),u_n)=:s_n,
\]
so that $\|s_n\|\le K$. Since $W^+W=D$ and $D^+=D$,
\[
 \sigma(Uv_{2k_n-1},Uv_{2k_n})
 =\sigma(Wi(u_n),Ws_n)
 =\sigma(Di(u_n),s_n)\longrightarrow0,
\]
because $|\sigma(Di(u_n),s_n)|\le c_\sigma K\,\|Di(u_n)\|$.

Finally, the two computations are incompatible. Since
$\|U_0-U|_{Z_{\mathbb M'}}\|<\eta$, $\|U\|\le K\|W\|$ and
$\|U_0\|\le K\|W\|+\eta$,
\[
 |\sigma(U_0v_{2k_n-1},U_0v_{2k_n})-\sigma(Uv_{2k_n-1},Uv_{2k_n})|
 \le c_\sigma c_a^2\,\eta(2K\|W\|+\eta),
\]
which is smaller than $m^2/(64c_a^2)$ by \eqref{eq:chooseeta}. This
contradicts \eqref{eq:positive} and the preceding limit. Therefore $D$
is Fredholm.
\end{proof}

The parity argument below is a direct application of the Fredholm
rigidity theorem. It uses the mod-$2$ invariance of the kernel
dimension along paths of skew-adjoint Fredholm operators, which goes
back to Atiyah and Singer \cite{AS}; for alternating forms on Banach
spaces see \cite[Lemma~4.1 and Corollary~4.3]{DFR}. We include a proof
in the form needed here.

For a bounded alternating form $\Phi$ on a real Banach space $E$,
write $\operatorname{rad}\Phi=\ker D_\Phi$. If $D_\Phi$ is Fredholm,
we write
\[
 \nu(\Phi)=\dim\operatorname{rad}\Phi\pmod2.
\]

\begin{lemma}
\label{lem:fredholm-form-parity}
Let $E$ be a real Banach space and let $(\Phi_t)_{0\le t\le1}$ be a
norm-continuous path of bounded alternating forms on $E$. If every
$D_{\Phi_t}:E\to E^*$ is Fredholm of index zero, then
$\nu(\Phi_t)$ is independent of $t$.
\end{lemma}
\begin{proof}
It suffices to prove local constancy. Fix $t_0$, write
$D=D_{\Phi_{t_0}}$ and $N=\ker D$, with $n=\dim N<\infty$, and choose a
closed complement $E=N\oplus H$. Alternation gives
$\operatorname{ran}D\subseteq N^\perp$, and both subspaces have
codimension $n$ in $E^*$, since $D$ is Fredholm of index zero; hence
$\operatorname{ran}D=N^\perp$. Thus $D|_H:H\to N^\perp$ is an
isomorphism, and since restriction identifies $N^\perp$ with $H^*$, the
map $H\to H^*$, $h\mapsto\Phi_{t_0}(h,\cdot)|_H$, is an isomorphism. By
norm continuity, the same holds for $\Phi_t$ for $t$ near $t_0$.

For such $t$ we reduce to finite dimension. Put
\[
 N_t=\{a\in E:\Phi_t(a,h)=0\text{ for every }h\in H\},
\]
so that $N_{t_0}=N$. Every $e\in E$ decomposes as $e=h_e+(e-h_e)$,
where $h_e\in H$ is the unique vector with
$\Phi_t(h_e,\cdot)|_H=\Phi_t(e,\cdot)|_H$; and $H\cap N_t=\{0\}$. Hence
$E=H\oplus N_t$ and $\dim N_t=n$. The summands are $\Phi_t$-orthogonal,
so if $e=h+a$ lies in $\operatorname{rad}\Phi_t$, then
$\Phi_t(h,\cdot)|_H=0$, hence $h=0$; it follows that
$\operatorname{rad}\Phi_t=\operatorname{rad}(\Phi_t|_{N_t\times N_t})$.
As a real alternating form on an $n$-dimensional space has even rank,
\[
 \dim\operatorname{rad}\Phi_t\equiv n
 =\dim\operatorname{rad}\Phi_{t_0}\pmod2.
\]
Thus $\nu$ is locally constant, and hence constant on $[0,1]$.
\end{proof}

\begin{theorem}\label{thm:no-complex-hyperplane}
If $X$ satisfies \textup{($\alpha$)}--\textup{($\gamma$)}, then no closed
hyperplane of $Z_{\mathbb R}(X)$ admits a bounded complex structure.
\end{theorem}
\begin{proof}
Let $Y=\ker\varphi$ for some $0\ne\varphi\in Z_X^*$, and suppose that
$J\in\mathcal L(Y)$ satisfies $J^2=-I_Y$. We join $\sigma|_Y$ to a
$J$-invariant form by a path of alternating forms. Choose a bounded
projection $\pi_Y:Z_X\to Y$, let $\iota:Y\hookrightarrow Z_X$ be the
inclusion, and set $S=\iota J\pi_Y\in\mathcal L(Z_X)$. For $0\le t\le1$
define the alternating form on $Y$
\[
 \Phi_t(u,v)=\sigma(u,v)+t\,\sigma(Ju,Jv).
\]

These forms have Fredholm operators of index zero. Put
$P_t=I+tS^+S$. For $u,v\in Y$ we have $Su=Ju$, so by
\eqref{eq:symplectic-adjoint}
\[
 (\iota^*P_t^*D_\sigma\iota u)(v)=\sigma(u,P_tv)
 =\sigma(u,v)+t\,\sigma(Su,Sv)=\Phi_t(u,v),
\]
that is, $D_{\Phi_t}=\iota^*P_t^*D_\sigma\iota$. Theorem~C, applied to
$\sqrt t\,S$, shows that $P_t$ is Fredholm; its index is zero, because
$P_0=I$ and the index is locally constant along norm-continuous paths of
Fredholm operators. By Lemma~\ref{lem:symplectic}, $D_\sigma$ is an
isomorphism. The inclusion $\iota$ is injective with range of
codimension one, so it has index $-1$, while $\iota^*$ is onto with
kernel $Y^\perp=\mathbb R\varphi$, so it has index $1$. Thus every
$D_{\Phi_t}$ is Fredholm of index zero, and
Lemma~\ref{lem:fredholm-form-parity} shows that $\nu(\Phi_t)$ is
independent of $t$.

We now compute the parity at the two endpoints. At $t=0$, let
$g=D_\sigma^{-1}\varphi\ne0$. Alternation gives
$\varphi(g)=\sigma(g,g)=0$, so $g\in Y$. For $u\in Y$,
\[
 \begin{aligned}
 u\in\operatorname{rad}\Phi_0
 &\iff (D_\sigma u)|_Y=0\\
 &\iff D_\sigma u\in\mathbb R\varphi\\
 &\iff u\in\mathbb Rg.
 \end{aligned}
\]
Consequently $\operatorname{rad}\Phi_0=\mathbb Rg$ and
$\nu(\Phi_0)=1$. At $t=1$, the identity $J^2=-I_Y$ yields
\[
 \Phi_1(Ju,Jv)=\sigma(Ju,Jv)+\sigma(J^2u,J^2v)
 =\Phi_1(u,v).
\]
Hence, if $u\in\operatorname{rad}\Phi_1$, then
$\Phi_1(Ju,w)=\Phi_1(J^2u,Jw)=-\Phi_1(u,Jw)=0$ for every $w\in Y$, so
$\operatorname{rad}\Phi_1$ is invariant under $J$. Being
finite-dimensional and carrying the complex structure $J$, it has even
real dimension, so $\nu(\Phi_1)=0$. This contradicts the constancy of
$\nu$.
\end{proof}

\begin{theoremB}
If $X$ satisfies \textup{($\alpha$)}--\textup{($\gamma$)}, then $Z_{\mathbb R}(X)$ is
even.
\end{theoremB}
\begin{proof}
Since the FDD of $Z_X$ is unconditional,
$Z_X=Z_{\mathbb M^0}\oplus Z_{\mathbb M^1}$, the sum of its even and odd
coordinate subspaces. By Lemma~\ref{lem:evenodd-transport}, which applies
to $Z_X$ by ($\beta$), both summands are isomorphic to $Z_X$. Hence
$Z_X\simeq Z_X\oplus Z_X$, and transporting $J_0(u,v)=(-v,u)$ gives a
bounded complex structure on $Z_X$. By
Theorem~\ref{thm:no-complex-hyperplane}, no closed hyperplane of $Z_X$
admits one, so $Z_X$ is even. In particular,
$Z_X\not\simeq Z_X\oplus\mathbb R$: otherwise the image of
$Z_X\oplus\{0\}$ under such an isomorphism would be a closed hyperplane
of $Z_X$ isomorphic to $Z_X$, and it would inherit a bounded complex
structure.
\end{proof}

\subsection{Examples}\label{subsec:examples}

\begin{corollary}\label{cor:even-examples}
The following real Banach spaces are even:
\begin{enumerate}[label=\textup{(\roman*)}]
\item the real forms $Z_{\mathbb R}(T^p)$ of $Z(T^p)$, $1\le p<\infty$;
\item the real Kalton--Peck space $Z_2$.
\end{enumerate}
In particular, none of these spaces is isomorphic to its hyperplanes.
\end{corollary}
\begin{proof}
By Theorem~B it suffices to verify ($\alpha$)--($\gamma$).

(i) Condition ($\alpha$) is Lemma~\ref{lem:block}. The basis of $T$ is
equivalent to its even and odd subsequences (see the proof of
Lemma~\ref{lem:evenodd-transport}), and the equivalence passes to $T^p$
by $p$-convexification; this gives ($\beta$). Condition ($\gamma$) is
Lemma~\ref{lem:no-hilbert-subseq}.

(ii) Let $X=\ell_p$ with $1<p<\infty$, $p\ne2$. For $\|x\|_2=1$, the
normalized Lozanovski\u{\i} factorization of $|x|^2$ in the couple
$(\ell_p,\ell_{p'})$ is $a=|x|^{2/p}$, $b=|x|^{2/p'}$, so that
$\Omega(x)=2(1-2/p)\,x\log|x|$, a nonzero multiple of the Kalton--Peck
map. Hence $Z_{\mathbb R}(\ell_p)$ is isomorphic to $Z_2$ \cite{KP}.
Conditions ($\alpha$) and ($\beta$) hold with constant one, and ($\gamma$) holds because
every subsequence of the unit vector basis of $\ell_p$ is isometrically
equivalent to the unit vector basis of $\ell_p$, which is not equivalent
to that of $\ell_2$ since $p\ne2$. In this case
Proposition~\ref{prop:singular} recovers the theorem of Kalton and Peck
that the quotient map of $Z_2$ is strictly singular \cite{KP}, and the
corollary recovers the theorem of Das, Ferenczi and Rosendal that $Z_2$
is even \cite{DFR}.
\end{proof}

The spaces of Corollary~\ref{cor:even-examples} are not all the same:
$Z$ is not isomorphic to the real Kalton--Peck space $Z_2$, nor to
$Z_{\mathbb R}(T^p)$ for $p\ne2$. In fact, neither $Z_2$ nor $Z(T^p)$,
$p\ne2$, embeds isomorphically into $Z(T^2)$
\cite[Corollary~1 and Proposition~4]{JSRM}, and these statements pass
to real forms by complexification.

\begin{corollary}\label{cor:uniform-hyperplanes}
The real Banach space $Z$ is uniformly homeomorphic, but not
linearly isomorphic, to every one of its hyperplanes.
\end{corollary}
\begin{proof}
By Corollary~\ref{cor:shift}, $Z\simeq Z\oplus\mathbb R^2$, and
$Z\oplus\mathbb R\oplus\{0\}$ is a hyperplane of $Z\oplus\mathbb R^2$.
Since any two closed hyperplanes of a Banach space are linearly
isomorphic, every closed hyperplane of $Z$ is isomorphic to
$Z\oplus\mathbb R$. The converse part of
Theorem~\ref{thm:uniform-classification} gives the asserted uniform
homeomorphism, and Corollary~\ref{cor:even-examples} excludes a linear
isomorphism.
\end{proof}

\section{Exactly three real linear structures}
\label{sec:three-structures}

We return to the question posed by Johnson, Lindenstrauss and
Schechtman in \emph{Banach spaces determined by their uniform
structures}~\cite[Section~8, Problem~(5)]{JLS}.  After describing
their examples with $2^k$ linear isomorphism types, they write:
\begin{quote}
\itshape
``in particular if $\alpha=3$ or $\alpha=\aleph_0$, we do not know
how to construct a space which determines exactly $\alpha$
isomorphism classes.''
\end{quote}
The two branches of our argument---uniform stabilization by $\ell_2$
and linear hyperplane rigidity---now combine to settle the case of three
structures for real Banach spaces.

\begin{theoremA}
Let $\Z$ be the real form of the derived space $Z(T^2)$ associated with the
complex interpolation of $T^2$ and its dual at $\theta=1/2$. A real Banach
space is uniformly homeomorphic to $\Z$ if and only if it is linearly
isomorphic to one of
\[
  \Z,\qquad \Z\oplus\mathbb{R},\qquad \Z\oplus\ell_2,
\]
and these three spaces are pairwise non-isomorphic.
\end{theoremA}
\begin{proof}
Theorem~\ref{thm:uniform-classification} gives precisely these three
possibilities, all uniformly homeomorphic to $Z$.
Corollary~\ref{cor:even-examples}\textup{(i)}, with $p=2$, shows that
$Z\not\simeq Z\oplus\mathbb R$. By Corollary~\ref{cor:nohilbert-real}, $Z$
contains no complemented copy of $\elltwo$, and hence neither does
$Z\oplus\mathbb R$; since $Z\oplus\elltwo$ does, it is isomorphic to
neither of them.
\end{proof}

\subsection*{Open problems}
The case of $\aleph_0$ isomorphism classes in \cite[Section~8, Problem~(5)]{JLS}
remains open, as does the general question of which finite cardinals
occur. Besides $3$, the known values are the powers of $2$ \cite{JLS}.
Combining $Z$ with the examples of \cite{JLS} does not immediately
produce new values: since $T^p\simeq T^p\oplus\mathbb R$ for every $p$,
a direct sum of $Z$ with convexified Tsirelson spaces absorbs one real
dimension, and the parity obstruction of Theorem~B disappears. As $1$,
$2$, $3$ and $4$ all occur, the smallest open case is $5$.

Theorem~B applies to every lattice satisfying ($\alpha$)--($\gamma$). These
conditions bear on $X$ alone; by Proposition~\ref{prop:singular}, no
separate singularity hypothesis on $Z_{\mathbb R}(X)$ is needed. It
would be interesting to find further natural examples. For a lattice
with a symmetric basis, condition ($\alpha$) says that every normalized
block basis is equivalent to the basis itself; by Zippin's theorem
\cite[Theorem~2.a.9]{LinTz}, this forces the basis to be equivalent to
the unit vector basis of some $\ell_p$. Further examples must therefore
be sought among non-symmetric lattices of Tsirelson type. The
method does not apply to the
Kalton--Peck spaces $Z_p$, $p\ne2$, which are twisted sums of $\ell_p$
rather than of $\ell_2$: since $Z_p^*\simeq Z_{p'}$, they admit no strong
symplectic form. Whether these spaces, and the complex Kalton--Peck
space, share the rigidity of $Z_2$ is asked in
\cite[Questions~7.5 and~7.6]{DFR}.

\appendix
\section{Uniform estimates for Tsirelson blocks}
\label{app:blocks}

In this appendix we prove Proposition~\ref{prop:block-data}.
Subsection~\ref{subsec:tail} establishes uniform concavity for far
tails of $T^2$, which gives part~(a). Subsection~\ref{subsec:uniform-derived-norm-comparison}
turns it into uniform convexity of the analytic classes, part~(b), and
into a uniform comparison of derived norms, part~(c).

\subsection{Uniform tail concavity}\label{subsec:tail}

The modified norm $\|\cdot\|_{T_M}$ is given by the same formula as
$\|\cdot\|_T$, except that the $E_j$ are required to be
\emph{pairwise disjoint} and $\{\min E_1,\ldots,\min E_m\}\in\mathcal S_1$;
equivalently, $m\le\min_j\min E_j$. We call such families
\emph{allowable}. It is a $1$-unconditional
sequence-lattice norm, and we write
$\|x\|_{T_M^p}=\bigl\||x|^p\bigr\|_{T_M}^{1/p}$.

By the classical comparison of Casazza--Odell \cite{CO}, sharpened
quantitatively by Bellenot~\cite{Bellenot} (see also \cite{CS}), there exists an
\emph{absolute} constant $K_M\ge1$ such that
\begin{equation}\label{eq:TM}
 K_M^{-1}\|x\|_T\le\|x\|_{T_M}\le K_M\|x\|_T
 \qquad (x\in c_{00}).
\end{equation}
Since \eqref{eq:TM} holds for all finitely supported vectors, it
remains valid on every coordinate subspace, with the same $K_M$, and on their
$p$-convexifications with $K_M^{1/p}$ in place of $K_M$. We work with
the ordinary Figiel--Johnson norm rather than the accelerated norm of
\cite[equation~(5.1)]{JLS}.

The next lemma gives a lower estimate on far tails of $T_M$. Together
with Maurey's theorem and the coordinatewise comparison \eqref{eq:TM},
it leads to uniform concavity for tails of $T^2$
(Proposition~\ref{prop:tail}).

\begin{lemma}\label{lem:lower}
For each $s>1$ there exists $N(s)$ such that every finite family
$(x_j)$ of disjointly supported vectors in $T_M$, with all supports in
$[N(s),\infty)$, satisfies
\[
 \left(\sum_j\|x_j\|_{T_M}^{s}\right)^{1/s}
 \le4\left\|\sum_jx_j\right\|_{T_M}.
\]
The constant $4$ is independent of $s$.
\end{lemma}
\begin{proof}
Let $N=N(s)\ge2$ be so large that
\[
 (N-1)^{1-s}+\frac{N^{1-s}}{1-2^{1-s}}\le1.
\]
Set $m_1=1$, $m_2=N$, and $m_{k+1}=2m_k$ for $k\ge2$.
The consecutive differences $d_k=m_{k+1}-m_k$ then satisfy
$\sum_{k\ge1}d_k^{1-s}\le1$.
Reindex the given vectors in decreasing order of their norms, and put
$a_j=\|x_j\|_{T_M}$, extending the finite sequence by zeros.

For $k=1$, the first $d_1=N-1$ vectors form an allowable family,
since all their supports start at or after $N$.
For $k\ge2$, among the first $m_{k+1}-1$ nonzero vectors,
at most $m_k-1$ can meet $[1,m_k-1]$, by disjointness.
Hence one can choose $d_k=m_k$ vectors supported in
$[m_k,\infty)$, whose total norm is at least
$\sum_{j=m_k}^{m_{k+1}-1}a_j$ (the zero vectors added at the end may
simply be discarded). Their supports constitute an
allowable family for $T_M$. Consequently, for every $k$,
\[
 \Bigl\|\sum_jx_j\Bigr\|_{T_M}
 \ge\frac12\sum_{j=m_k}^{m_{k+1}-1}a_j.
\]
The numerical lemma \cite[Lemma~5.4]{JLS}, with its parameter
$\varepsilon=1$, yields
\[
 \sup_k\sum_{j=m_k}^{m_{k+1}-1}a_j
 \ge 2^{-1/s}\left(\sum_ja_j^s\right)^{1/s}.
\]
Combining the last two inequalities proves the assertion, since
$2^{1+1/s}\le4$.
\end{proof}

We now pass from the lower estimate of Lemma~\ref{lem:lower} to
concavity. We follow Maurey's probabilistic proof of
\cite[Theorem~1.f.7]{LinTzII}, keeping track of the constants: for
the exponents related by $r=(2-s)^{-1}$, they do not depend on $s$. The
argument rests on two elementary estimates for random variables with a
Pareto distribution, which we isolate first.

Throughout, $1<u<v<\infty$, and $(f_i)$ are independent random
variables on a probability space $(\mathcal P,\mathbb P)$ with
$\mathbb P(|f_i|>\lambda)=\lambda^{-u}$ for $\lambda\ge1$, as in
\cite[p.~85]{LinTzII}.

\begin{lemma}[Two estimates for Pareto variables]\label{lem:pareto}
For finitely many scalars $a_i$ with $\sum_i|a_i|^u=1$,
\begin{enumerate}[label=\textup{(\alph*)}]
\item $\displaystyle\mathbb E\max_i|a_if_i|\ge1-e^{-1}$;
\item $\displaystyle\mathbb E\Big(\sum_i|a_if_i|^v\Big)^{1/v}\le
 \frac{u}{u-1}\,\Big(\frac{2v-u}{v-u}\Big)^{1/u}$.
\end{enumerate}
\end{lemma}
\begin{proof}
(a) We bound the distribution function of the maximum from below for
$\lambda\le1$ and integrate. For $0<\lambda\le1$, independence and
$1-x\le e^{-x}$ give
\[
 \mathbb P\Big(\max_i|a_if_i|\le\lambda\Big)
 =\prod_i\mathbb P(|a_if_i|\le\lambda)
 \le\exp\Big(-\lambda^{-u}\sum_i|a_i|^u\Big)\le e^{-1},
\]
since $\mathbb P(|a_if_i|>\lambda)=\min\{1,|a_i|^u\lambda^{-u}\}$. Hence
$\mathbb E\max_i|a_if_i|\ge\int_0^1\mathbb P(\max_i|a_if_i|>\lambda)\,d\lambda
\ge1-e^{-1}$.

(b) We bound the distribution function of
$S=\sum_ig_i$, $g_i=|a_if_i|^v$, from above and integrate. For $t>0$ we
have $\mathbb P(g_i>t)\le|a_i|^ut^{-u/v}$. Split each $g_i$ at level $t$:
\[
 \mathbb P(S>t)\le\sum_i\mathbb P(g_i>t)
 +\mathbb P\Big(\sum_ig_i1_{\{g_i\le t\}}>t\Big).
\]
The first sum is at most $t^{-u/v}$. For the second term, Markov's
inequality and
$\mathbb E\,g_i1_{\{g_i\le t\}}\le\int_0^t\mathbb P(g_i>\tau)\,d\tau
\le|a_i|^u\,v\,t^{1-u/v}/(v-u)$ give the bound
$v\,t^{-u/v}/(v-u)$. Thus $\mathbb P(S>t)\le c_{u,v}\,t^{-u/v}$ with
$c_{u,v}=(2v-u)/(v-u)$, that is,
$\mathbb P(S^{1/v}>\lambda)\le\min\{1,c_{u,v}\lambda^{-u}\}$. Integrating,
\[
 \mathbb E\,S^{1/v}\le\int_0^\infty\min\{1,c_{u,v}\lambda^{-u}\}\,d\lambda
 =\frac{u}{u-1}\,c_{u,v}^{1/u}.\qedhere
\]
\end{proof}

\begin{lemma}[Uniform Maurey estimate]\label{lem:maurey}
Let $A$ be a Banach sequence lattice with order continuous norm which
satisfies a lower $s$-estimate with constant $M$ for some $1<s\le4/3$.
Then $A$ is $r$-concave for $r=(2-s)^{-1}$, with constant at most $5M$.
\end{lemma}
\begin{proof}
The proof has three steps: we pass to the dual, prove a convexity
inequality there by averaging against Pareto variables, and dualize
back.

\emph{Step 1: duality.} Put $v=s'=s/(s-1)\ge4$ and $u=v-1\ge3$, so that
$u'=r$. By the proof of \cite[Proposition~1.f.5]{LinTzII}, $A^*$
satisfies an upper $v$-estimate with constant $M$. Since $A^*$ is a
sequence lattice, applying this estimate to the disjoint vectors
$1_{B_i}y_i$, where $B_i$ is the set of coordinates at which $|y_i|$ is
the first maximal one among $|y_1|,\dots,|y_n|$, gives (cf.\ \cite[Proposition~1.f.6]{LinTzII})
\begin{equation}\label{eq:upper-sup}
 \Big\|\bigvee_{i=1}^n|y_i|\Big\|\le M\Big(\sum_{i=1}^n\|y_i\|^v\Big)^{1/v}
 \qquad(y_1,\dots,y_n\in A^*).
\end{equation}
It suffices to show that $A^*$ is $u$-convex with constant at most
$5M$: by duality \cite[Proposition~1.d.4(iii)]{LinTzII}, $A$ is then
$u'$-concave, that is, $r$-concave, with the same constant.

\emph{Step 2: averaging.} Let $y_1,\dots,y_n\in A^*$ be finitely
supported, and let $(f_i)$ be as in Lemma~\ref{lem:pareto}. Applying
Lemma~\ref{lem:pareto}(a) coordinatewise, then Minkowski's inequality for
the integral, then \eqref{eq:upper-sup} for each $\varpi\in\mathcal P$,
and finally Lemma~\ref{lem:pareto}(b) with $a_i=\|y_i\|$, we obtain
\[
\begin{aligned}
 \Big\|\Big(\sum_i|y_i|^u\Big)^{1/u}\Big\|
 &\le\frac{e}{e-1}\Big\|\int_{\mathcal P}\bigvee_i|f_i(\varpi)y_i|\,d\mathbb P\Big\|
 \le\frac{e}{e-1}\int_{\mathcal P}\Big\|\bigvee_i|f_i(\varpi)y_i|\Big\|\,d\mathbb P\\
 &\le\frac{e}{e-1}\,M\int_{\mathcal P}\Big(\sum_i\|f_i(\varpi)y_i\|^v\Big)^{1/v}d\mathbb P\\
 &\le\frac{e}{e-1}\cdot\frac{u}{u-1}\Big(\frac{2v-u}{v-u}\Big)^{1/u}
 M\Big(\sum_i\|y_i\|^u\Big)^{1/u}.
\end{aligned}
\]

\emph{Step 3: the constant.} Since $v=u+1$, we have
$(2v-u)/(v-u)=u+2$. As $u\ge3$, $\frac{u}{u-1}\le\frac32$ and
$(u+2)^{1/u}\le5^{1/3}$, so the constant in Step~2 is at most
\[
 \frac{3e}{2(e-1)}\,5^{1/3}\,M\le5M.\qedhere
\]
\end{proof}

\begin{proposition}[Uniform tail concavity]\label{prop:tail}
There is $C_0<\infty$ such that for every $2<q<3$ some tail of the
\emph{original} $T^2$ is $q$-concave with constant at most $C_0$.
In particular, for $q_n=2+1/(n+1)$, $n\ge1$, we may choose pairwise
disjoint infinite sets $\mathbb M_n$, lying in sufficiently far tails
and with union of finite complement, so that the coordinate spaces
$T^2(\mathbb M_n)$ are $2$-convex with constant one and
$q_n$-concave with the same constant $C_0$.
\end{proposition}
\begin{proof}
Fix $2<q<3$ and put $r=q/2\in(1,3/2)$ and $s=2-1/r\in(1,4/3)$. By Lemma~\ref{lem:lower}, the tail
of $T_M$ beyond $N(s)$ satisfies a lower $s$-estimate with constant $4$,
and by Lemma~\ref{lem:maurey} it is $r$-concave with constant at most
$20$. The coordinatewise norm comparison
\eqref{eq:TM} transfers these estimates to the original $T$, with a
loss of at most $K_M^2$. Finally, $2$-convexification changes an
$r$-concavity constant $C$ into at most $C^{1/2}$ for exponent $2r$, so
one may take $C_0=(20K_M^2)^{1/2}$.
For the second assertion, choose tail indices $N_1<N_2<\cdots$ for $q_n$ and
partition $[N_1,\infty)$ into infinite sets
$\mathbb M_n\subseteq[N_n,\infty)$. For the accelerated norm of JLS this
is \cite[Proposition~5.6]{JLS}.
\end{proof}

We next renorm uniformly, following the proof of
\cite[Proposition~1.d.8]{LinTzII} and keeping track of the constants.
Let $A$ be a sequence lattice which is $2$-convex with constant one and
$q$-concave with constant at most $C_0$, $2<q<3$. Its
$2$-concavification $Y=A_{(2)}$ is a Banach lattice which is
$q/2$-concave with constant at most $C_0^2$ \cite[p.~54]{LinTzII}. By
\cite[Proposition~1.d.4(iii)]{LinTzII}, $Y^*$ is $(q/2)'$-convex with constant at
most $C_0^2$, and the renorming of \cite[p.~54]{LinTzII} makes this
convexity constant equal to one, at the cost of an equivalence constant
$C_0^2$. Dualizing back gives an equivalent lattice norm on $Y$ which is
$q/2$-concave with constant one, again with equivalence constant $C_0^2$,
and $2$-convexifying it gives an equivalent lattice norm on $A$ which is
$2$-convex and $q$-concave with constants one, with equivalence constant
$L=C_0$, independent of $q$.
Applied to $A_n=T^2(\mathbb M_n)$, this produces norms
$\|\cdot\|_{A_n^\#}$ satisfying
\begin{equation}\label{eq:prelim-renorm}
 L^{-1}\|a\|_{A_n}\le\|a\|_{A_n^\#}\le L\|a\|_{A_n}
 \qquad (n\ge1).
\end{equation}
This proves part~(a) of Proposition~\ref{prop:block-data}.

\subsection{Uniform convexity and comparison of derived norms}\label{subsec:uniform-derived-norm-comparison}

This subsection proves parts~(b) and~(c) of
Proposition~\ref{prop:block-data}. Lemma~\ref{lem:analytic-modulus} gives
uniform convexity of the analytic classes, which is part~(b), and hence
the minimum-norm selector $B$ of Subsection~\ref{subsec:block-data};
Lemma~\ref{lem:real} records its behaviour under conjugation. We then
compare uniformly the $\mathcal F_2$ and $\mathcal F_\infty$ jet norms
\eqref{eq:F2Finfty}, the jet norm with the centralizer quasinorm
\eqref{eq:jet-comparison}, and the jet norms before and after renorming
\eqref{eq:jet-transport}; together they give part~(c). All constants
are independent of the coordinate block and its renorming.

Figiel's inequality, recorded in
\cite{FigielMod}, states that a lattice which is $r$-convex and
$q$-concave with constants one, $1<r\le2\le q$, has
\begin{equation}\label{eq:figiel-modulus}
 \delta(\varepsilon)\ge\frac{r-1}{8}\varepsilon^q
 \qquad (0\le\varepsilon\le2).
\end{equation}

\begin{lemma}
\label{lem:analytic-modulus}
Let $A$ be a complex Banach sequence lattice which is $2$-convex and
$q$-concave with constants one, where $2<q\le 5/2$. Then
\[
 \delta_{\mathcal F_2(A,A^*)}(\varepsilon)
 \ge \frac{q'-1}{8}\,\varepsilon^q
 \ge\frac1{12}\,\varepsilon^q
 \qquad (0\le\varepsilon\le2).
\]
\end{lemma}
\begin{proof}
By monotonicity of lattice convexity and concavity exponents, $A$ is
$q'$-convex and $q$-concave with constants one. Lattice duality gives
that $A^*$ is $q'$-convex and $2$-concave with constants one, hence also
$q$-concave with constant one.

For a Banach lattice $E$ which is $r$-convex and $q$-concave with
constants one, $1<r\le2\le q$, the Bochner lattice $L_2(\mu;E)$ has
those same two properties with constants one; see also the lattice
inequalities in \cite[Sections~1.d--1.e]{LinTzII}. Indeed, for finite
families $(f_j)$ the pointwise $r$-convexity estimate, followed by
Minkowski's inequality ($r\le2$), gives
\[
 \left\|\Big(\sum_j|f_j|^r\Big)^{1/r}\right\|_{L_2(E)}
 \le\Big(\sum_j\|f_j\|_{L_2(E)}^r\Big)^{1/r}.
\]
Similarly, Minkowski's inequality for $q\ge2$, followed by pointwise
$q$-concavity, gives
\[
 \Big(\sum_j\|f_j\|_{L_2(E)}^q\Big)^{1/q}
 \le\left\|\Big(\sum_j|f_j|^q\Big)^{1/q}\right\|_{L_2(E)}.
\]
The same reasoning applies to the $\ell_2$-sum. Consequently the
boundary-value lattice
\[
 \mathcal H=L_2(\mu_0;A)\oplus_2 L_2(\mu_1;A^*)
\]
(with any fixed weights absorbed into the measures) is $q'$-convex
and $q$-concave with constants one. Figiel's inequality
\eqref{eq:figiel-modulus} gives
$\delta_{\mathcal H}(\varepsilon)\ge(q'-1)\varepsilon^q/8$.
The boundary-value map identifies the standard analytic
$\mathcal F_2(A,A^*)$ space isometrically with a closed linear
subspace of $\mathcal H$, which inherits the same lower bound on its
modulus of convexity. Finally, $q\le5/2$ implies
$q'=q/(q-1)\ge5/3$, and hence $(q'-1)/8\ge1/12$.
\end{proof}

Applied to $A_n^\#$, with $q=q_n\le5/2$,
Lemma~\ref{lem:analytic-modulus} proves part~(b) of
Proposition~\ref{prop:block-data}. In particular, the $\mathcal F_2$
spaces considered are uniformly convex, so every fibre
$\delta_{1/2}^{-1}(x)$, a nonempty closed affine subspace, has a unique
element of minimum norm $B(x)$; this is the minimum-norm selector of
Subsection~\ref{subsec:block-data}.

Define $\mathcal C$ by
\[
 (\mathcal Cf)(z)=\overline{f(\bar z)}.
\]
The involution is conjugate-linear and isometric on both analytic
classes, and $\delta_{1/2}\mathcal C f=\overline{\delta_{1/2}f}$,
$\delta'_{1/2}\mathcal Cf=\overline{\delta'_{1/2}f}$.

\begin{lemma}\label{lem:real}
With the above minimum-norm selector $B$, one has
\[
 \mathcal CB(x)=B(\bar x),\qquad B(rx)=rB(x)\quad(r\ge0).
\]
In particular, $B(x)$ is fixed by $\mathcal C$ for real $x$.
Moreover, a real first-order jet has the same quotient norm in the
real fixed-point analytic class as in the full complex class.
\end{lemma}
\begin{proof}
Both $\mathcal CB(x)$ and $B(\bar x)$ are norm minimizers in
$\delta_{1/2}^{-1}(\bar x)$, and for $r>0$ so are $rB(x)$ and $B(rx)$ in
$\delta_{1/2}^{-1}(rx)$; uniqueness gives the two identities (the case
$r=0$ is immediate). For the last assertion, call
$\{f:\mathcal Cf=f\}$ the real fixed-point class. If a real jet $(y,x)$
is lifted by $f$, it is also lifted by $\mathcal Cf$, and
$(f+\mathcal Cf)/2$ is a lift in the fixed-point class with no larger
norm.
\end{proof}

The minimum-norm analytic selector is used for uniform estimates,
but the derived space itself retains its $\mathcal F_\infty$
quotient norm. We now compare the two jet norms uniformly.

We use push-outs of short exact sequences of Banach spaces, in the
extension-theoretic framework of \cite[Sections~8--10]{KaMS}, together
with the short five lemma; the uniform quantitative bounds are
established separately.

For $j\in\{2,\infty\}$, let $K_j=\ker(\delta_{1/2}:\mathcal F_j\to\ell_2)$.
By Lemma~\ref{lem:derivative}, $\delta'_{1/2}|_{K_j}:K_j\to\ell_2$ has
norm at most $2$. The first-order derived extension is the push-out of the
evaluation sequence by $\delta'_{1/2}|_{K_j}$:
\[
\begin{CD}
0 @>>> K_j @>>> \mathcal F_j @>{\delta_{1/2}}>> \ell_2 @>>> 0\\
@. @V{\delta'_{1/2}|_{K_j}}VV @V{(\delta'_{1/2},\delta_{1/2})}VV
   @V{\mathrm{id}}VV @.\\
0 @>>> \ell_2 @>{i_j}>> d_{\mathcal F_j}(A)
   @>{q_j}>> \ell_2 @>>> 0.
\end{CD}
\]
Explicitly, the push-out class of
$(u,f)\in\ell_2\oplus_1\mathcal F_j$ corresponds to the jet
$(u+f'(1/2),f(1/2))$. The canonical maps are
$i_j(u)=(u,0)$ and $q_j(y,x)=x$.
The push-out identification is topological: in the reverse direction,
a kernel coordinate $u$ is lifted by multiplying an analytic lift of
$u$ by a bounded scalar function vanishing at $1/2$ with derivative
one. All the required bounds are uniform for the two normalized
analytic classes.

The natural inclusion $\mathcal F_\infty\hookrightarrow\mathcal F_2$
is contractive and commutes with evaluation and differentiation. By
the push-out property it induces the identity on first-order jets and
the commutative diagram
\[
\begin{CD}
0 @>>> \ell_2 @>{i_\infty}>> d_{\mathcal F_\infty}(A)
  @>{q_\infty}>> \ell_2 @>>> 0\\
@. @V{\mathrm{id}}VV @V{\iota}VV @V{\mathrm{id}}VV @.\\
0 @>>> \ell_2 @>{i_2}>> d_{\mathcal F_2}(A)
  @>{q_2}>> \ell_2 @>>> 0.
\end{CD}
\]
The short five lemma shows that $\iota$ is an isomorphism, and its
inverse is bounded \emph{uniformly} in the interpolation couple:
$\|\iota\|\le1$ and both quotient maps $q_j$ are metric. By \eqref{eq:kernel-jets},
$\|i_\infty\|\le c_a$, while Lemma~\ref{lem:derivative}
gives $\|i_2^{-1}\|\le2$ on $i_2(\ell_2)$.
For $w\in d_{\mathcal F_2}(A)$ of norm one, choose
$v\in d_{\mathcal F_\infty}(A)$ with
$q_\infty v=q_2w$ and $\|v\|\le1+\varepsilon$. Then
$w-\iota v=i_2(u)$ for some $u\in\ell_2$ satisfying
$\|u\|_2\le2(2+\varepsilon)$, and
$w=\iota(v+i_\infty u)$. Letting $\varepsilon\downarrow0$ gives
\begin{equation}\label{eq:F2Finfty}
 \|(y,x)\|_{d_{\mathcal F_2}(A)}
 \le\|(y,x)\|_{d_{\mathcal F_\infty}(A)}
 \le(1+4c_a)
       \|(y,x)\|_{d_{\mathcal F_2}(A)}.
\end{equation}
All maps commute with conjugation, so \eqref{eq:F2Finfty} holds for the
real forms, uniformly over the blocks and renormings used below.

The map $\Omega_2=\delta'_{1/2}B$ of Subsection~\ref{subsec:block-data}
is a centralizer for the same derived extension as the
Lozanovski\u{\i} selection $\Omega$, though not pointwise equal to it. As in \cite[Proposition~1]{JS},
\cite[Section~7]{CCS}, we have
\begin{equation}\label{eq:jet-comparison}
 \frac15\bigl(\|y-\Omega_2(x)\|_2+\|x\|_2\bigr)
 \le\|(y,x)\|_{d_{\mathcal F_2}(A)}
 \le c_a\bigl(\|y-\Omega_2(x)\|_2+\|x\|_2\bigr).
\end{equation}
(The lower bound follows from Lemma~\ref{lem:derivative} applied
to $f-B(x)$; for the upper bound,
$B(x)+\chi B(y-\Omega_2(x))$ lifts $(y,x)$ whenever
$y-\Omega_2(x)\in\ell_2$.)

We now apply these comparisons to the coordinate blocks
$A_n=T^2(\mathbb M_n)$ and their renormings $A_n^\#$ from
\eqref{eq:prelim-renorm}. The lattice norms satisfy
$L^{-1}\|a\|_{A_n}\le\|a\|_{A_n^\#}\le L\|a\|_{A_n}$;
the dual norms obey the same bounds. Taking infima over analytic
representatives of each jet, real or complex, therefore gives
\begin{equation}\label{eq:jet-transport}
 L^{-1}\|(y,x)\|_{d_{\mathcal F_2}(A_n)}\le
 \|(y,x)\|_{d_{\mathcal F_2}(A_n^\#)}\le
 L\|(y,x)\|_{d_{\mathcal F_2}(A_n)}.
\end{equation}

\begin{proof}[Proof of Proposition~\ref{prop:block-data}\textup{(c)}]
Let $B_n$ and $\Omega_{2,n}$ be as in the statement. The coordinate
projections are contractive on both endpoint lattices, so the norm of a
jet supported on $\mathbb M_n$ is the quotient norm of its block
interpolation couple. For a real pair $(y,x)$ supported on
$\mathbb M_n$, \eqref{eq:F2Finfty} for $A_n$, \eqref{eq:jet-transport},
and \eqref{eq:jet-comparison} for $A_n^\#$ give
\[
 (5L)^{-1}\|(y,x)\|_{\Omega_{2,n}}
 \le\|(y,x)\|_{Z_{\mathbb M_n}}
 \le c_a(1+4c_a)L\,\|(y,x)\|_{\Omega_{2,n}}.
\]
The lifting in \eqref{eq:jet-comparison} shows that
$(y,x)\in Z_{\mathbb M_n}$ whenever
$y-\Omega_{2,n}(x)\in\elltwo(\mathbb M_n)$, and the lower bound gives
the converse. Since $L=C_0$, the constants $c_1=(5L)^{-1}$ and
$C_1=c_a(1+4c_a)L$ do not depend on $n$.
\end{proof}

\section{Auxiliary estimates for quantitative gluing}
\label{app:uniform-estimates}

The following auxiliary estimates control the transition maps and
their inverses in the quantitative gluing argument of
Section~\ref{sec:uniform}. We use the notation of the proof of
Theorem~\ref{thm:quantitative-real-gluing}; in particular
$\omega(t)=C_h(t+t^\kappa)$, with $C_h$ already enlarged so that
\eqref{eq:block} holds for all distances, and
$R_n\ge2^{n+5}>\sqrt2\,2^{n+1}$.

\begin{lemma}[Simultaneous radial normalization]\label{lem:radial}
Let $F,F':E\to W$ be positively homogeneous homeomorphisms satisfying, for the same $c>0$,
$\|Fz\|,\|F'z\|\ge c\|z\|$, and let $\N$ denote the radial
normalization of Lemma~\ref{lem:radial-block}. Then
\begin{equation}\label{eq:radial}
 \|\N(F)z-\N(F')z'\|
 \le\|z-z'\|+\frac2c\|Fz-F'z'\|.
\end{equation}
If moreover $\|Fz\|,\|F'z\|\le C\|z\|$, the same inequality, with $2C$
in place of $2/c$, holds for $\N(F)^{-1}=\N(F^{-1})$ and
$\N(F')^{-1}=\N(F'^{-1})$.
\end{lemma}
\begin{proof}
For $p=Fz$, $p'=F'z'$, $r=\|z\|$, $r'=\|z'\|$, use \eqref{eq:normalized-vectors}:
\[
 \left\|r\frac p{\|p\|}-r'\frac{p'}{\|p'\|}\right\|
 \le |r-r'|+r'\left\|\frac p{\|p\|}-\frac{p'}{\|p'\|}\right\|
 \le\|z-z'\|+\frac{2r'}{\|p'\|}\|p-p'\|.
\]
Since $\|p'\|\ge cr'$, this gives \eqref{eq:radial}; the cases $z=0$ or
$z'=0$ are immediate, since $\N(F)$ and $\N(F')$ preserve norms.
\end{proof}

\begin{lemma}[Uniform coarse bounds]\label{lem:coarse}
For every $n,s$ and every $z\in E$,
\[
  \frac1{\sqrt{11}}\|z\|_E\le\|F_{n,s}z\|_W\le3\|z\|_E.
\]
\end{lemma}
\begin{proof}
Let $z=(u,x)$ and put $\xi=(u,h_n^{-1}P_nx,h_{n+1}^{-1}P_{n+1}x)$. Since
the $h_j$ preserve norms and $P_n,P_{n+1}$ are contractive,
$\|\xi\|_2^2=\|u\|^2+\|P_nx\|^2+\|P_{n+1}x\|^2\le2\|z\|_E^2$. The two
output blocks are precisely the components in $P_nW$ and $P_{n+1}W$; the
complementary component $Q_nx$ is left unchanged. The norms of the two
output blocks sum to at most $\sqrt2\|\xi\|_2$; hence
$\|F_{n,s}z\|\le\|Q_nx\|+\sqrt2\|\xi\|_2\le3\|z\|_E$.
For the inverse, given $w\in W$, the vectors $h_n^{-1}P_nw$ and
$h_{n+1}^{-1}P_{n+1}w$ have joint norm at most $\sqrt2\|w\|$, and the isometry $U_s^{-1}$ gives $(u,y_1,y_2)$ of joint norm at most $\sqrt2\|w\|$. The reconstructed $x$ has norm at most
$\|Q_nw\|+\|y_1\|+\|y_2\|\le3\|w\|$. Thus
$\|F_{n,s}^{-1}w\|_E\le\sqrt{2+9}\|w\|=\sqrt{11}\|w\|$.
\end{proof}

\begin{lemma}[Joint input-parameter modulus]\label{lem:modulus}
For $z,z'\in B_E(2^{n+1})$, $w,w'\in B_W(2^{n+1})$ and $s,t\in[0,1]$ put
\[
 \rho=\|z-z'\|+2^{n+1}|s-t|,\qquad
 \rho'=\|w-w'\|+2^{n+1}|s-t|.
\]
Then
\begin{align*}
\|F_{n,s}z-F_{n,t}z'\|&\le f(\rho),\\
\|F_{n,s}^{-1}w-F_{n,t}^{-1}w'\|&\le g(\rho'),
\end{align*}
where $f$ and $g$ are the functions defined in
\eqref{eq:transition-functions}.
In particular, for $0\le v\le1$ we have
$\max\{f(v),g(v)\}\le C_fv^{\kappa^2}$, with $C_f$ depending only on $C_h$ and $\kappa$.
\end{lemma}
\begin{proof}
For the forward estimate form
$\xi=(u,h_n^{-1}P_nx,h_{n+1}^{-1}P_{n+1}x)$ and $\xi'$ similarly. Since every projection is contractive,
$\|\xi-\xi'\|_2\le d+2\omega(d)$ where $d=\|z-z'\|$. Moreover $\|\xi'\|_2\le\sqrt2\,2^{n+1}$. Thus
\[
 \|U_s\xi-U_t\xi'\|_2
 \le d+2\omega(d)+\sqrt2\,\pi\,2^{n+1}|s-t|\le a(\rho).
\]
The output Hilbert coordinates have norm at most $\sqrt2\,2^{n+1}$, so both copies of $h_j$ can be evaluated inside the controlled balls. Adding the unchanged complement gives
$\|F_{n,s}z-F_{n,t}z'\|\le d+2\omega(a(\rho))\le f(\rho)$.

For the inverse, the two initial Hilbert coordinates obtained from $w,w'$ differ by at most $2\omega(d')$, $d'=\|w-w'\|$, and have norm at most $\sqrt2\,2^{n+1}$. Since $U_s^{-1}=U_s^*$, we have $\|U_s^{-1}-U_t^{-1}\|=\|U_s-U_t\|\le\pi|s-t|$, so applying $U_s^{-1}$ and $U_t^{-1}$ yields a difference of size at most
$2\omega(d')+\sqrt2\,\pi\,2^{n+1}|s-t|\le b(\rho')$. The resulting
Hilbert coordinates have norm at most $\sqrt2\,2^{n+1}$, so they also lie
in the controlled balls. Reconstructing the input Hilbert coordinate and the two $W$-blocks, while leaving $Q_nw$ unchanged, yields
$\|F_{n,s}^{-1}w-F_{n,t}^{-1}w'\|_E
 \le d'+b(\rho')+2\omega(b(\rho'))\le g(\rho')$.

Finally, if $0\le v\le1$, then $\omega(v)\le2C_hv^\kappa$. Put
$\alpha_0=1+\sqrt2\pi+4C_h$ and $\beta_0=\sqrt2\pi+4C_h$. Thus
$a(v)\le\alpha_0v^\kappa$, $b(v)\le\beta_0v^\kappa$ and
\begin{align*}
 f(v)&\le\bigl[1+2C_h(\alpha_0+\alpha_0^\kappa)\bigr]v^{\kappa^2},\\
 g(v)&\le\bigl[1+\beta_0+2C_h(\beta_0+\beta_0^\kappa)\bigr]v^{\kappa^2},
\end{align*}
so one may take $C_f$ to be the larger of the two brackets.
\end{proof}

\section*{Declaration on the use of generative artificial intelligence}
The author used ChatGPT (OpenAI) and Claude (Anthropic) to assist
in exploring mathematical arguments, drafting and checking proofs,
checking calculations and references, and revising prose and LaTeX.
All arguments were verified by the author, who takes sole
responsibility for the mathematical statements, proofs, references,
and final content. AI output was not treated as independent
mathematical verification.


\begin{thebibliography}{99}

\bibitem{ALBull} I. Aharoni and J. Lindenstrauss,
\emph{Uniform equivalence between Banach spaces}, Bull. Amer. Math. Soc.
\textbf{84} (1978), 281--283.
\bibitem{AharoniLindenstrauss} I. Aharoni and J. Lindenstrauss,
\emph{An extension of a result of Ribe}, Israel J. Math.
\textbf{52} (1985), 59--64.
\bibitem{AlbiacAnsorena} F. Albiac and J. L. Ansorena, \emph{The uniqueness of unconditional basis of the $2$-convexified Tsirelson space, revisited}, Banach J. Math. Anal. \textbf{18} (2024), Art.~79.
\bibitem{AS} M. F. Atiyah and I. M. Singer, \emph{Index theory for
skew-adjoint Fredholm operators}, Inst. Hautes \'Etudes Sci. Publ. Math.
\textbf{37} (1969), 5--26.
\bibitem{Bellenot} S. F. Bellenot, \emph{Tsirelson superspaces and $\ell_p$}, J. Funct. Anal. \textbf{69} (1986), 207--228.
\bibitem{BJLPS} S. Bates, W. B. Johnson, J. Lindenstrauss, D. Preiss and
G. Schechtman, \emph{Affine approximation of Lipschitz functions and
nonlinear quotients}, Geom. Funct. Anal. \textbf{9} (1999), 1092--1127.
\bibitem{BenyaminiUniform} Y. Benyamini,
\emph{The uniform classification of Banach spaces}, Longhorn Notes,
Texas Functional Analysis Seminar 1984--1985, University of Texas,
1985, pp.~15--39.
\bibitem{BL} Y. Benyamini and J. Lindenstrauss,
\emph{Geometric Nonlinear Functional Analysis}, Vol. 1,
American Mathematical Society Colloquium Publications 48,
American Mathematical Society, Providence, RI, 2000.
\bibitem{BeLo}  J. Bergh and J. L\"ofstr\"om, \emph{Interpolation Spaces: An Introduction}, Grundlehren der Mathematischen Wissenschaften 223, Springer, Berlin--New York, 1976.
\bibitem{BCLT} J. Bourgain, P. G. Casazza, J. Lindenstrauss and L. Tzafriri,
\emph{Banach spaces with a unique unconditional basis, up to permutation},
Mem. Amer. Math. Soc. 54 (1985), no. 322.
\bibitem{CabGarTwistedIdeals} F. Cabello S\'anchez and R. Garc\'ia,
\emph{The twisted Hilbert space ideals}, Integral Equations Operator Theory
\textbf{94} (2022), Art.~21.
\bibitem{Cal} A.-P. Calder\'on, \emph{Intermediate spaces and interpolation, the complex method}, Studia Math. \textbf{24} (1964), 113--190.
\bibitem{CCS}  M. J. Carro, J. Cerd\`a and J. Soria, \emph{Commutators and interpolation methods}, Ark. Mat. \textbf{33} (1995), no. 2, 199--216.
\bibitem{CJT} P. G. Casazza, W. B. Johnson and L. Tzafriri,
\emph{On Tsirelson's space}, Israel J. Math. \textbf{47} (1984), 81--98.
\bibitem{CKT} P. G. Casazza, N. J. Kalton and L. Tzafriri,
\emph{Decompositions of Banach lattices into direct sums}, Trans. Amer.
Math. Soc. \textbf{304} (1987), 771--800.
\bibitem{CO} P. G. Casazza and E. Odell, \emph{Tsirelson's space and minimal subspaces}, Texas Functional Analysis Seminar 1982--1983 (Austin, Tex.), Longhorn Notes, Univ. Texas Press, Austin, TX, 1983, pp. 61--72.
\bibitem{CS} P. Casazza and T. J. Shura, \emph{Tsirelson's Space}, Lecture Notes in Mathematics 1363, Springer, Berlin, 1989.
\bibitem{CCFM} J. M. F. Castillo, W. Cuellar, V. Ferenczi and Y. Moreno,
\emph{Complex structures on twisted Hilbert spaces}, Israel J. Math.
\textbf{222} (2017), 787--814.
\bibitem{CGP} J. M. F. Castillo, M. Gonz\'alez and R. Pino,
\emph{Operators on the Kalton--Peck space $Z_2$}, Israel J. Math.
\textbf{269} (2025), 185--212.
\bibitem{DFR} A. Das, V. Ferenczi and Ch. Rosendal,
\emph{Kalton--Peck space is not isomorphic to its hyperplanes}, arXiv:2608.02126, v2 (20 October 2026).
\bibitem{EW} I. Edelstein and P. Wojtaszczyk,
  \emph{On projections and unconditional bases in direct sums of Banach spaces},
  Studia Math. 56 (1976), 263--276.
\bibitem{Enf} P. Enflo, \emph{Uniform structures and square roots in
topological groups.~II}, Israel J. Math. \textbf{8} (1970), 253--272.
\bibitem{ELP} P. Enflo, J. Lindenstrauss and G. Pisier, \emph{On the
``three space problem''}, Math. Scand. \textbf{36} (1975), 199--210.
\bibitem{FG} V. Ferenczi and E. M. Galego,
\emph{Even infinite-dimensional real Banach spaces},
J. Funct. Anal. \textbf{253} (2007), no.~2, 534--549.
\bibitem{FJ} T. Figiel and W. B. Johnson, \emph{A uniformly convex
Banach space which contains no $\ell_p$}, Compositio Math. \textbf{29}
(1974), 179--190.
\bibitem{Gow} W. T. Gowers, \emph{A solution to Banach's hyperplane
problem}, Bull. London Math. Soc. \textbf{26} (1994), 523--530.
\bibitem{GM} W. T. Gowers and B. Maurey, \emph{Banach spaces with small
spaces of operators}, Math. Ann. \textbf{307} (1997), 543--568.
\bibitem{FigielMod} M. Ivanov, A. J. Pallares and S. Troyanski,
\emph{On the geometry of Banach spaces with modulus of convexity of power type 2}, Studia Math. \textbf{197} (2010), 81--91.
\bibitem{JLS80} W. B. Johnson, J. Lindenstrauss and G. Schechtman, \emph{On the relation between several notions of unconditional structure}, Israel J. Math. \textbf{37} (1980), 120--129.
\bibitem{JLS} W. B. Johnson, J. Lindenstrauss and G. Schechtman, \emph{Banach spaces determined by their uniform structures}, Geom. Funct. Anal. \textbf{6} (1996), no. 3, 430--470.
\bibitem{Kal92} N. J. Kalton, \emph{Differentials of complex
interpolation processes for K\"othe function spaces}, Trans. Amer. Math.
Soc. \textbf{333} (1992), 479--529.
\bibitem{KaMS} N. J. Kalton and S. J. Montgomery-Smith,
\emph{Interpolation of Banach spaces}, in Handbook of the Geometry of Banach Spaces,
Vol. 2, North-Holland, 2003, pp. 1131--1175.
\bibitem{KP} N. J. Kalton and N. T. Peck, \emph{Twisted sums of sequence
spaces and the three space problem}, Trans. Amer. Math. Soc.
\textbf{255} (1979), 1--30.
\bibitem{Kui} N. H. Kuiper, \emph{The homotopy type of the unitary group
of Hilbert space}, Topology \textbf{3} (1965), 19--30.
\bibitem{LinTz} J. Lindenstrauss and L. Tzafriri, \emph{Classical Banach Spaces I: Sequence Spaces}, Ergebnisse der Mathematik und ihrer Grenzgebiete 92, Springer, Berlin--New York, 1977.
\bibitem{LinTzII} J. Lindenstrauss and L. Tzafriri, \emph{Classical Banach Spaces II: Function Spaces}, Springer, Berlin, 1979.
\bibitem{Loz} G. Ya. Lozanovski\u{\i}, \emph{On some Banach lattices},
Siberian Math. J. \textbf{10} (1969), 419--431.
\bibitem{JS3} D. Morales and J. Su\'arez de la Fuente, \emph{Some more twisted Hilbert spaces}, Annales Fennici Mathematici \textbf{46} (2021), no. 2, 819--837.
\bibitem{Ribe} M. Ribe,
\emph{Existence of separable uniformly homeomorphic nonisomorphic Banach spaces},
Israel J. Math. \textbf{48} (1984), 139--147.
\bibitem{RW} R. Rochberg and G. Weiss, \emph{Derivatives of analytic
families of Banach spaces}, Ann. of Math. \textbf{118} (1983), 315--347.
\bibitem{SS} E. M. Stein and R. Shakarchi, \emph{Fourier Analysis: An
Introduction}, Princeton Lectures in Analysis~1, Princeton University
Press, Princeton, NJ, 2003.
\bibitem{JSRM} J. Su\'arez de la Fuente, \emph{A space with no unconditional basis that satisfies the Johnson--Lindenstrauss lemma}, Results Math. \textbf{74} (2019), no. 3, Paper No. 126, 14 pp.
\bibitem{JS} J. Su\'arez de la Fuente, \emph{A weak Hilbert space that is a twisted Hilbert space}, J. Inst. Math. Jussieu \textbf{19} (2020), no. 3, 855--867.
\bibitem{JS5} J. Su\'arez de la Fuente, \emph{The Kalton--Peck space as a spreading model}, Math. Scand. \textbf{130} (2024), 161--197.
\bibitem{Tsi} B. S. Tsirel'son, \emph{Not every Banach space contains an
imbedding of $\ell_p$ or $c_0$}, Funct. Anal. Appl. \textbf{8} (1974),
138--141.
\end{thebibliography}
\end{document}